\documentclass[11pt]{amsart}

\usepackage[a4paper,margin=1in]{geometry}
\usepackage{amsmath,amssymb,amsthm,mathtools,mathrsfs}
\usepackage{tikz-cd}
\usepackage{enumitem}
\usepackage[colorlinks=true,linkcolor=blue,citecolor=blue,urlcolor=blue,hypertexnames=false]{hyperref}
\usepackage{microtype}

\numberwithin{equation}{section}

\newtheorem{theorem}{Theorem}[section]
\newtheorem{proposition}[theorem]{Proposition}

\newtheorem{lemma}[theorem]{Lemma}

\newtheorem{remark}[theorem]{Remark}

\newtheorem{definition}[theorem]{Definition}

\newcommand{\T}{\mathcal T}
\newcommand{\Hom}{\operatorname{Hom}}

\newcommand{\Aut}{\operatorname{Aut}}
\newcommand{\rk}{\operatorname{rk}}
\newcommand{\im}{\operatorname{im}}

\newcommand{\Iso}{\operatorname{Iso}}
\newcommand{\Ext}{\operatorname{Ext}}

\newcommand{\bb}{\mathbb}
\newcommand{\cD}{\mathcal D}
\newcommand{\cE}{\mathbb E}
\newcommand{\cH}{\mathcal H}
\newcommand{\cL}{\mathcal L}
\newcommand{\cR}{\mathcal R}

\newcommand{\cC}{\mathcal C}

\title{Hall Algebras of Triangulated Categories}
\author[Xueqing Chen]{Xueqing Chen}
\address{Department of Mathematics, University of Wisconsin--Whitewater, 800 W. Main Street, Whitewater, WI 53190, USA}
\email{chenx@uww.edu}
\author[Ming Ding]{Ming Ding}
\address{School of Mathematics and Information Science, Guangzhou University, Guangzhou 510006, P. R. China}
\email{dingming@gzhu.edu.cn}
\author[Fan Xu]{Fan Xu}
\address{Department of Mathematical Sciences, Tsinghua University, Beijing 100084, P. R. China}
\email{fanxu@mail.tsinghua.edu.cn}
\date{}
\dedicatory{Dedicated to Professor Jie Xiao on the Occasion of His 65th Birthday}

\begin{document}
\begin{abstract}
We construct an associative Hall algebra 
for every essentially small, idempotent-complete, Hom-finite
$\mathbb F_q$-linear triangulated category. We prove a PBW theorem and compare our
construction with derived and semi-derived Hall algebras.
Using defect functors, we extend the construction to pretriangulated
categories and  extriangulated categories. In the pretriangulated case, the Hall multiplication
is determined by the underlying additive category together with
the action of the suspension on the isomorphism classes of isolated
indecomposable objects.
\end{abstract}
\maketitle

\section{Introduction}

Hall algebras provide a natural framework in which the homological
algebra of categories interacts with quantum groups and Lie theory.
Ringel established this connection by identifying, over $\mathbb Q(v)$,
the generic twisted Hall algebra of a Dynkin quiver $Q$ with the positive part
$U_v^+(\mathfrak g_Q)$ of the corresponding quantum group
\cite{Ringel}. Specializing the corresponding integral forms at $v=\sqrt q$
gives the realization through representations over the finite field $\mathbb F_q$. Green extended this
realization to the generic twisted composition algebras of finite
acyclic quivers \cite{Green}.

More generally, let $\mathcal A$ be an essentially small, finitary
$\mathbb F_q$-linear abelian category, where finitary means that
$\Hom_{\mathcal A}(M,N)$ and $\Ext^1_{\mathcal A}(M,N)$ are
finite-dimensional over $\mathbb F_q$ for all objects $M,N$ in $\mathcal{A}$.
The Hall algebra $\mathcal H(\mathcal A)$ is the $\mathbb Q$-vector
space with basis the isomorphism classes $[M]$ of objects of
$\mathcal A$, with multiplication
\[
[M]\cdot[N]=\sum_{[L]\in\Iso(\mathcal A)}g_{MN}^{L}[L],\quad \mbox{where}\quad
g_{MN}^{L}=
\bigl|\{\,U\subseteq L\mid U\simeq M,\ L/U\simeq N\,\}\bigr|.
\]
Thus the structure constants count subobjects realizing short exact
sequences
\[
0\longrightarrow M\longrightarrow L\longrightarrow N
\longrightarrow 0.
\]

The construction can be extended to various categories including certain triangulated categories. Hubery defined
the Ringel--Hall algebra of finitary exact categories
\cite[Section~2, Theorem~3]{Hubery}.

The long-standing problem of constructing associative Hall algebras
for triangulated categories goes back to Jie Xiao's 1995 work on
root categories~\cite[Section~1.3]{Xiao95}. As Keller
\cite[Section~5.6, p.~181]{KellerDG} notes, Xiao was the first to
suggest that a Hall algebra of the derived category of quiver
representations might realize the full quantum group.

Peng and Xiao construct Hall-type Lie algebras of two-periodic triangulated categories \cite{PX}.  To\"en,  and Xiao and Xu defined Hall algebras associated to left homologically finite triangulated categories \cite{Toen,XX}.  Xu and Chen constructed Hall algebras of odd-periodic categories \cite{XC}. 

Several constructions are related to Hall algebras associated with
specific classes of triangulated categories. Bridgeland realized quantum groups from Hall algebras of $2$-periodic complexes of projective objects, after suitable
localization and reduction \cite{Bridgeland}. Gorsky developed
semi-derived Hall algebras of Frobenius categories~\cite{Gorsky}. Lu and Peng constructed semi-derived Ringel--Hall algebras for
finitary hereditary abelian categories without assuming enough
projective objects \cite{LP}. For root categories of finitary
hereditary abelian categories, Chen, Lu and Ruan constructed Hall
algebras by counting distinguished triangles under a skew-symmetry
assumption on the Euler form \cite{CLR}, while Zhang gave
a construction using derived Hall numbers of the bounded derived
category and additional Cartan generators \cite{Zhang}. More recently, Gorsky and Haiden constructed intrinsically extended Hall algebras for suitable
Verdier quotients \cite{GH}. Extriangulated categories, introduced by Nakaoka and Palu \cite{NP}, generalize exact and triangulated categories. Wang, Wei and Zhang~\cite{WWZ} constructed Hall algebras for such categories under suitable homological finiteness assumptions.

The purpose of this paper is to construct an associative Hall algebra directly from the distinguished triangles of a Hom-finite triangulated category. Assume that $k=\bb F_q$, $B=\bb Z[1/q]$ and let $\mathcal T$ be an essentially small, idempotent-complete, Hom-finite $k$-linear triangulated category with suspension functor $\Sigma$. Let $K_0^{\operatorname{split}}(\mathcal{T})$ be the split Grothendieck group of $\mathcal{T}$. For any object $U$ we write ${[U]}_{\operatorname{sp}}$ for the split class in $K_0^{\operatorname{split}}(\mathcal{T})$.
For a distinguished triangle
\[
 \Delta:\quad X\longrightarrow L\longrightarrow Y\xrightarrow{\delta}\Sigma X,
\]
we record its split difference
\[
 d_\Delta=[L]_{\mathrm{sp}}-[X]_{\mathrm{sp}}-[Y]_{\mathrm{sp}},
\]
and the two finite-dimensional image functions $p_\Delta$ and $m_\Delta$ induced by postcomposition and precomposition with $\delta$. Set $\gamma_\delta=(d_\Delta,p_\Delta,m_\Delta)$
and write $L_\delta=L$. These data generate an abelian group $\Gamma$ and satisfy the reciprocity identity
\[
 p_\alpha(d_\beta)=m_\beta(d_\alpha),\qquad \alpha,\beta\in\Gamma.
\]
Our main result is the following.

\begin{theorem}[Theorem~\ref{thm:associativity}]\label{thm:intro-hall}
The free $\bb Z[1/q]$-module \[
 \mathcal H_q(\mathcal T)=\bigoplus_{\alpha\in\Gamma,\ [X]\in\operatorname{Iso}(\mathcal T)}Bv_{\alpha,X}
\] is an associative $\bb Z[1/q]$-algebra with the $\bb Z[1/q]$-basis $\{v_{\alpha, X}\mid \alpha\in \Gamma, X\in \mathcal{T}\}$, the multiplication defined by 
\[
 v_{\alpha,X}v_{\beta,Y}
 =q^{-c(\alpha,\beta)+m_\beta([X]_{\mathrm{sp}})+p_\alpha([Y]_{\mathrm{sp}})}
 \sum_{\delta\in\Hom(Y,\Sigma X)}v_{\alpha+\beta+\gamma_\delta,L_\delta},
\]
where $c(\alpha,\beta)=p_\alpha(d_\beta)$ and the unit is $v_{0,0}$.
\end{theorem}

The proof of associativity is based on a weighted two-step
counting identity obtained from the octahedral axiom.
For two successive connecting morphisms
\[
 a\colon Y\longrightarrow\Sigma X,
 \qquad
 b\colon Z\longrightarrow\Sigma Y,
 \qquad
 (\Sigma a)b=0,
\]
the two ways of completing the corresponding triangles
give rise to two affine spaces of lifts.
We compare these spaces by means of a common parameter
space $\Hom_{\mathcal T}(Z,\Sigma X)$.
The two parametrizations have fibres of cardinalities
$q^{p_a(Z)}$ and $q^{m_b(X)}$ respectively.
The reciprocity identity ensures that the exponents in
the multiplication of Theorem~\ref{thm:intro-hall} produce precisely these
two factors in the associativity calculation.

There is also a dual form of the construction. Over $\bb Q$, the diagonal pairing
\[
 (v_{\alpha,X},v_{\beta,Y})_{\mathrm{aut}}
 =\delta_{\alpha,\beta}\delta_{[X],[Y]}|\Aut X|
\]
has an adjoint map for the Hall multiplication. This map is coassociative, and its structure constants define a rank-refined Drinfeld-dual algebra. 
The latter is isomorphic to $\cH_q(\T)\otimes_B\bb Q$ by the diagonal rescaling $w_{\alpha,X}\mapsto |\Aut X|^{-1}v_{\alpha,X}$. 
The rank-refined Riedtmann--Peng formulas further express its coefficients through either of the first two arrows of a distinguished triangle. 
This Drinfeld dual is not a Drinfeld double and no bialgebra compatibility is asserted.

We compare our construction with several known Hall algebras.
A bilinear twist followed by a central specialization recovers the
classical and derived Hall products in their respective settings.
For stable categories of Frobenius categories, adjoining a torus
indexed by projective-injective objects gives a comparison with
Gorsky's semi-derived Hall algebra.

For a root category $\mathcal R$, we use $K_0(\mathcal R)$ as the
Cartan lattice, following Peng and Xiao~\cite{PXroot}.
We partition the indecomposable classes into two parts exchanged by
the suspension, subject to the conditions of Section~\ref{subsec:root-cartan}.
Proposition~\ref{prop:root-one-torus} determines exactly when the
prescribed Cartan classes of identities and maps between the two
parts define a homomorphism $\Gamma\to K_0(\mathcal R)$.
Under the hypotheses of
Lemma~\ref{lem:root-independence}, changing the partition gives a
graded isomorphism fixing every Cartan element. A hereditary
presentation then identifies the resulting algebra with the reduced
Drinfeld double of the extended twisted Hall algebra
(Proposition~\ref{prop:root-reduced}).

The proof of Theorem~\ref{thm:intro-hall} uses the octahedral axiom to identify
the middle terms arising from the two ways of forming
successive extensions. This raises a natural question whether the octahedral axiom is necessary for the associativity
of the Hall multiplication.

In Section~5, we show that Theorem~\ref{thm:intro-hall} remains valid for
pretriangulated categories satisfying only
\textup{(TR1)--(TR3)}, under the same finiteness and
idempotent-completeness assumptions.
The four triangles in the octahedral diagram
\eqref{eq:octahedron} arising in the proof of associativity
give rise to a long exact sequence of defect functors.
The key observation is that this exact sequence can be
constructed using only \textup{(TR1)--(TR3)}.
Together with the additivity of the split-difference map,
it allows us to identify the two middle terms without
invoking the octahedral axiom. Consequently, Theorem~\ref{thm:intro-hall} extends to pretriangulated categories.

We further show that the Hall multiplication is determined
by the underlying additive category together with the
permutation of the isomorphism classes of isolated
indecomposable objects induced by the suspension.
In particular, in the absence of isolated indecomposable
objects, every additive equivalence induces an isomorphism
of Hall algebras.

For a pretriangle or an $\mathbb E$-triangle in $\cC$ with first two
maps $X\xrightarrow{f}L_a\xrightarrow{g}Y$ and extension $a$, set
\[
 F_a=\operatorname{coker}\cC(-,g),\qquad
 F_a^\vee=\operatorname{coker}\cC(f,-).
\]
Let $\cD$ be the abelian category of contravariant defects and $K_0^{\operatorname{split}}(\mathcal{D})$  the split Grothendieck group of $\mathcal{D}$.
The numerical label $\gamma_a$ consists of the split difference
$d_a=[L_a]_{\rm sp}-[X]_{\rm sp}-[Y]_{\rm sp}$ and the dimension
functions of $F_a$ and $F_a^\vee$. As before, $\Gamma$ is the group
generated by these triples. The refined label is the class
$\lambda_a=[F_a]\in K_0(\cD)$--the Grothendieck group of $\cD$.

\begin{theorem}[Theorems~\ref{thm:pretriangulated-hall} and~\ref{thm:ext-hall}]
\label{thm:intro-defects}
Let $\cC$ be an essentially small, idempotent-complete,
Hom-finite $k$-linear additive category.
\begin{enumerate}
\item[\textup{(1)}]
If $\cC$ is pretriangulated, the multiplication of
Theorem~\ref{thm:intro-hall} is associative under
\textup{(TR1)--(TR3)} alone. Here $a\in\cC(Y,\Sigma X)$ and
$\cD=\operatorname{mod}\cC$.
\item[\textup{(2)}]
If $(\cC,\cE,\mathfrak s)$ is extriangulated with $\cE$ $k$-bilinear
and finite-dimensional on each pair of objects, the same formula
defines an associative multiplication with the sum taken over
$a\in\cE(Y,X)$. Here $\cD=\operatorname{def}\cE$.
\end{enumerate}
In both cases the assignment $[F_a]\mapsto\gamma_a$ induces a
surjection $\pi\colon\Gamma_{\rm def}=K_0(\cD)\twoheadrightarrow\Gamma$.
Replacing $\gamma_a$ by $\lambda_a=[F_a]$ and pulling the exponents
back along $\pi$ gives an associative algebra $H^{\rm def}$ with
labels in $\Gamma_{\rm def}$.
Both $H^{\rm def}$ and the numerical algebra $H$ have unit $v_{0,0}$,
a Cartan normal form and an ordered PBW basis. With $K_\zeta=v_{\zeta,0}$,
the map $v_{\alpha,X}\mapsto v_{\pi(\alpha),X}$ induces the central
specialization
\[
 H^{\rm def}/\langle K_\zeta-1\mid\zeta\in\ker\pi\rangle
 \xrightarrow{\ \sim\ }H .
\]
\end{theorem}

The paper is organized as follows. Section 2 introduces the triangle data and proves the rank reciprocity and weighted fibre identities. Section 3 defines the Hall algebra, proves associativity, and establishes the Cartan normal form and PBW basis. It then proves Riedtmann--Peng formulas for triangulated categories and constructs the adjoint coassociative map and the associated rank-refined Drinfeld dual. Section~4 compares our construction with the derived and semi-derived
Hall algebras and gives a root-category realization of the reduced
Drinfeld double. Finally, in Section~5, we use defect functors to extend
the Hall algebra construction to pretriangulated and
extriangulated categories. In the pretriangulated case,
we work without the octahedral axiom \textup{(TR4)} and
characterize when an additive equivalence induces
isomorphisms of both Hall algebras.

\section{Triangle data and octahedral counting}

Throughout Sections 2 and 3, let $\T$ be an essentially small, idempotent-complete, Hom-finite $\bb F_q$-linear triangulated category, 
with suspension functor $\Sigma$. Thus $\T$ satisfies Verdier's axioms (TR1)--(TR4), including the octahedral axiom; see Neeman \cite[Definition 1.1.2]{Neeman}. Applying either Hom functor to a distinguished triangle gives a long exact sequence. The distinction between the triangulated and pretriangulated settings will be important. Section 5 will recover the Hall multiplication via defect functors under (TR1)--(TR3), without assuming (TR4).

Each endomorphism algebra of object is finite-dimensional, hence semiperfect. Together with idempotent completeness, we know that $\T$ is Krull--Schmidt.

\subsection{Triangle data and rank reciprocity}

Set  $W_{\bb Z}=K_0^{\mathrm{split}}(\T)$ the split Grothendieck group of $\mathcal{T}$ and $G_{\bb Z}=K_0(\T)$ the usual Grothendieck group which is the quotient group of  $W_{\bb Z}$  
modulo the certain ideal. Set $R_{\bb Z}=\ker(W_{\bb Z}\longrightarrow G_{\bb Z})$.
For an object $X$, write $x=[X]_{\mathrm{sp}}\in W_{\bb Z}$ and $\bar x=[X]\in G_{\bb Z}$. Define the bilinear form
\[
 h:W_{\bb Z}\times W_{\bb Z}\longrightarrow\bb Z,
 \qquad h([X]_{\mathrm{sp}},[Y]_{\mathrm{sp}})=\dim_{\bb F_q}\Hom_{\T}(X,Y)
\]
which is well-defined.

For a distinguished triangle
\begin{equation}\label{eq:triangle}
 \Delta:\quad X\xrightarrow{f}L\xrightarrow{g}Y\xrightarrow{\delta}\Sigma X,
\end{equation}
define
\begin{equation}\label{eq:dtriangle}
 d_\Delta=[L]_{\mathrm{sp}}-[X]_{\mathrm{sp}}-[Y]_{\mathrm{sp}}\in R_{\bb Z}.
\end{equation}
For $Z\in\T$, set
\begin{align}
 p_\Delta(Z)&=\dim_{\bb F_q}\im\bigl(\Hom(Z,Y)\xrightarrow{\delta\circ-}\Hom(Z,\Sigma X)\bigr),\label{eq:pdelta}\\
 m_\Delta(Z)&=\dim_{\bb F_q}\im\bigl(\Hom(X,Z)\xrightarrow{a\mapsto(\Sigma a)\delta}\Hom(Y,\Sigma Z)\bigr),\label{eq:mdelta}
\end{align}
where the second map sends $a:X\to Z$ to $(\Sigma a)\delta$. Both functions are additive in $Z$, so they define elements of $W_{\bb Z}^*=\Hom_{\bb Z}(W_{\bb Z},\bb Z)$. Write $\rho_\Delta=p_\Delta-m_\Delta$. The triangle datum is
\begin{equation}\label{eq:gammadelta}
 \gamma_\Delta=(d_\Delta,p_\Delta,m_\Delta).
\end{equation}

The data of actual distinguished triangles form an additive monoid
\[
 \Gamma_+=\{\gamma_\Delta:\Delta\text{ is a distinguished triangle}\}
 \subseteq W_{\bb Z}\oplus W_{\bb Z}^*\oplus W_{\bb Z}^*.
\]
Indeed, the zero triangle has datum zero, and finite direct sums of distinguished triangles are distinguished, with
\[
 \gamma_{\Delta\oplus\Delta'}=\gamma_\Delta+\gamma_{\Delta'}.
\]
Thus every finite sum of actual triangle data is itself the datum of one triangle. We denote by
\[
 \Gamma=\Gamma_+-\Gamma_+
 =\{\gamma_{\Delta_+}-\gamma_{\Delta_-}:\Delta_+, \, \Delta_-\text{ are distinguished}\}
\]
the group generated by this monoid.

The distinction between $\Gamma_+$ and $\Gamma$ is necessary. If $\gamma_\Delta\ne0$, its connecting morphism $\delta:Y\to\Sigma X$ is nonzero, and $p_\Delta(Y)>0$ because $1_Y$ maps to $\delta$. Hence $-\gamma_\Delta$ cannot be the datum of an actual triangle, whose dimension components are nonnegative. For $\alpha\in\Gamma$, write $\alpha=(d_\alpha,p_\alpha,m_\alpha)$ and $\rho_\alpha=p_\alpha-m_\alpha$.

For $Z\in\T$, set $z=[Z]_{\mathrm{sp}}$. By the bilinear extension of $h:W_{\bb Z}\times W_{\bb Z}\longrightarrow\bb Z$, the following expressions mean signed sums of dimensions:
\[
 h(z,d_\Delta)=h(Z,L)-h(Z,X)-h(Z,Y),
 \qquad
 h(d_\Delta,z)=h(L,Z)-h(X,Z)-h(Y,Z).
\]

\begin{lemma}\label{lem:hom-dimension}
For every distinguished triangle $\Delta$ as in \eqref{eq:triangle} and every $Z\in\T$,
\[
 h(z,d_\Delta)=-p_\Delta(Z)-p_\Delta(\Sigma Z),
 \qquad
 h(d_\Delta,z)=-m_\Delta(Z)-m_\Delta(\Sigma^{-1}Z).
\]
\end{lemma}

\begin{proof}
Applying $\Hom(Z,-)$ to $\Delta$ gives the exact sequence
\[
\Hom(Z,\Sigma^{-1}Y)\xrightarrow{u_0}\Hom(Z,X)
\xrightarrow{u_1}\Hom(Z,L)\xrightarrow{u_2}\Hom(Z,Y)
\xrightarrow{u_3}\Hom(Z,\Sigma X).
\]
By exactness,
\[
\begin{aligned}
\dim_{\bb F_q}\Hom(Z,X)
 &=\dim_{\bb F_q}\im u_0+\dim_{\bb F_q}\im u_1,\\
\dim_{\bb F_q}\Hom(Z,L)
 &=\dim_{\bb F_q}\im u_1+\dim_{\bb F_q}\im u_2,\\
\dim_{\bb F_q}\Hom(Z,Y)
 &=\dim_{\bb F_q}\im u_2+\dim_{\bb F_q}\im u_3.
\end{aligned}
\]
Consequently,
\[
\begin{aligned}
&h(z,d_\Delta)
 =h(Z,L)-h(Z,X)-h(Z,Y)\\
 &=(\dim_{\bb F_q}\im u_1+\dim_{\bb F_q}\im u_2)- (\dim_{\bb F_q}\im u_0+\dim_{\bb F_q}\im u_1)
 -(\dim_{\bb F_q}\im u_2+\dim_{\bb F_q}\im u_3)\\
 &=-\dim_{\bb F_q}\im u_0-\dim_{\bb F_q}\im u_3=-p_\Delta(\Sigma Z)-p_\Delta(Z).
\end{aligned}
\]
By definition,
\[
 \dim_{\bb F_q}\im u_3=p_\Delta(Z).
\]
The suspension identifies $\im u_0$ with the image defining $p_\Delta(\Sigma Z)$.

Similarly, applying $\Hom(-,Z)$ gives the exact sequence
\[
\Hom(\Sigma X,Z)\xrightarrow{v_0}\Hom(Y,Z)
\xrightarrow{v_1}\Hom(L,Z)\xrightarrow{v_2}\Hom(X,Z)
\xrightarrow{v_3}\Hom(\Sigma^{-1}Y,Z).
\]
The same dimension calculation yields
\[
\begin{aligned}
& h(d_\Delta,z)=h(L,Z)-h(X,Z)-h(Y,Z)\\
 &=-\dim_{\bb F_q}\im v_0-\dim_{\bb F_q}\im v_3=-m_\Delta(\Sigma^{-1}Z)-m_\Delta(Z),
\end{aligned}
\]
where the two image dimensions are identified with the indicated values of $m_\Delta$ via the suspension equivalence.
\end{proof}

\begin{proposition}\label{prop:rank-reciprocity}
For any two distinguished triangles $\Delta$ and $\Delta'$, one has
\[
 p_\Delta(d_{\Delta'})=m_{\Delta'}(d_\Delta).
\]
Consequently, after bilinear extension to $\Gamma$, for all $\alpha,\beta\in\Gamma$,
\[
 p_\alpha(d_\beta)=m_\beta(d_\alpha).
\]
Thus
\begin{equation}\label{eq:c-form}
 c(\alpha,\beta):=p_\alpha(d_\beta)=m_\beta(d_\alpha)
\end{equation}
defines an integral bilinear form on $\Gamma$, and
\begin{equation}\label{eq:rho-skew}
 c(\alpha,\beta)-c(\beta,\alpha)=\rho_\alpha(d_\beta).
\end{equation}
\end{proposition}

\begin{proof}
Take two distinguished triangles
\[
 \Delta:\ X\xrightarrow{f}L\xrightarrow{g}Y\xrightarrow{\delta}\Sigma X,
 \qquad
 \Delta':\ X'\xrightarrow{f'}L'\xrightarrow{g'}Y'\xrightarrow{\delta'}\Sigma X'.
\]
Write $\alpha=\gamma_\Delta=(d_\Delta,p_\Delta,m_\Delta)$ and
$\beta=\gamma_{\Delta'}=(d_{\Delta'},p_{\Delta'},m_{\Delta'})$.
For every object $Z$, set
\[
 P_Z=\im\bigl(\Hom(Z,Y)\xrightarrow{\delta\circ-}\Hom(Z,\Sigma X)\bigr),
\]
\[
 M_Z=\im\bigl(\Hom(X',Z)\xrightarrow{s\mapsto(\Sigma s)\delta'}\Hom(Y',\Sigma Z)\bigr).
\]
Thus $\dim P_Z=p_\Delta(Z)$ and $\dim M_Z=m_{\Delta'}(Z)$. Hom-exactness also gives
\[
 P_Z=\ker\bigl(\Hom(Z,\Sigma X)\xrightarrow{(\Sigma f)\circ-}\Hom(Z,\Sigma L)\bigr),
\]
\[
 M_Z=\ker\bigl(\Hom(Y',\Sigma Z)\xrightarrow{-\circ g'}\Hom(L',\Sigma Z)\bigr).
\]
Consider the finite-dimensional vector space
\[
 S=\{(t,v)\in\Hom(L',\Sigma X)\oplus\Hom(Y',\Sigma L): (\Sigma f)t=vg'\}.
\]
Set $H=\Hom(Y',\Sigma X)$ and
\[
 r=\dim_{\bb F_q}\im\Bigl(\Hom(X',Y)\longrightarrow\Hom(Y',\Sigma^2X),\quad
 s\longmapsto(\Sigma\delta)(\Sigma s)\delta'\Bigr).
\]
There are two natural maps
\[
 \pi_1:S\longrightarrow P_{X'},\quad (t,v)\longmapsto tf',
 \qquad
 \pi_2:S\longrightarrow M_Y,\quad (t,v)\longmapsto(\Sigma g)v.
\]
They are well-defined by the triangle relations. By the first map and its kernel, Hom-exactness gives
\[
 \dim S=p_\Delta(X')-r+\dim H+m_{\Delta'}(L)-m_{\Delta'}(X).
\]
Similarly, the second map gives
\[
 \dim S=m_{\Delta'}(Y)-r+\dim H+p_\Delta(L')-p_\Delta(Y').
\]
Comparing these expressions and cancelling $r$ and $\dim H$ yields
\[
 p_\Delta([L']_{\mathrm{sp}}-[X']_{\mathrm{sp}}-[Y']_{\mathrm{sp}})
 =m_{\Delta'}([L]_{\mathrm{sp}}-[X]_{\mathrm{sp}}-[Y]_{\mathrm{sp}}),
\]
which is the desired identity for actual triangle data. Bilinearity extends it to all $\alpha,\beta\in\Gamma$. Equation \eqref{eq:rho-skew} follows by interchanging $\alpha$ and $\beta$.
\end{proof}

\subsection{Spaces of connecting morphisms}

The octahedral axiom is used essentially in the following comparison of two successive extensions. In particular, Lemma~\ref{lem:matched-lifts} uses a good fill-in of a morphism of triangles to compare the middle terms of the two second-step triangles. This is the point at which the argument below uses (TR4). Section 5 will replace this octahedral argument by a defect-functor argument and thereby treat pretriangulated categories that need not satisfy (TR4). 

Recall that a distinguished triangle $\Delta$ determines the datum $\gamma_\Delta=(d_\Delta,p_\Delta,m_\Delta)$. We compare the two ways of forming successive extensions, recording both the final middle object and the sum of the data of the two triangles involved.

Fix triangles
\begin{align}
 \Delta_a:&\quad X\xrightarrow{f}L\xrightarrow{g}Y\xrightarrow{a}\Sigma X,\label{eq:triangle-a}\\
 \Delta_b:&\quad Y\xrightarrow{i}N\xrightarrow{j}Z\xrightarrow{b}\Sigma Y.\label{eq:triangle-b}
\end{align}
We use the connecting morphism as a subscript for the data of a triangle, thus for example, $\gamma_a=\gamma_{\Delta_a}$. Set
\[
 H=\Hom(Z,\Sigma X),
\]
\[
 A=\im\bigl(\Hom(Z,Y)\xrightarrow{a\circ-}H\bigr),
 \qquad
 B=\im\bigl(\Hom(Y,X)\xrightarrow{s\mapsto(\Sigma s)b}H\bigr).
\]
By definition,
\[
 \dim A=p_a(Z),\qquad \dim B=m_b(X).
\]

The two spaces of second-step connecting morphisms are
\[
 \cL=\{\eta:Z\to\Sigma L\mid (\Sigma g)\eta=b\},
 \qquad
 \cR=\{\theta:N\to\Sigma X\mid\theta i=a\}.
\]
The actions of Hom functors on $\Delta_a$ and $\Delta_b$ give
\[
 \cL\ne\varnothing\quad\Longleftrightarrow\quad(\Sigma a)b=0
 \quad\Longleftrightarrow\quad\cR\ne\varnothing.
\]
We henceforth assume $(\Sigma a)b=0$. 
For $\eta\in\mathcal L$, choose a distinguished triangle
\[
 L\xrightarrow{u}M\xrightarrow{v}Z
 \xrightarrow{\eta}\Sigma L.
\]
Applying the octahedral axiom to the composable morphisms
$X\xrightarrow{f}L\xrightarrow{u}M$ and identifying the
triangle with connecting morphism $(\Sigma g)\eta=b$
with $\Delta_b$, we obtain the following commutative
diagram with distinguished rows and columns.
\begin{equation}\label{eq:octahedron}
\begin{tikzcd}[row sep=2.4em,column sep=3.7em]
 X \arrow[r,equal] \arrow[d,"f"']
   & X \arrow[r] \arrow[d,"s"]
   & 0 \arrow[r] \arrow[d]
   & \Sigma X \arrow[d,"\Sigma f"] \\
 L \arrow[r,"u"] \arrow[d,"g"']
   & M \arrow[r,"v"] \arrow[d,"r"]
   & Z \arrow[r,"\eta"] \arrow[d,equal]
   & \Sigma L \arrow[d,"\Sigma g"] \\
 Y \arrow[r,"i"] \arrow[d,"a"']
   & N \arrow[r,"j"] \arrow[d,"\theta"]
   & Z \arrow[r,"b"] \arrow[d]
   & \Sigma Y \arrow[d,"-\Sigma a"] \\
 \Sigma X \arrow[r,equal]
   & \Sigma X \arrow[r]
   & 0 \arrow[r]
   & \Sigma^2 X
\end{tikzcd}
\end{equation}

The second row and the second column of
\eqref{eq:octahedron} have the same middle term $M$.
Moreover, the octahedral axiom gives
\[
 \theta i=a,\qquad
 (\Sigma f)\theta=\eta j,\qquad
 (\Sigma g)\eta=b.
\]
In particular, $\theta\in\mathcal R$.

For any base points $\eta_0\in\cL$ and $\theta_0\in\cR$, consider the affine maps
\[
 H\longrightarrow\cL,\quad t\longmapsto\eta_0+(\Sigma f)t,
 \qquad
 H\longrightarrow\cR,\quad t\longmapsto\theta_0+t j.
\]
For every $\eta\in\cL$, we have $(\Sigma g)(\eta-\eta_0)=0$. Exactness of
\[
 H\xrightarrow{(\Sigma f)\circ-}\Hom(Z,\Sigma L)
 \xrightarrow{(\Sigma g)\circ-}\Hom(Z,\Sigma Y)
\]
therefore gives $\eta-\eta_0=(\Sigma f)t$ for some $t\in H$. Thus the first affine map is surjective. Moreover, exactness at $H$ gives
\[
 \ker((\Sigma f)\circ-)=\im(a\circ-)=A.
\]
Consequently, two elements of $H$ have the same image in $\cL$ if and only if their difference lies in $A$, so every fibre is a coset of $A$. Similarly, the second affine map is surjective and its fibres are cosets of
\[
 \ker(-\circ j)=\im\bigl(\Hom(\Sigma Y,\Sigma X)\xrightarrow{-\circ b}H\bigr)=B.
\]
Choosing base points therefore identifies $\cL$ and $\cR$ with the affine spaces $H/A$ and $H/B$, respectively.

\begin{lemma}\label{lem:matched-lifts}
For every $\eta_0\in\cL$, there exists $\theta_0\in\cR$ such that for every $t\in H$, the morphisms
\[
 \eta_t=\eta_0+(\Sigma f)t,\qquad \theta_t=\theta_0+t j
\]
satisfy
\[
 \theta_t i=a,\qquad (\Sigma f)\theta_t=\eta_tj,\qquad (\Sigma g)\eta_t=b,
\]
and
\[
 M_{\eta_t}\simeq M_{\theta_t},
 \qquad
 \gamma_a+\gamma_{\eta_t}=\gamma_b+\gamma_{\theta_t},
\]
where $M_\eta$ denotes the middle term of a triangle $L\to M_\eta\to Z\xrightarrow{\eta}\Sigma L$, and $M_\theta$ denotes the middle term of a triangle $X\to M_\theta\to N\xrightarrow{\theta}\Sigma X$.
\end{lemma}

\begin{proof}
The first three identities follow from the definitions and the choice of a compatible lift. To arrange the compatibility of the middle terms, use the good-fill-in theorem for morphisms of distinguished triangles 
by Neeman \cite[Proposition 1.4.6]{Neeman} (see also Christensen--Frankland \cite{ChristensenFrankland}), one can choose $\theta_0$ so that the commutative diagram
\[
\begin{tikzcd}[column sep=large,row sep=large]
Y \ar[r,"i"] \ar[d,equal] & N \ar[r,"j"] \ar[d,"\theta_0"] & Z \ar[r,"b"] \ar[d,"-\eta_0"] & \Sigma Y \ar[d,equal]\\
Y \ar[r,"a"] & \Sigma X \ar[r,"-\Sigma f"] & \Sigma L \ar[r,"-\Sigma g"] & \Sigma Y
\end{tikzcd}
\]
is a good morphism of triangles. Changing $t\in H$ changes this morphism by a chain homotopy, so it remains good for every $t$. Its mapping-cone triangle has first term the cone of the identity of $Y$, hence zero.
Consequently the cones of $\theta_t$ and $-\eta_t$ are isomorphic. Rotating the triangles defining $M_{\theta_t}$ and $M_{\eta_t}$ identifies these cones with $\Sigma M_{\theta_t}$ and $\Sigma M_{\eta_t}$, respectively. Since $\Sigma$ is an equivalence, $M_{\eta_t}\simeq M_{\theta_t}$.

For the rank identities, fix $U\in\T$. For a morphism $s:V\to W$, write
\[
 s_*:\Hom(U,V)\longrightarrow\Hom(U,W)
\]
for postcomposition by $s$. The three commutative squares give
\[
 (\theta_t)_*i_*=a_*,\qquad
 (\eta_t)_*j_*=(\Sigma f)_*(\theta_t)_*,\qquad
 (\Sigma g)_*(\eta_t)_*=b_*.
\]
Exactness gives $\ker b_* =\im j_*$ and $\ker(\Sigma f)_*=\im a_*$. Moreover, $\im a_*\subseteq\im(\theta_t)_*$ because $a=\theta_t i$. Rank--nullity therefore yields
\begin{align*}
 &\rk(\eta_t)_*
 =\rk b_*+\rk\bigl((\eta_t)_*|_{\ker b_*}\bigr)=\rk b_*+\rk((\Sigma f)_*(\theta_t)_*)\\
 &=\rk b_*+\rk(\theta_t)_*-\dim\bigl(\im(\theta_t)_*\cap\ker(\Sigma f)_*\bigr)=\rk b_*+\rk(\theta_t)_*-\rk a_*.
\end{align*}
By the definition of $p$, this is
\[
 p_a(U)+p_{\eta_t}(U)=p_b(U)+p_{\theta_t}(U).
\]
Applying the dual argument to $\Hom(-,\Sigma U)$ gives
\[
 m_a(U)+m_{\eta_t}(U)=m_b(U)+m_{\theta_t}(U).
\]
Finally, the isomorphism of the middle terms gives
\[
 d_a+d_{\eta_t}=[M_{\eta_t}]_{\mathrm{sp}}-[X]_{\mathrm{sp}}-[Y]_{\mathrm{sp}}-[Z]_{\mathrm{sp}}
 =d_b+d_{\theta_t}.
\]
Combining the three identities proves the equality of triangle data.
\end{proof}

For a compatible pair $(a,b)$, a final middle term $M$
and a total triangle datum $\lambda\in\Gamma$, define
\begin{align*}
 \cL_{M,\lambda}(a,b)
 &=\{\eta\in\Hom(Z,\Sigma L)\mid
     (\Sigma g)\eta=b,\ M_\eta\simeq M,\
     \gamma_a+\gamma_\eta=\lambda\},\\
 \cR_{M,\lambda}(a,b)
 &=\{\theta\in\Hom(N,\Sigma X)\mid
     \theta i=a,\ M_\theta\simeq M,\
     \gamma_b+\gamma_\theta=\lambda\}.
\end{align*}
Write
\[
 N_{\cL}^{M,\lambda}(a,b)=|\cL_{M,\lambda}(a,b)|,
 \qquad
 N_{\cR}^{M,\lambda}(a,b)=|\cR_{M,\lambda}(a,b)|.
\]

\begin{proposition}\label{prop:weighted-fibre}
For every compatible pair $(a,b)$, every final middle term $M$ and every total triangle datum $\lambda\in\Gamma$, one has
\begin{equation}\label{eq:weighted-fibre}
 q^{p_a(Z)}N_{\cL}^{M,\lambda}(a,b)
 =q^{m_b(X)}N_{\cR}^{M,\lambda}(a,b).
\end{equation}
\end{proposition}

\begin{proof}
Choose the base points as in Lemma~\ref{lem:matched-lifts}. For every $t\in H$, the lifts $\eta_t,\theta_t$ have the same final middle term up to isomorphism and the same total triangle datum. Consequently,
\[
 \{t\in H:\eta_t\in\cL_{M,\lambda}(a,b)\}
 =\{t\in H:\theta_t\in\cR_{M,\lambda}(a,b)\}.
\]
The left-hand set has cardinality $q^{\dim A}N_{\cL}^{M,\lambda}(a,b)$, since every fibre of $t\mapsto\eta_t$ is a coset of $A$. The right-hand set has cardinality $q^{\dim B}N_{\cR}^{M,\lambda}(a,b)$, since every fibre of $t\mapsto\theta_t$ is a coset of $B$. By using $\dim A=p_a(Z)$ and $\dim B=m_b(X)$, we complete the proof of~\eqref{eq:weighted-fibre}.
\end{proof}


\section{Hall algebra and the Drinfeld dual}

We retain the triangulated-category assumption imposed at the beginning of Section 2.2. In this section, we define an associative Hall algebra associated with $\T$ and its Drinfeld dual. We first deduce from the weighted fibre identity a two-step counting formula.

\subsection{Refined two-step triangle counts}

For $U,V,W\in\T$ and $\gamma\in\Gamma$, set
\[
 N_{UV}^{W,\gamma}
 =\bigl|\{\xi\in\Hom(V,\Sigma U):W_\xi\simeq W,\ \gamma_\xi=\gamma\}\bigr|,
\]
where $U\to W_\xi\to V\xrightarrow{\xi}\Sigma U$ is a distinguished triangle. Fix $X,Y,Z,M\in\T$ and $\lambda\in\Gamma$. For each $a:Y\to\Sigma X$ and $b:Z\to\Sigma Y$, choose triangles
\[
 X\longrightarrow L_a\longrightarrow Y\xrightarrow{a}\Sigma X,
 \qquad
 Y\longrightarrow N_b\longrightarrow Z\xrightarrow{b}\Sigma Y.
\]

\begin{proposition}\label{prop:two-step}
For every $X,Y,Z,M\in\T$ and $\lambda\in\Gamma$, we have
\begin{equation}\label{eq:two-step}
\sum_{\substack{[L],\,\gamma_1,\gamma_2\in\Gamma\\
                   \gamma_1+\gamma_2=\lambda}}
 q^{p_{\gamma_1}(Z)}N_{XY}^{L,\gamma_1}N_{LZ}^{M,\gamma_2}\\
\qquad=\sum_{\substack{[N],\,\gamma_1,\gamma_2\in\Gamma\\
                   \gamma_1+\gamma_2=\lambda}}
 q^{m_{\gamma_1}(X)}N_{YZ}^{N,\gamma_1}N_{XN}^{M,\gamma_2}.
\end{equation}
\end{proposition}

\begin{proof}
Use fixed representatives of object isomorphism classes. For each $a:Y\to\Sigma X$ and $b:Z\to\Sigma Y$, choose distinguished triangles
\[
 X\longrightarrow L_a\longrightarrow Y\xrightarrow{a}\Sigma X,
 \qquad
 Y\longrightarrow N_b\longrightarrow Z\xrightarrow{b}\Sigma Y,
\]
with $L_a$ and $N_b$ among the chosen representatives. By definition,
\[
 N_{L_aZ}^{M,\lambda-\gamma_a}
 =\bigl|\{\eta\in\Hom(Z,\Sigma L_a):M_\eta\simeq M,\ \gamma_\eta=\lambda-\gamma_a\}\bigr|.
\]
Each such $\eta$ determines $b=(\Sigma g_a)\eta$, and $(\Sigma a)b=0$ because $(\Sigma a)(\Sigma g_a)=0$. Thus, as $b$ ranges over compatible connecting morphisms, the sets $\cL_{M,\lambda}(a,b)$ form a disjoint partition of the set above. Taking cardinalities gives
\[
 N_{L_aZ}^{M,\lambda-\gamma_a}
 =\sum_{\substack{b:Z\to\Sigma Y\\(\Sigma a)b=0}}
 N_{\cL}^{M,\lambda}(a,b).
\]
Similarly, for fixed $b$, each $\theta:N_b\to\Sigma X$ determines $a=\theta i_b$, and hence
\[
 N_{XN_b}^{M,\lambda-\gamma_b}
 =\sum_{\substack{a:Y\to\Sigma X\\(\Sigma a)b=0}}
 N_{\cR}^{M,\lambda}(a,b).
\]
By multiplying the first identity by $q^{p_{\gamma_a}(Z)}$ and the second by $q^{m_{\gamma_b}(X)}$, summing over $a$ and $b$ and applying Proposition~\ref{prop:weighted-fibre}, we can  prove~\eqref{eq:two-step}.
\end{proof}

\subsection{The definition of Hall algebra}

Set $B=\bb Z[1/q]$ and define the free $B$-module
\[
 \cH_q(\T)=\bigoplus_{\alpha\in\Gamma,\ [X]\in\Iso(\T)}Bv_{\alpha,X}.
\]
For $x=[X]_{\mathrm{sp}}$ and $y=[Y]_{\mathrm{sp}}$, define a $B$-bilinear multiplication by
\begin{equation}\label{eq:hall-product}
 v_{\alpha,X}*v_{\beta,Y}
 =q^{-c(\alpha,\beta)+m_\beta(x)+p_\alpha(y)}
 \sum_{[L]\in\Iso(\T),\ \gamma\in\Gamma}
 N_{XY}^{L,\gamma}v_{\alpha+\beta+\gamma,L}.
\end{equation}
The sum is finite because for fixed $X$ and $Y$, only finitely many pairs $([L],\gamma)$ have nonzero count. By the definition of $N_{XY}^{L,\gamma}$, we have
\[
 \sum_{[L],\gamma}N_{XY}^{L,\gamma}v_{\alpha+\beta+\gamma,L}
 =\sum_{\xi\in\Hom(Y,\Sigma X)}v_{\alpha+\beta+\gamma_\xi,L_\xi}.
\]
The following theorem is the first main theorem.

\begin{theorem}\label{thm:associativity}
The $B$-module $\cH_q(\T)$, equipped with the multiplication \eqref{eq:hall-product}, is an associative unital $B$-algebra with unit $v_{0,0}$.
\end{theorem}

\begin{proof}
By bilinearity, it suffices to verify associativity on basis vectors. Fix $v_{\alpha,X}$, $v_{\beta,Y}$ and $v_{\kappa,Z}$, and write
\[
 x=[X]_{\mathrm{sp}},\qquad y=[Y]_{\mathrm{sp}},\qquad z=[Z]_{\mathrm{sp}}.
\]
Fix an object $M$ and $\lambda\in\Gamma$. We compare the coefficients of $v_{\alpha+\beta+\kappa+\lambda,M}$ in the two association orders. Set
\begin{align*}
 E_0={}&-c(\alpha,\beta)-c(\alpha,\kappa)-c(\beta,\kappa)+m_\beta(x)+m_\kappa(x)+m_\kappa(y)
 +p_\alpha(y)+p_\alpha(z)+p_\beta(z).
\end{align*}

\smallskip\noindent\emph{The left side product $(v_{\alpha,X}*v_{\beta,Y})*v_{\kappa,Z}$.}
Expanding the first multiplication by definition gives
\[
 v_{\alpha,X}*v_{\beta,Y}
 =q^{-c(\alpha,\beta)+m_\beta(x)+p_\alpha(y)}
 \sum_{[L],\gamma_1}N_{XY}^{L,\gamma_1}v_{\alpha+\beta+\gamma_1,L}.
\]
For a contributing pair $(L,\gamma_1)$, we have
\[
 l:=[L]_{\mathrm{sp}}=x+y+d_{\gamma_1}.
\]
The second multiplication is
\[
 v_{\alpha+\beta+\gamma_1,L}*v_{\kappa,Z}
 =q^{-c(\alpha+\beta+\gamma_1,\kappa)+m_\kappa(l)+p_{\alpha+\beta+\gamma_1}(z)}
 \sum_{[M'],\gamma_2}N_{LZ}^{M',\gamma_2}v_{\alpha+\beta+\kappa+\gamma_1+\gamma_2,M'}.
\]
Thus the total exponent corresponding to the first triangle datum $\gamma_1$ is
\[
 E_L=-c(\alpha,\beta)+m_\beta(x)+p_\alpha(y)
 -c(\alpha+\beta+\gamma_1,\kappa)+m_\kappa(l)
   +p_{\alpha+\beta+\gamma_1}(z).
\]
By bilinearity of $c$, additivity of $p,m$, and $l=x+y+d_{\gamma_1}$, this becomes
\[
 E_L=E_0+p_{\gamma_1}(z)+m_\kappa(d_{\gamma_1})-c(\gamma_1,\kappa).
\]
The mixed-rank reciprocity identity gives $c(\gamma_1,\kappa)=m_\kappa(d_{\gamma_1})$. Consequently,
\[
 E_L=E_0+p_{\gamma_1}(z).
\]
It follows that the coefficient of $v_{\alpha+\beta+\kappa+\lambda,M}$ in $(v_{\alpha,X}*v_{\beta,Y})*v_{\kappa,Z}$ is
\begin{equation}\label{eq:left-assoc-coeff}
 q^{E_0}
 \sum_{\substack{[L],\gamma_1+\gamma_2=\lambda}}
 q^{p_{\gamma_1}(z)}N_{XY}^{L,\gamma_1}N_{LZ}^{M,\gamma_2}.
\end{equation}

\smallskip\noindent\emph{The right side product $v_{\alpha,X}*(v_{\beta,Y}*v_{\kappa,Z})$.}
Similarly, the first multiplication gives
\[
 v_{\beta,Y}*v_{\kappa,Z}
 =q^{-c(\beta,\kappa)+m_\kappa(y)+p_\beta(z)}
 \sum_{[N],\gamma_1}N_{YZ}^{N,\gamma_1}v_{\beta+\kappa+\gamma_1,N}.
\]
For a contributing pair $(N,\gamma_1)$, set
\[
 n:=[N]_{\mathrm{sp}}=y+z+d_{\gamma_1}.
\]
The second multiplication contributes the exponent
\[
 -c(\alpha,\beta+\kappa+\gamma_1)
 +m_{\beta+\kappa+\gamma_1}(x)+p_\alpha(n).
\]
Hence the total exponent is
\[
 E_R=-c(\beta,\kappa)+m_\kappa(y)+p_\beta(z)\\
 -c(\alpha,\beta+\kappa+\gamma_1)
 +m_{\beta+\kappa+\gamma_1}(x)+p_\alpha(n).
\]
Expanding as above gives
\[
 E_R=E_0+m_{\gamma_1}(x)+p_\alpha(d_{\gamma_1})-c(\alpha,\gamma_1).
\]
By the definition of $c$, $c(\alpha,\gamma_1)=p_\alpha(d_{\gamma_1})$, so
\[
 E_R=E_0+m_{\gamma_1}(x).
\]
Therefore the coefficient of $v_{\alpha+\beta+\kappa+\lambda,M}$ in $v_{\alpha,X}*(v_{\beta,Y}*v_{\kappa,Z})$ is
\begin{equation}\label{eq:right-assoc-coeff}
 q^{E_0}
 \sum_{\substack{[N],\gamma_1+\gamma_2=\lambda}}
 q^{m_{\gamma_1}(x)}N_{YZ}^{N,\gamma_1}N_{XN}^{M,\gamma_2}.
\end{equation}
The expressions \eqref{eq:left-assoc-coeff} and \eqref{eq:right-assoc-coeff} agree by Proposition~\ref{prop:two-step}. This proves associativity.

Finally, the only connecting morphisms in $\Hom(X,\Sigma0)$ and $\Hom(0,\Sigma X)$ are zero morphisms. Their associated triangles are split, with middle term $X$ and triangle datum zero. Since the scalar exponents also vanish when one factor is $v_{0,0}$, we obtain
\[
 v_{0,0}*v_{\alpha,X}=v_{\alpha,X}=v_{\alpha,X}*v_{0,0}.
\]
Thus $v_{0,0}$ is the unit.
\end{proof}

\subsection{Cartan normal form}

Set $K_\alpha=v_{\alpha,0}$ and $e_X=v_{0,X}$. Direct substitution in \eqref{eq:hall-product} gives
\[
 K_\alpha e_X=q^{p_\alpha(x)}v_{\alpha,X},
 \qquad
 e_XK_\alpha=q^{m_\alpha(x)}v_{\alpha,X}.
\]
Consequently,
\begin{equation}\label{eq:cartan-normal}
 v_{\alpha,X}=q^{-p_\alpha(x)}K_\alpha e_X
 =q^{-m_\alpha(x)}e_XK_\alpha,
\end{equation}
and the Cartan and object relations are
\begin{align}
 K_\alpha K_\beta&=q^{-c(\alpha,\beta)}K_{\alpha+\beta},\label{eq:cartan-cart}\\
 K_\alpha e_X&=q^{\rho_\alpha(x)}e_XK_\alpha,\label{eq:cartan-object}\\
 e_Xe_Y&=\sum_{\xi\in\Hom(Y,\Sigma X)}
 q^{-p_{\gamma_\xi}([L_\xi]_{\mathrm{sp}})}K_{\gamma_\xi}e_{L_\xi}.
 \label{eq:object-product}
\end{align}

\begin{proposition}\label{prop:cartan-free}
Let
\[
 C_q(\T)=\bigoplus_{\alpha\in\Gamma}BK_\alpha.
\]
Then $C_q(\T)$ is a unital subalgebra of $\cH_q(\T)$, with multiplication
\[
 K_\alpha K_\beta=q^{-c(\alpha,\beta)}K_{\alpha+\beta}.
\]
In particular, it is the twisted group algebra of $\Gamma$ associated with the cocycle $q^{-c}$. Moreover, $\cH_q(\T)$ is a free left and right $C_q(\T)$-module, with the object vectors $\{e_X:[X]\in\Iso(\T)\}$ as bases. Explicitly,
\[
 \cH_q(\T)=\bigoplus_{[X]\in\Iso(\T)}C_q(\T)e_X
 =\bigoplus_{[X]\in\Iso(\T)}e_XC_q(\T).
\]
\end{proposition}

\begin{proof}
The Cartan multiplication shows that $C_q(\T)$ is a subalgebra containing the unit. By \eqref{eq:cartan-normal}, for every $\alpha\in\Gamma$ and every object $X$,
\[
 K_\alpha e_X=q^{p_\alpha(x)}v_{\alpha,X},
 \qquad
 e_XK_\alpha=q^{m_\alpha(x)}v_{\alpha,X}.
\]
Since these powers of $q$ are invertible in $B$, both families
\[
 \{K_\alpha e_X\}_{\alpha,X},\qquad
 \{e_XK_\alpha\}_{\alpha,X}
\]
are $B$-bases of $\cH_q(\T)$. The asserted free-module decompositions follow.
\end{proof}

\subsection{A PBW basis}

Set $\varepsilon(X)=\dim_k\operatorname{End}_{\mathcal T}(X)$.

\begin{lemma}\label{lem:end-dimension}
Let
$\Delta\colon X\to L\to Y\xrightarrow{\delta}\Sigma X$
be a non-split distinguished triangle. Then
\[
 \varepsilon(L\oplus Z)<\varepsilon(X\oplus Y\oplus Z)
\]
for every $Z\in\mathcal T$.
\end{lemma}

\begin{proof}
Set $U=X\oplus Y\oplus Z$ and $V=L\oplus Z$.
Since $d_\Delta=[V]_{\rm sp}-[U]_{\rm sp}$,
Lemma~2.1 gives
\[
\begin{aligned}
 \varepsilon(U)-\varepsilon(V)=-h(U,d_\Delta)-h(d_\Delta,V)
 \geq p_\Delta(U)\geq p_\Delta(Y)>0,
\end{aligned}
\]
where the last inequality follows from
$\delta\circ 1_Y=\delta\ne 0$.
\end{proof}

Let $\prec$ be the transitive relation on
$\operatorname{Iso}(\mathcal T)$ generated by
\[
 L\oplus Z\prec X\oplus Y\oplus Z
\]
for all non-split distinguished triangles
$X\to L\to Y\to\Sigma X$ and all $Z\in\mathcal T$.
By Lemma~\ref{lem:end-dimension}, $L\prec X$ implies
$\varepsilon(L)<\varepsilon(X)$. Thus $\prec$ is
irreflexive and hence a strict partial order which is compatible
with direct sums by construction.

Independently, fix a total order on the isomorphism classes of
indecomposable objects of $\mathcal T$.
For
\[
 X\simeq I_1^{\oplus n_1}\oplus\cdots\oplus
 I_s^{\oplus n_s},\qquad I_1<\cdots<I_s,
\]
set
\[
 P_X=e_{I_1}^{n_1}\cdots e_{I_s}^{n_s},
 \qquad P_0=1.
\]

\begin{theorem}\label{thm:pbw}
For every total order as above, we have
\[
 P_X=e_X+
 \sum_{\substack{\alpha\in\Gamma\\L\prec X}}
 a_{\alpha,L}^X K_\alpha e_L,
\]
with finitely many nonzero coefficients
$a_{\alpha,L}^X\in B$.
Consequently,
\[
 \{K_\alpha P_X\mid
   \alpha\in\Gamma,\ [X]\in\operatorname{Iso}(\mathcal T)\}
\]
is a $B$-basis of $\mathcal H_q(\mathcal T)$.
\end{theorem}

\begin{proof}
Write $C=\mathcal C_q(\mathcal T)$ and set
\[
 F_{\prec X}=\bigoplus_{L\prec X}Ce_L.
\]
By (3.8), we have
\[
 e_Xe_Y-e_{X\oplus Y}\in F_{\prec X\oplus Y}.
\]
The compatibility of $\prec$ with direct sums gives
\[
 F_{\prec X}e_Y\subseteq F_{\prec X\oplus Y}.
\]
Induction on $r$ therefore yields
\[
 e_{X_1}\cdots e_{X_r}-e_{X_1\oplus\cdots\oplus X_r}
 \in F_{\prec X_1\oplus\cdots\oplus X_r}
\]
for arbitrary objects $X_1,\ldots,X_r$.
In particular, $P_X-e_X\in F_{\prec X}$.

By Proposition~3.2, the elements $e_X$ form a left
$C$-basis of $\mathcal H_q(\mathcal T)$.
Since $L\prec X$ implies $\varepsilon(L)<\varepsilon(X)$,
the above expansion is unitriangular with respect to
$\varepsilon$. Hence the elements $P_X$ also form
a left $C$-basis.
The assertion follows from
$C=\bigoplus_{\alpha\in\Gamma}BK_\alpha$.
\end{proof}

\subsection{The Riedtmann-Peng formula for triangulated categories}
\label{subsec:rp-tri}

We compare the number of connecting morphisms in Theorem~\ref{thm:associativity} with the
numbers of first and second arrows, keeping the triangle datum $\gamma$
fixed. Write
$\mathcal T(U,V)=\operatorname{Hom}_{\mathcal T}(U,V)$,
$h(U,V)=\dim_k\mathcal T(U,V)$ and $a_U=|\operatorname{Aut}U|$.

Fix $X,L,Y\in\mathcal T$ and $\gamma\in\Gamma$. Let
$$W_\gamma=W_\gamma(X,L,Y)=\{(f,g,\delta)|  \Delta\colon X\xrightarrow{f}L\xrightarrow{g}Y
                  \xrightarrow{\delta}\Sigma X \text{ is a distinguished triangle of datum } \gamma \}. $$
The three coordinate projections $\pi_f,\pi_g,\pi_\delta$ take values in $\mathcal T(X,L)$,
$\mathcal T(L,Y)$ and $\mathcal T(Y,\Sigma X)$, respectively. Set
\[
 S_{XL}^{Y,\gamma}=|\pi_f(W_\gamma)|,\qquad
 R_{LY}^{X,\gamma}=|\pi_g(W_\gamma)|,\qquad
 N_{XY}^{L,\gamma}=|\pi_\delta(W_\gamma)|.
\]
The last number agrees with the notation of Section~3.1. All three
counts use the displayed orientation of $\Delta$.

\begin{lemma}\label{lem:rp-fibres}
The fibres over the images of $\pi_f$, $\pi_\delta$ and $\pi_g$ are
the orbits of $\operatorname{Aut}Y$, $\operatorname{Aut}L$ and
$\operatorname{Aut}X$, respectively. Thus
\begin{equation}\label{eq:rp-projections}
\begin{tikzcd}[column sep=1.9em,row sep=2.1em]
 & W_\gamma
   \arrow[dl,two heads,"\pi_f"']
   \arrow[d,two heads,"\pi_\delta"]
   \arrow[dr,two heads,"\pi_g"] & \\
 \operatorname{im}\pi_f\simeq W_\gamma/\operatorname{Aut}Y
 &\operatorname{im}\pi_\delta\simeq W_\gamma/\operatorname{Aut}L
 &\operatorname{im}\pi_g\simeq W_\gamma/\operatorname{Aut}X .
\end{tikzcd}
\end{equation}
\end{lemma}

\begin{proof}
The group $\operatorname{Aut}X\times\operatorname{Aut}L
\times\operatorname{Aut}Y$ acts by
\[
 (u,v,w)\cdot(f,g,\delta)
   =\bigl(vfu^{-1},\,wgv^{-1},\,(\Sigma u)\delta w^{-1}\bigr).
\]
The split difference is unchanged. Replacing $\delta$ by
$(\Sigma u)\delta w^{-1}$ composes the maps defining $p$ and $m$
with isomorphisms, so the action preserves $\gamma$.

Suppose $(f,g,\delta)$ and $(f,g',\delta')$ have the same first arrow.
By \textup{(TR3)}, the identities on $X$ and $L$ extend to a morphism
of triangles $(1_X,1_L,w)$. Applying $\mathcal T(T,-)$ and the five
lemma shows that $\mathcal T(T,w)$ is invertible for every $T$, so
$w$ is invertible. Thus $g'=wg$ and $\delta'=\delta w^{-1}$.
Conversely, $f$ is stable under the action of $\operatorname{Aut}Y$.

For a common second arrow $g$, rotate once and apply the same argument
to the identities on $L$ and $Y$. Since $\Sigma$ is fully faithful, the third isomorphism is $\Sigma u$
for some $u\in\operatorname{Aut}X$. Commutativity gives
$\delta'=(\Sigma u)\delta$ and $(-\Sigma f')(\Sigma u)=-\Sigma f$,
so $f'=fu^{-1}$. For a common $\delta$, rotate twice and use the
identities on $Y$ and $\Sigma X$. The third isomorphism $\Sigma v$
then satisfies $(\Sigma v)(-\Sigma f)=-\Sigma f'$ and
$(-\Sigma g')(\Sigma v)=-\Sigma g$. Hence $f'=vf$ and $g'=gv^{-1}$.
The converse follows from the action formula.
\end{proof}

For the fixed objects and datum, define
\[
\begin{aligned}
 r_f&=h(L,L)-h(X,L)-h(Y,Y)+m_\gamma(L)+p_\gamma(Y),\\
 r_g&=h(L,L)-h(L,Y)-h(X,X)+p_\gamma(L)+m_\gamma(X).
\end{aligned}
\]
The subscripts indicate which arrow is counted on the right below.

\begin{theorem}\label{thm:rp-tri}
For all $X,L,Y\in\mathcal T$ and $\gamma\in\Gamma$, we have
\begin{equation}\label{eq:rp-tri}
 \frac{a_L}{a_Xa_Y}N_{XY}^{L,\gamma}
 =q^{r_f}\frac{S_{XL}^{Y,\gamma}}{a_X}
 =q^{r_g}\frac{R_{LY}^{X,\gamma}}{a_Y}.
\end{equation}
\end{theorem}

\begin{proof}
If $W_\gamma$ is empty, all three counts vanish. Otherwise fix
$\Delta=(f,g,\delta)\in W_\gamma$.

For each vertex $A$ of $\Delta$ define a subspace
$E_A\subseteq\operatorname{End}(A)$ by
\[
\begin{aligned}
 E_X&=\{u\mid fu=0,\ (\Sigma u)\delta=0\},\\
 E_L&=\{v\mid vf=0,\ gv=0\},\\
 E_Y&=\{w\mid wg=0,\ \delta w=0\}.
\end{aligned}
\]
Set $k_A(\Delta)=\dim_k E_A$. An automorphism $u'$ of $X$ fixes
$\Delta$ precisely when $fu'^{-1}=f$ and $(\Sigma u')\delta=\delta$,
or equivalently $u'-1_X\in E_X$. At $L$ the equations are $v'f=f$
and $gv'^{-1}=g$ and at $Y$ they are $w'g=g$ and $\delta w'^{-1}=\delta$.
Thus the stabilizer at $A$ is $(1_A+E_A)\cap\operatorname{Aut}A$.

Let $s\colon U\to V$ be either $f$ or $g$ and set $D_s=\mathcal T(V,U)$.
Write $D_s s=\{ds\mid d\in D_s\}$, and use the same convention for
$sD_s$ and $sD_s s$. In the sequence of consecutive arrows
$U'\xrightarrow{r}U\xrightarrow{s}V\xrightarrow{t}V'$ we have
$(r,t)=(-\Sigma^{-1}\delta,g)$ for $s=f$ and $(r,t)=(f,\delta)$ for $s=g$.
Exactness of $\mathcal T(-,U)$ and $\mathcal T(V,-)$ gives
\[
 D_s s=\{u\in\operatorname{End}(U)\mid ur=0\},\qquad
 sD_s=\{v\in\operatorname{End}(V)\mid tv=0\}.
\]
For $U=X$, the equation $ur=0$ is equivalent to $(\Sigma u)\delta=0$.
Imposing the remaining equations $su=0$ and $vs=0$ gives
\[
 E_U=\{ds\mid d\in D_s,\ sds=0\},\qquad
 E_V=\{sd\mid d\in D_s,\ sds=0\}.
\]
Since $(ds)^2=d(sds)=0$ and $(sd)^2=(sds)d=0$, every $e\in E_A$
satisfies $(1_A+e)^{-1}=1_A-e$. Hence the stabilizer is $1_A+E_A$
and has order $q^{k_A(\Delta)}$.

The same descriptions give two short exact sequences
\[
\begin{aligned}
 0&\longrightarrow E_U\longrightarrow D_s s
       \xrightarrow{s\circ-}sD_s s\longrightarrow0,\\
 0&\longrightarrow E_V\longrightarrow sD_s
       \xrightarrow{-\circ s}sD_s s\longrightarrow0.
\end{aligned}
\]
Both maps onto $sD_s s$ are surjective since $sds=s(ds)=(sd)s$.
Subtracting dimensions cancels their common last term and gives
\begin{equation}\label{eq:rp-dim-diff}
 k_V(\Delta)-k_U(\Delta)=\dim_k(sD_s)-\dim_k(D_s s).
\end{equation}

For $s=f$, applying $\mathcal T(-,X)$ and $\mathcal T(L,-)$ gives
the exact sequences
$$
\mathcal T(L,X)\xrightarrow{-\circ f}\operatorname{End}X
     \xrightarrow{u\mapsto(\Sigma u)\delta}\mathcal T(Y,\Sigma X),$$
and
$$
 \mathcal T(L,X)\xrightarrow{f\circ-}\operatorname{End}L
     \xrightarrow{g\circ-}\mathcal T(L,Y)
     \xrightarrow{\delta\circ-}\mathcal T(L,\Sigma X).
$$

The last map in the first row has rank $m_\gamma(X)$, whence
$\dim_k(D_f f)=h(X,X)-m_\gamma(X)$. In the second row the image of
$g\circ-$ has dimension $h(L,Y)-p_\gamma(L)$, since it is the kernel
of $\delta\circ-$. The kernel of $g\circ-$ is $fD_f$, so
$\dim_k(fD_f)=h(L,L)-h(L,Y)+p_\gamma(L)$. Thus
\[
 k_L(\Delta)-k_X(\Delta)
 =h(L,L)-h(L,Y)+p_\gamma(L)-h(X,X)+m_\gamma(X)=r_g.
\]

For $s=g$, the corresponding sequences from $\mathcal T(-,L)$ and
$\mathcal T(Y,-)$ are
$$ \mathcal T(Y,L)\xrightarrow{-\circ g}\operatorname{End}L
     \xrightarrow{-\circ f}\mathcal T(X,L)
     \xrightarrow{v\mapsto(\Sigma v)\delta}\mathcal T(Y,\Sigma L) $$
and
$$\mathcal T(Y,L)\xrightarrow{g\circ-}\operatorname{End}Y
     \xrightarrow{\delta\circ-}\mathcal T(Y,\Sigma X) $$
The image of $-\circ f$ in the first row has dimension
$h(X,L)-m_\gamma(L)$. Its kernel therefore has dimension
$\dim_k(D_g g)=h(L,L)-h(X,L)+m_\gamma(L)$. In the second row,
$gD_g$ is the kernel of a map of rank $p_\gamma(Y)$, so
$\dim_k(gD_g)=h(Y,Y)-p_\gamma(Y)$. Applying \eqref{eq:rp-dim-diff}
with $U=L$ and $V=Y$ and reversing the difference gives
\[
 k_L(\Delta)-k_Y(\Delta)
 =h(L,L)-h(X,L)+m_\gamma(L)-h(Y,Y)+p_\gamma(Y)=r_f.
\]

By Lemma~\ref{lem:rp-fibres} and orbit--stabilizer, the three fibres
through $\Delta$ have sizes
\[
 |\pi_f^{-1}(f)|=a_Yq^{-k_Y(\Delta)},\quad
 |\pi_\delta^{-1}(\delta)|=a_Lq^{-k_L(\Delta)},\quad
 |\pi_g^{-1}(g)|=a_Xq^{-k_X(\Delta)}.
\]
For each of the three projections $\pi$, every nonempty fibre of size
$n$ contributes $n\cdot(1/n)=1$ to
$\sum_{\Delta\in W_\gamma}|\pi^{-1}(\pi(\Delta))|^{-1}$.
This sum is therefore $|\operatorname{im}\pi|$. It follows that
\[
 a_Y S_{XL}^{Y,\gamma}=\sum_{\Delta\in W_\gamma}q^{k_Y(\Delta)},\qquad
 a_L N_{XY}^{L,\gamma}=\sum_{\Delta\in W_\gamma}q^{k_L(\Delta)},\qquad
 a_X R_{LY}^{X,\gamma}=\sum_{\Delta\in W_\gamma}q^{k_X(\Delta)}.
\]
Only the two differences of dimensions need to be constant on $W_\gamma$.
Using $k_L=k_Y+r_f=k_X+r_g$ in the middle sum yields
\[
 a_LN_{XY}^{L,\gamma}
   =q^{r_f}a_YS_{XL}^{Y,\gamma}
   =q^{r_g}a_XR_{LY}^{X,\gamma}.
\]
Division by $a_Xa_Y$ gives \eqref{eq:rp-tri}.
\end{proof}

\subsection{The Drinfeld dual of the Hall algebra}\label{subsec:dr-tri}

Theorem~\ref{thm:associativity} expresses the Hall product in terms of connecting morphisms.
We shall use Theorem~\ref{thm:rp-tri} to show that the first and second
arrows give two expressions for the product on its Drinfeld dual.

Following ~\cite[Section~2]{XXdual}, let $A$ be an associative
$\mathbb Q$-algebra with basis
$\{u_i\}_{i\in I}$ and multiplication
\[
 u_i u_j=\sum_{\ell\in I}G_{ij}^{\ell}u_\ell .
\]
Write $A\widehat\otimes A=\prod_{i,j\in I}\mathbb Q\cdot(u_i\otimes u_j)$.
Suppose we are given a linear map
\[
 \Delta\colon A\longrightarrow A\widehat\otimes A,\qquad
 \Delta(u_\ell)=\sum_{i,j\in I}H_{\ell}^{ij}\,u_i\otimes u_j .
\]
For a fixed $\ell$ this sum may be infinite. We require that
\begin{equation}\label{eq:dr-finite}
 \{\ell\in I\mid H_{\ell}^{ij}\ne0\}\ \text{is finite for each fixed pair }(i,j).
\end{equation}

Choose $t_i\in\mathbb Q^\times$ and equip $A$ with the nondegenerate
symmetric form $(u_i,u_j)=\delta_{ij}t_i$. The product pairing extends
to $(A\widehat\otimes A)\times(A\otimes A)$ by
\[
 \left(\sum_{i,j}c_{ij}u_i\otimes u_j,\,
       \sum_{i,j}d_{ij}u_i\otimes u_j\right)
 =\sum_{i,j}c_{ij}d_{ij}t_it_j.
\]
This is a finite sum because the second tensor has finite support.
By symmetry the pairing is also defined with the two spaces interchanged.
On basis vectors we obtain
\[
\begin{aligned}
 (u_\ell,u_i u_j)
  &=\sum_s G_{ij}^s(u_\ell,u_s)=G_{ij}^{\ell}t_\ell,\\
 (\Delta(u_\ell),u_i\otimes u_j)
  &=\sum_{r,s}H_\ell^{rs}(u_r,u_i)(u_s,u_j)=H_{\ell}^{ij}t_it_j.
\end{aligned}
\]
Consequently, as in \cite[Proposition~2.1]{XXdual}, the adjointness
identity $(a,bc)=(\Delta(a),b\otimes c)$ for all $a,b,c\in A$ is
equivalent to
\begin{equation}\label{eq:dr-coeff-tri}
 H_{\ell}^{ij}t_it_j=G_{ij}^{\ell}t_\ell
 \qquad(i,j,\ell\in I).
\end{equation}

\begin{definition}\label{def:dr-tri}
Under \eqref{eq:dr-finite} and \eqref{eq:dr-coeff-tri}, the
\emph{Drinfeld dual} of $A$ with respect to the given basis and pairing
is the vector space $A^{\rm Dr}=\bigoplus_{i\in I}\mathbb Q w_i$ with
multiplication
\begin{equation}\label{eq:dr-product}
 w_i\star w_j=\sum_{\ell\in I}H_{\ell}^{ij}w_\ell.
\end{equation}
\end{definition}

The finiteness condition ensures that \eqref{eq:dr-product} takes values
in $A^{\rm Dr}$. By \cite[Theorem~2.2]{XXdual}, the map
$\Phi\colon A^{\rm Dr}\to A$, $w_i\mapsto t_i^{-1}u_i$, is an algebra
isomorphism. Indeed, it is a linear bijection since each $t_i$ is nonzero,
and \eqref{eq:dr-coeff-tri} gives
\[
 \Phi(w_i\star w_j)
 =\sum_\ell\frac{H_\ell^{ij}}{t_\ell}u_\ell
 =\sum_\ell\frac{G_{ij}^{\ell}}{t_it_j}u_\ell
 =\Phi(w_i)\Phi(w_j).
\]
In particular, $\star$ is associative.

Take $H=\mathcal H_q(\mathcal T)\otimes_B\mathbb Q$ with the basis of
Theorem~\ref{thm:associativity}, indexed by $I=\Gamma\times\operatorname{Iso}(\mathcal T)$.
For $i=(\alpha,[X])$, $j=(\beta,[Y])$ and $\ell=(\nu,[L])$, write
$v_i=v_{\alpha,X}$ and similarly for $v_j,v_\ell$. Set
\[
 \gamma=\nu-\alpha-\beta,\qquad
 \omega_{ij}=-c(\alpha,\beta)+m_\beta([X]_{\rm sp})+p_\alpha([Y]_{\rm sp}).
\]
By Theorem~\ref{thm:associativity}, a connecting morphism contributes to $v_\ell$ in
$v_i*v_j$ precisely when its middle term is isomorphic to $L$ and
its datum is $\gamma$. Thus $G_{ij}^{\ell}=q^{\omega_{ij}}N_{XY}^{L,\gamma}$.
Use the first arrow of the same triangles to define
\begin{equation}\label{eq:dr-map}
 H_\ell^{ij}=q^{\omega_{ij}+r_f}\frac{S_{XL}^{Y,\gamma}}{a_X},
 \qquad
 \Delta_{\rm RP}(v_\ell)=\sum_{i,j\in I}H_\ell^{ij}\,v_i\otimes v_j.
\end{equation}
Here and below $r_f$ and $r_g$ are evaluated at $X,L,Y,\gamma$.
Give $H$ the diagonal pairing
\begin{equation}\label{eq:dr-aut-pairing}
 (v_{\alpha,X},v_{\beta,Y})_{\rm aut}
   =\delta_{\alpha,\beta}\delta_{[X],[Y]}\,a_X .
\end{equation}

\begin{proposition}\label{prop:rp-adjoint-tri}
The coefficients in \eqref{eq:dr-map} satisfy \eqref{eq:dr-finite}, and
$\Delta_{\rm RP}\colon H\to H\widehat\otimes H$ satisfies
\[
 (a,b*c)_{\rm aut}=(\Delta_{\rm RP}(a),b\otimes c)_{\rm aut}
 \qquad(a,b,c\in H).
\]
Both iterates are defined coefficientwise in the threefold completion,
and $(\Delta_{\rm RP}\otimes1)\Delta_{\rm RP}
=(1\otimes\Delta_{\rm RP})\Delta_{\rm RP}$.
\end{proposition}

\begin{proof}
Multiplying \eqref{eq:rp-tri} by $q^{\omega_{ij}}$ gives
\begin{equation}\label{eq:dr-arrows-tri}
 H_\ell^{ij}
  =q^{\omega_{ij}+r_f}\frac{S_{XL}^{Y,\gamma}}{a_X}
  =q^{\omega_{ij}+r_g}\frac{R_{LY}^{X,\gamma}}{a_Y}
  =\frac{a_L}{a_Xa_Y}G_{ij}^{\ell}.
\end{equation}
For fixed $i,j$, every nonzero term comes from some
$\delta\in\mathcal T(Y,\Sigma X)$, which determines both $[L_\delta]$
and $\nu=\alpha+\beta+\gamma_\delta$. The finiteness of this Hom space
proves \eqref{eq:dr-finite}. Moreover,
$H_\ell^{ij}a_Xa_Y=G_{ij}^{\ell}a_L$ is exactly
\eqref{eq:dr-coeff-tri} for $t_i=a_X$, $t_j=a_Y$ and $t_\ell=a_L$.
This proves adjointness.

The completion is necessary when $\Gamma$ is infinite. For example,
$K_\alpha*K_{\nu-\alpha}=q^{-c(\alpha,\nu-\alpha)}K_\nu$.
By \eqref{eq:dr-arrows-tri} and $a_0=1$, the coefficient of
$K_\alpha\otimes K_{\nu-\alpha}$ in $\Delta_{\rm RP}(K_\nu)$ is
$q^{-c(\alpha,\nu-\alpha)}\ne0$ for every $\alpha\in\Gamma$.

For coassociativity, fix $i,j,m,\ell\in I$. To obtain
$v_i\otimes v_j\otimes v_m$ in $(\Delta_{\rm RP}\otimes1)
\Delta_{\rm RP}(v_\ell)$, the first application must contribute
$v_s\otimes v_m$ for some $s$. In $(1\otimes\Delta_{\rm RP})
\Delta_{\rm RP}(v_\ell)$ it must contribute $v_i\otimes v_s$.
By \eqref{eq:dr-finite} only finitely many $s$ have $H_s^{ij}\ne0$
or $H_s^{jm}\ne0$. Thus the respective coefficients are the finite
sums below, where we use \eqref{eq:dr-coeff-tri}:
\[
\begin{aligned}
 \sum_s H_\ell^{sm}H_s^{ij}
 &=\sum_s\frac{t_\ell}{t_st_m}G_{sm}^{\ell}
          \frac{t_s}{t_it_j}G_{ij}^s
 =\frac{t_\ell}{t_it_jt_m}\sum_sG_{ij}^sG_{sm}^{\ell},\\
 \sum_s H_\ell^{is}H_s^{jm}
 &=\sum_s\frac{t_\ell}{t_it_s}G_{is}^{\ell}
          \frac{t_s}{t_jt_m}G_{jm}^s
 =\frac{t_\ell}{t_it_jt_m}\sum_sG_{jm}^sG_{is}^{\ell}.
\end{aligned}
\]
After removing the common factor $t_\ell/(t_it_jt_m)$ we obtain the
coefficients of $v_\ell$ in $(v_i*v_j)*v_m$ and $v_i*(v_j*v_m)$,
respectively. These agree by Theorem~\ref{thm:associativity}, proving coassociativity.
\end{proof}

Write $\mathcal H_q^{\rm Dr}(\mathcal T)$ for the Drinfeld dual
of $H$ given by Definition~\ref{def:dr-tri} and
Proposition~\ref{prop:rp-adjoint-tri}. Denote its basis by
$\{w_{\alpha,X}\}_{(\alpha,[X])\in I}$.

\begin{proposition}\label{prop:dr-iso-tri}
For $i=(\alpha,[X])$ and $j=(\beta,[Y])$, the dual product is
\begin{equation}\label{eq:dr-dual-full}
\begin{aligned}
 &w_{\alpha,X}\star w_{\beta,Y}
 =q^{\omega_{ij}}\sum_{[L],\gamma}
      \frac{a_L}{a_Xa_Y}N_{XY}^{L,\gamma}
         w_{\alpha+\beta+\gamma,L}\\
 &=q^{\omega_{ij}}\sum_{[L],\gamma}
      q^{r_f}\frac{S_{XL}^{Y,\gamma}}{a_X}
         w_{\alpha+\beta+\gamma,L}
 =q^{\omega_{ij}}\sum_{[L],\gamma}
      q^{r_g}\frac{R_{LY}^{X,\gamma}}{a_Y}
         w_{\alpha+\beta+\gamma,L}.
\end{aligned}
\end{equation}
It is associative with unit $w_{0,0}$, and there is an algebra isomorphism
\[
 \Phi_{\rm Dr}\colon\mathcal H_q^{\rm Dr}(\mathcal T)
 \xrightarrow{\sim}\mathcal H_q(\mathcal T)\otimes_B\mathbb Q,\qquad
 w_{\alpha,X}\longmapsto a_X^{-1}v_{\alpha,X}.
\]
\end{proposition}

\begin{proof}
In \eqref{eq:dr-product}, replace the output index $\ell=(\nu,[L])$
by $(\alpha+\beta+\gamma,[L])$. Substituting the three expressions
for $H_\ell^{ij}$ from \eqref{eq:dr-arrows-tri} gives
\eqref{eq:dr-dual-full}. Applying $\Phi_{\rm Dr}$ to its first line gives
$$
\Phi_{\rm Dr}(w_{\alpha,X}\star w_{\beta,Y})
 =q^{\omega_{ij}}\sum_{[L],\gamma}
    \frac{a_L N_{XY}^{L,\gamma}}{a_Xa_Y}
    \frac{v_{\alpha+\beta+\gamma,L}}{a_L}
 =\frac{1}{a_Xa_Y}\,(v_{\alpha,X}*v_{\beta,Y})
 =\Phi_{\rm Dr}(w_{\alpha,X})*\Phi_{\rm Dr}(w_{\beta,Y}).
 $$
Thus, writing $D=\mathcal H_q^{\rm Dr}(\mathcal T)$, we have a
commutative diagram
\[
\begin{tikzcd}[row sep=2em,column sep=4em]
 D\otimes D \arrow[r,"\star"]
   \arrow[d,"\Phi_{\rm Dr}\otimes\Phi_{\rm Dr}"']
 & D \arrow[d,"\Phi_{\rm Dr}"]\\
 H\otimes H \arrow[r,"*"] & H .
\end{tikzcd}
\]
Since $\Phi_{\rm Dr}$ is bijective, associativity follows from that of
$H$. As $a_0=1$, the preimage of the unit $v_{0,0}$ is $w_{0,0}$.
\end{proof}

\begin{remark}\label{rem:dr-direction}
The two normalizations can be compared directly. Our starting product
counts connecting morphisms and has pairing weights $t_i=a_X$.
The pairing transported to the algebra defined by the first and second
arrows is
\[
 (w_i,w_j)_{\rm Dr}
 =(\Phi_{\rm Dr}(w_i),\Phi_{\rm Dr}(w_j))_{\rm aut}
 =\frac{(v_i,v_j)_{\rm aut}}{t_it_j}
 =\delta_{ij}t_i^{-1}.
\]
Taking its Drinfeld dual gives the coefficients
\[
 \frac{t_\ell^{-1}}{t_i^{-1}t_j^{-1}}H_\ell^{ij}
 =\frac{t_it_j}{t_\ell}H_\ell^{ij}
 =G_{ij}^{\ell}.
\]
Thus one can also start with the arrow counts and recover the
connecting-morphism product of Theorem~\ref{thm:associativity}.

This is the direction used in the derived Hall example of Xiao and
Xu~\cite[Section~3]{XXdual}. Suppose $\mathcal T$ is left locally
homologically finite. In the notation of Section~4.2, $w_X$ denotes
the image of $v_{0,X}$ in the twisted quotient and $U_X=w_X/r_X$ is the
derived Hall basis, where $r_X=a_X\{X,X\}$. Write $F_{XY}^L$ and
$C_{XY}^L$ for the structure constants in the $U$- and $w$-bases,
respectively. Expanding the same product in both bases gives
\[
 r_Xr_Y\sum_{[L]}F_{XY}^L U_L
 =w_X\star_{b_L}w_Y
 =\sum_{[L]}C_{XY}^L r_L U_L .
\]
Thus for the pairing with weights $1/r_X$ on the $U$-basis, the
Drinfeld-dual coefficients are
\[
 \frac{1/r_L}{(1/r_X)(1/r_Y)}F_{XY}^L
 =C_{XY}^L
 =q^{-b_L(y,x)}\bigl|\{\delta\in\mathcal T(Y,\Sigma X)
                           \mid L_\delta\simeq L\}\bigr|,
\]
where the last equality is the quotient product of Section~4.1.
By the shift isomorphism and the change of index $m=n-1$,
\[
 \{Y,\Sigma X\}
 =\prod_{n>0}|\mathcal T(\Sigma^{n-1}Y,X)|^{(-1)^n}
 =q^{-\sum_{m\geq0}(-1)^m h(\Sigma^mY,X)}
 =q^{-b_L(y,x)}.
\]
Rotating $X\to L_\delta\to Y\xrightarrow{\delta}\Sigma X$ twice gives
$Y\xrightarrow{\delta}\Sigma X\to\Sigma L_\delta\to\Sigma Y$.
Hence $L_\delta\simeq L$ exactly when
$\operatorname{Cone}(\delta)\simeq\Sigma L$, and
\[
 C_{XY}^L=\{Y,\Sigma X\}\,|\mathcal T(Y,\Sigma X)_{\Sigma L}|.
\]
The isomorphism in this direction sends the dual basis vector indexed
by $X$ to $r_XU_X$.
\end{remark}


\section{Comparisons with other Hall algebras}\label{sec:comparisons}

We first show how a bilinear twist and a central specialization of
the Hall algebra of Section~3 recover the derived Hall product.
For a stable category, adjoining the classes of projective-injective
objects gives the semi-derived comparison. In
Section~\ref{subsec:root-cartan} we return directly to the product
\eqref{eq:hall-product} and construct a Hall algebra on the root
category with Cartan lattice $K_0(\mathcal R)$.

\subsection{Bilinear twists and central specialization}\label{subsec:twist}

Let $\mathcal T$ be as in Section~2. Set $B=\mathbb Z[1/q]$ and
$W=K_0^{\rm split}(\mathcal T)$. Write $x=[X]_{\rm sp}$,
$y=[Y]_{\rm sp}$ and $\ell=[L]_{\rm sp}$. As in Section~3.3, set
$K_\alpha=v_{\alpha,0}$ and $e_X=v_{0,X}$.
The Hall algebra $\mathcal H_q(\mathcal T)$ is $W$-graded by
\[
 \deg v_{\alpha,X}=x-d_\alpha.
\]
Indeed, for each summand of (3.2) we have
\[
 [L_\delta]_{\rm sp}-d_{\alpha+\beta+\gamma_\delta}
 =x+y+d_{\gamma_\delta}-d_{\alpha+\beta+\gamma_\delta}
 =(x-d_\alpha)+(y-d_\beta).
\]
For any bilinear form $b\colon W\times W\to\mathbb Z$, let
$\mathcal H_q^{(b)}(\mathcal T)$ denote the underlying $B$-module
of $\mathcal H_q(\mathcal T)$ with the twisted multiplication
\[
 u\star_b v=q^{-b(\deg v,\deg u)}uv
 \qquad\text{for homogeneous }u,v.
\]
Bilinearity of $b$ makes this product associative with unit $v_{0,0}$.
We write $N_{XY}^L$, $S_{XL}^Y$ and $R_{LY}^X$ for the sums over
$\gamma\in\Gamma$ of the corresponding counts in Section~3.5.

\begin{proposition}\label{prop:factorization}
Suppose that there exists a bilinear form
$b\colon W\times W\to\mathbb Z$ such that
\begin{equation}\label{eq:factorization}
 p_\alpha(z)=-b(z,d_\alpha),\qquad
 m_\alpha(z)=-b(d_\alpha,z)
 \qquad(\alpha\in\Gamma,\ z\in W).
\end{equation}
Then the following assertions hold for any such $b$.
\begin{enumerate}
\item[\textup{(1)}]
The assignment $\alpha\mapsto K_\alpha=v_{\alpha,0}$ induces
an injective homomorphism of $B$-algebras
\[
 B[\Gamma]\hookrightarrow Z\bigl(\mathcal H_q^{(b)}(\mathcal T)\bigr).
\]

\item[\textup{(2)}]
Let $I_b=\langle K_\alpha-1\mid\alpha\in\Gamma\rangle$.
The quotient $Q_b=\mathcal H_q^{(b)}(\mathcal T)/I_b$ has
a $B$-basis $w_X=\overline{e_X}$ indexed by the isomorphism
classes of objects of $\mathcal T$. Its structure constants are
$C_{XY}^L=q^{-b(y,x)}N_{XY}^L$.

\item[\textup{(3)}]
In $Q_b\otimes_B\mathbb Q$, set $\theta=b-h$,
$r_X=a_Xq^{\theta(x,x)}$ and $U_X=w_X/r_X$.
The structure constants in the basis $\{U_X\}$ are
\[
 F_{XY}^L
 =\frac{r_L}{r_Xr_Y}C_{XY}^L
 =\frac{S_{XL}^Y}{a_X}q^{\theta(x,\ell-x)}
 =\frac{R_{LY}^X}{a_Y}q^{\theta(\ell-y,y)}.
\]
For the pairing $\langle U_X,U_Y\rangle=\delta_{[X],[Y]}/r_X$,
the $C_{XY}^L$ are the Drinfeld-dual coefficients of the $F_{XY}^L$.
\end{enumerate}
\end{proposition}

\begin{proof}
\textup{(1)} By \eqref{eq:factorization},
$c(\alpha,\beta)=p_\alpha(d_\beta)=-b(d_\beta,d_\alpha)$.
Hence the exponent in (3.2) is
\[
\begin{aligned}
 -c(\alpha,\beta)+m_\beta(x)+p_\alpha(y)
 &=b(d_\beta,d_\alpha)-b(d_\beta,x)-b(y,d_\alpha)
 =b(y-d_\beta,x-d_\alpha)-b(y,x).
\end{aligned}
\]
The twist cancels the first term in the last line, giving
\begin{equation}\label{eq:twistedproduct}
 v_{\alpha,X}\star_b v_{\beta,Y}
 =q^{-b(y,x)}
   \sum_{\delta\in\mathcal T(Y,\Sigma X)}
   v_{\alpha+\beta+\gamma_\delta,L_\delta}.
\end{equation}
If either end term is zero, only the split triangle contributes.
Its label is zero and its middle term is isomorphic to the other
end term. Thus
\[
 K_\alpha\star_b v_{\beta,Y}
 =v_{\alpha+\beta,Y}
 =v_{\beta,Y}\star_b K_\alpha.
\]
This proves centrality. Taking $Y=0$ gives
$K_\alpha\star_b K_\beta=K_{\alpha+\beta}$.
Since $K_0=1$ and the $K_\alpha$ are distinct basis vectors,
the induced homomorphism is unital and injective.

\smallskip
\noindent\textup{(2)}
For fixed $X$, the identity $K_\alpha\star_b e_X=v_{\alpha,X}$
identifies the span of the $v_{\alpha,X}$ with a free
$B[\Gamma]$-module of rank one. On each such summand, taking
the quotient by $I_b$ amounts to applying the augmentation
$B[\Gamma]\to B$, $K_\alpha\mapsto1$. Thus the $w_X$ form
a $B$-basis of $Q_b$ and $\overline{v_{\alpha,X}}=w_X$.
Setting $\alpha=\beta=0$ in \eqref{eq:twistedproduct} and passing
to the quotient gives
\begin{equation}\label{eq:centralobject}
 w_X\star_b w_Y
 =q^{-b(y,x)}\sum_{\delta\in\mathcal T(Y,\Sigma X)}w_{L_\delta}
 =\sum_{[L]}C_{XY}^Lw_L.
\end{equation}

\smallskip
\noindent\textup{(3)}
Substituting $w_X=r_XU_X$ in \eqref{eq:centralobject} gives
\[
 F_{XY}^L=\frac{r_L}{r_Xr_Y}C_{XY}^L
 =q^\kappa\frac{a_L}{a_Xa_Y}N_{XY}^L,\qquad
 \kappa=\theta(\ell,\ell)-\theta(x,x)-\theta(y,y)-b(y,x).
\]
For any triangle with terms $X,L,Y$ and datum $\gamma$,
set $d=d_\gamma=\ell-x-y$. By \eqref{eq:factorization},
the exponents in Theorem~\ref{thm:rp-tri} satisfy
\[
\begin{aligned}
 r_f&=h(\ell,\ell)-h(x,\ell)-h(y,y)-b(d,\ell)-b(y,d)
     =\theta(x,\ell-x)-\kappa,\\
 r_g&=h(\ell,\ell)-h(\ell,y)-h(x,x)-b(\ell,d)-b(d,x)
     =\theta(\ell-y,y)-\kappa.
\end{aligned}
\]
Both exponents are independent of $\gamma$. Summing the
Riedtmann--Peng formula over $\gamma$ and multiplying by
$q^\kappa$ therefore gives
\begin{equation}\label{eq:original-constant}
\begin{aligned}
 U_X\star_b U_Y
 &=\sum_{[L]}F_{XY}^L U_L
 =\sum_{[L]}\frac{S_{XL}^Y}{a_X}q^{\theta(x,\ell)-\theta(x,x)}U_L
  =\sum_{[L]}\frac{R_{LY}^X}{a_Y}q^{\theta(\ell,y)-\theta(y,y)}U_L.
\end{aligned}
\end{equation}
Finally, the quotient map after extension of scalars sends
$v_{\alpha,X}$ to $w_X=r_XU_X$ and has kernel $I_b\otimes_B\mathbb Q$.
The equality $C_{XY}^L/(r_Xr_Y)=F_{XY}^L/r_L$ is the coefficient
identity of Section~3.6 for the weights $1/r_X$, proving the
assertion about the Drinfeld dual.
\end{proof}

\subsection{Comparison with the derived Hall algebra}
\label{subsec:derived-comparison}

Retain the notation of Section~4.1 and write $U[i]=\Sigma^i U$.
Assume that $\mathcal T$ is left locally homologically finite, that is,
$\sum_{i\geq0}h(U[i],V)<\infty$ for all $U,V\in\mathcal T$.
Following~\cite[Section~3]{XX} (see also \cite[Proposition~5.1]{Toen}), write
\[
 \{U,V\}=\prod_{i>0}|\mathcal T(U[i],V)|^{(-1)^i},
 \qquad
 \mathcal T(U,V)_Z
 =\{f\colon U\to V\mid\operatorname{Cone}(f)\simeq Z\}.
\]
The derived Hall algebra $\mathcal H_{\rm der}(\mathcal T)$ has
$\mathbb Q$-basis $\{u_{[X]}\}_{[X]\in\operatorname{Iso}(\mathcal T)}$
and multiplication
\begin{equation}\label{eq:derived-hall-product}
\begin{aligned}
 u_{[X]}*u_{[Y]}&=\sum_{[L]}F_{XY}^L u_{[L]},
\end{aligned}
\end{equation}
where
$$
  F_{XY}^L
 =\frac{|\mathcal T(X,L)_Y|}{a_X}\frac{\{X,L\}}{\{X,X\}}
  =\frac{|\mathcal T(L,Y)_{X[1]}|}{a_Y}\frac{\{L,Y\}}{\{Y,Y\}}.
  $$

Define an integral bilinear form $b$ on $W$ by
\[
 b(U,V)=\sum_{i\geq0}(-1)^i h(U[i],V).
\]
Then $q^{(b-h)(U,V)}=\{U,V\}$.

\begin{proposition}\label{prop:derived-comparison}
The form $b_L$ satisfies \eqref{eq:factorization}. For the quotient
$Q_{b}$ of Proposition~\ref{prop:factorization}\textup{(2)},
there is an isomorphism of $\mathbb Q$-algebras
\[
 \Phi\colon Q_{b}\otimes_B\mathbb Q
 \xrightarrow{\ \sim\ }\mathcal H_{\rm der}(\mathcal T),
 \qquad w_X\longmapsto a_X\{X,X\}\,u_{[X]}.
\]
\end{proposition}

\begin{proof}
Fix a triangle $\Delta\colon X\to L\to Y\to X[1]$ and $U\in\mathcal T$.
Apply the two identities of Lemma~2.1 at $U[i]$ and $U[-i]$,
respectively. Since $h(V[i],U)=h(V,U[-i])$, we obtain
\[
\begin{aligned}
 b(U,d_\Delta)
 &=-\sum_{i\geq0}(-1)^i
   \bigl(p_\Delta(U[i])+p_\Delta(U[i+1])\bigr)
   =-p_\Delta(U),\\
 b(d_\Delta,U)
 &=-\sum_{i\geq0}(-1)^i
   \bigl(m_\Delta(U[-i])+m_\Delta(U[-i-1])\bigr)
   =-m_\Delta(U).
\end{aligned}
\]

Set $\theta=b-h$. Then $r_X=a_Xq^{\theta(x,x)}=a_X\{X,X\}$.
Completing morphisms to triangles and rotating gives
\[
 S_{XL}^Y=|\mathcal T(X,L)_Y|,
 \qquad R_{LY}^X=|\mathcal T(L,Y)_{X[1]}|.
\]
Thus Proposition~\ref{prop:factorization}\textup{(3)} gives
\[
 U_X\star_{b}U_Y
 =\sum_{[L]}\frac{|\mathcal T(X,L)_Y|}{a_X}
          \frac{\{X,L\}}{\{X,X\}}\,U_L
 =\sum_{[L]}F_{XY}^L U_L,
 \qquad U_X=\frac{w_X}{r_X}.
\]
By \eqref{eq:derived-hall-product}, the basis correspondence
$U_X\mapsto u_{[X]}$ is multiplicative. Since $w_X=r_XU_X$,
this is the asserted isomorphism.
\end{proof}

In the basis $\{w_X\}$, Proposition~\ref{prop:factorization}\textup{(2)}
gives
\[
 C_{XY}^L=q^{-b(Y,X)}N_{XY}^L
 =\{Y,X[1]\}\,|\mathcal T(Y,X[1])_{L[1]}|.
\]
The last equality follows by shifting the index in the product
for $\{Y,X[1]\}$ and rotating the triangle twice.
These are the Drinfeld-dual coefficients in~\cite[Section~3]{XXdual} for the pairing
$\langle u_{[X]},u_{[Y]}\rangle=\delta_{[X],[Y]}/r_X$,
as in Section~3.6.

\subsection{Comparison with Gorsky's semi-derived Hall algebra}
\label{subsec:frob-comparison}

Let $\mathcal F$ be an essentially small, finitary, idempotent-complete
$k$-linear Frobenius exact category. Write $\mathcal P=\mathcal P(\mathcal F)$
for its projective-injective objects and $\mathcal T=\underline{\mathcal F}$
for its stable category. Passing to $\mathcal T$ removes the projective
summands of middle terms. We show how the Cartan element attached to
a defect recovers the corresponding projective summand.

We use Gorsky's convention~\cite[Sections~2 and~3]{Gorsky}. The Hall
algebra $\mathcal H(\mathcal F)$ over $\mathbb Q$ has basis $[M]$
indexed by isomorphism classes in $\mathcal F$, with product
\[
 [M]\diamond[N]=\sum_{[E]\in\operatorname{Iso}(\mathcal F)}
 \frac{|\operatorname{Ext}^1_{\mathcal F}(M,N)_E|}
      {|\mathcal F(M,N)|}\,[E].
\]
The extensions have the form $N\rightarrowtail E\twoheadrightarrow M$.
The semi-derived Hall algebra is the localization
\[
 \mathcal{SDH}(\mathcal F,\mathcal P)
 =\mathcal H(\mathcal F)\bigl[[P]^{-1}\mid P\in\mathcal P\bigr].
\]
Set $\langle M,N\rangle=|\mathcal F(M,N)|$ when either argument is
projective-injective. For $P\in\mathcal P$ we have
\[
 [P]\diamond[M]=\frac{[P\oplus M]}{\langle P,M\rangle},
 \qquad
 [M]\diamond[P]=\frac{[P\oplus M]}{\langle M,P\rangle}.
\]
Write $W_{\mathcal F}=K_0^{\rm split}(\mathcal F)$,
$W_{\mathcal T}=K_0^{\rm split}(\mathcal T)$ and
$U=K_0^{\rm split}(\mathcal P)=K_0(\mathcal P)$.
Extend $h_{\mathcal F}(M,N)=\dim_k\mathcal F(M,N)$ bilinearly to
$W_{\mathcal F}$. The classes $[P]$ and their inverses generate the
quantum torus $\mathbb T(\mathcal P)$. We normalize its basis by
\[
 T_{[P]_{\rm sp}}=[P],\qquad
 T_u\diamond T_r=q^{-h_{\mathcal F}(u,r)}T_{u+r}
 \qquad(u,r\in U).
\]

\smallskip
Write $\rho\colon\mathcal F\to\mathcal T$ for the quotient functor
and $\bar M=\rho M$. On an object without projective summands, the
endomorphisms factoring through $\mathcal P$ lie in the radical.
Indeed, an invertible component between indecomposable summands would
make those summands projective. The radical is nilpotent by Hom-finiteness.
Hence stable isomorphisms between such objects lift to isomorphisms,
and idempotents lift and split. Thus $\mathcal T$ is idempotent-complete.

By Krull--Schmidt each $X\in\mathcal T$ has a representative
$\widetilde X$ without projective summands, unique up to isomorphism.
Define
\[
\begin{aligned}
 \rho_*&\colon W_{\mathcal F}\longrightarrow W_{\mathcal T},
 & [M]_{\rm sp}&\longmapsto[\bar M]_{\rm sp},\\
 s&\colon W_{\mathcal T}\longrightarrow W_{\mathcal F},
 & [X]_{\rm sp}&\longmapsto[\widetilde X]_{\rm sp}.
\end{aligned}
\]
Since $\widetilde{X\oplus Y}\simeq\widetilde X\oplus\widetilde Y$,
$s$ is a group homomorphism. We have $\rho_*s=\operatorname{id}$
and $\ker\rho_*=U$, whence $W_{\mathcal F}=s(W_{\mathcal T})\oplus U$.

The category $\operatorname{mod}\mathcal T$ of finitely presented
contravariant functors is abelian since triangles give weak kernels.
For $a\colon X\to\Sigma Y$, set
\[
 F_a=\operatorname{im}\mathcal T(-,a),\qquad
 \Gamma_{\rm def}=K_0(\operatorname{mod}\mathcal T),\qquad
 \lambda_a=[F_a].
\]
Every finitely presented functor has this form, by completing the
morphism in a presentation to a triangle. A conflation
$N\rightarrowtail E\twoheadrightarrow M$ with stable connecting
map $a\colon\bar M\to\Sigma\bar N$ gives a projective resolution
\[
 0\longrightarrow\mathcal F(-,N)\longrightarrow\mathcal F(-,E)
 \longrightarrow\mathcal F(-,M)\longrightarrow F_a\circ\rho
 \longrightarrow0.
\]
Indeed, every map to $M$ through a projective lifts to $E$.
Every stable triangle lifts to a conflation up to isomorphism.
The negative Euler class of the resolution defines a homomorphism
\[
 d_{\mathcal F}\colon\Gamma_{\rm def}\longrightarrow W_{\mathcal F},
 \qquad \lambda_a\longmapsto[E]_{\rm sp}-[M]_{\rm sp}-[N]_{\rm sp}.
\]
The class is independent of the resolution by Schanuel's lemma and
additive by exactness of pullback and the horseshoe lemma.
Here finitely generated projective functors on $\mathcal F$ are
representable since idempotents split.

Set $d_{\mathcal T}=\rho_*d_{\mathcal F}$, so that
$d_{\mathcal T}(\lambda_a)=d_a$. Evaluating the resolution and its
covariant analogue at $V\in\mathcal F$ gives
\[
 p_a(\bar V)=-h_{\mathcal F}([V]_{\rm sp},d_{\mathcal F}(\lambda_a)),
 \qquad
 m_a(\bar V)=-h_{\mathcal F}(d_{\mathcal F}(\lambda_a),[V]_{\rm sp}).
\]
For the second equality, maps from $N$ through an injective extend
to $E$. Thus $d_{\mathcal F}(\Gamma_{\rm def})$ pairs trivially
with $U$ on both sides, and $\lambda_a\mapsto\gamma_a=(d_a,p_a,m_a)$
defines a surjection $\pi\colon\Gamma_{\rm def}\twoheadrightarrow\Gamma$.
Projecting $d_{\mathcal F}$ onto $U$ gives
\begin{equation}\label{eq:frob-label}
 t_{\mathcal P}=d_{\mathcal F}-s\,d_{\mathcal T}
 \colon\Gamma_{\rm def}\longrightarrow U.
\end{equation}
For $a\colon X\to\Sigma Y$, choose a representing conflation under
$\operatorname{Ext}^1_{\mathcal F}(\widetilde X,\widetilde Y)
\simeq\mathcal T(X,\Sigma Y)$,
\[
 \widetilde Y\rightarrowtail\widetilde L_a\oplus P_a
 \twoheadrightarrow\widetilde X,\qquad P_a\in\mathcal P.
\]
Writing $x=[X]_{\rm sp}$ and $y=[Y]_{\rm sp}$, we obtain
\[
 d_{\mathcal F}(\lambda_a)
 =s\bigl([L_a]_{\rm sp}-x-y\bigr)+[P_a]_{\rm sp},
 \qquad t_{\mathcal P}(\lambda_a)=[P_a]_{\rm sp}.
\]

\smallskip
Use the multiplication (3.2) with labels in $\Gamma_{\rm def}$.
Explicitly, in $\mathcal H_q^{\rm def}(\mathcal T)$ we have
\[
 v_{\mu,Y}v_{\lambda,X}
 =q^{-c(\pi\mu,\pi\lambda)+m_{\pi\lambda}(Y)+p_{\pi\mu}(X)}
 \sum_{a\in\mathcal T(X,\Sigma Y)}
 v_{\lambda+\mu+\lambda_a,L_a}.
\]
The sum in $v_{\mu,Y}v_{\lambda,X}$ counts extensions in
$[\widetilde X]\diamond[\widetilde Y]$, which explains the opposite
product below. Set $e_X=v_{0,X}$ and $K_\lambda=v_{\lambda,0}$.

For associativity it suffices to check that the paired lifts of
Lemma~2.2 preserve the total defect class. For the triangles
$X\xrightarrow f L\xrightarrow g Y\xrightarrow a\Sigma X$ and
$Y\xrightarrow i N\xrightarrow j Z\xrightarrow b\Sigma Y$,
the relations $\theta_t i=a$, $(\Sigma f)\theta_t=\eta_t j$ and
$(\Sigma g)\eta_t=b$ give an exact sequence
\[
 0\longrightarrow F_a\longrightarrow F_{\theta_t}
 \xrightarrow{\mathcal T(-,\Sigma f)}F_{\eta_t}
 \xrightarrow{\mathcal T(-,\Sigma g)}F_b\longrightarrow0.
\]
Indeed, $F_a=\ker\mathcal T(-,\Sigma f)\subseteq F_{\theta_t}$.
If $(\Sigma g)\eta_t z=0$, then $bz=0$, so $z=jw$ and
$\eta_t z=(\Sigma f)\theta_t w$. The last map is onto since
$(\Sigma g)\eta_t=b$. Thus
$\lambda_a+\lambda_{\eta_t}=\lambda_b+\lambda_{\theta_t}$.
The fibre count of Proposition~2.2 now holds for each total defect
class. The exponents factor through $\pi$, so the proof of
Theorem~3.1 applies.

\smallskip
The map $t_{\mathcal P}$ need not be surjective. We adjoin a group
algebra to account for all projective classes. With $B=\mathbb Z[1/q]$, set
\[
 A=(\mathcal H_q^{\rm def}(\mathcal T)\otimes_B\mathbb Q)
       \otimes_{\mathbb Q}\mathbb Q[U],
 \qquad D(v_{\lambda,X}\otimes z^u)=s(x-d_{\mathcal T}(\lambda))+u.
\]
Here $z^u$ denotes the group basis. The equality
$d_{\mathcal T}(\lambda_a)=[L_a]_{\rm sp}-x-y$ makes $D$ a
$W_{\mathcal F}$-grading. Twist as in Section~4.1 and write $\circ$
for the opposite product, so for homogeneous elements
\[
 f\star g=q^{-h_{\mathcal F}(D(g),D(f))}fg,\qquad
 f\circ g=g\star f.
\]
To see which Cartan labels should be identified, consider the split
exact sequence
\[
 0\longrightarrow\Gamma_{\rm def}
 \xrightarrow{\lambda\mapsto(\lambda,-t_{\mathcal P}(\lambda))}
 \Gamma_{\rm def}\oplus U
 \xrightarrow{\ (\lambda,u)\mapsto t_{\mathcal P}(\lambda)+u\ }
 U\longrightarrow0 .
\]
The section sends $u$ to $(0,u)$. Set
\[
 \widehat K_\lambda=K_\lambda\otimes1,\qquad
 Z_u=1\otimes z^u,\qquad
 J_\lambda=K_\lambda\otimes z^{-t_{\mathcal P}(\lambda)}.
\]
Let $C_{\rm ext}$ be the span of the $K_\lambda\otimes z^u$ in
$(A,\star)^{\rm op}$ and set
$R=(A,\star)/\langle J_\lambda-1\mid\lambda\in\Gamma_{\rm def}\rangle$.

\begin{lemma}\label{lem:frob-cartan}
The $J_\lambda$ are central in $(A,\star)$. With $[\lambda]$ denoting
a group basis element, there is an algebra isomorphism
\[
 \mathbb Q[\Gamma_{\rm def}]\otimes_{\mathbb Q}\mathbb T(\mathcal P)
 \xrightarrow{\ \sim\ }C_{\rm ext},\qquad
 [\lambda]\otimes T_u\longmapsto J_\lambda\circ Z_u.
\]
The image of $C_{\rm ext}$ in $R^{\rm op}$ is identified with
Gorsky's quantum torus by
\[
 C_{\rm ext}/\langle J_\lambda-1\mid\lambda\in\Gamma_{\rm def}\rangle
 \xrightarrow{\ \sim\ }\mathbb T(\mathcal P),\qquad
 \overline{K_\lambda\otimes z^u}\longmapsto T_{t_{\mathcal P}(\lambda)+u}.
\]
In particular,
\[
 \overline{\widehat K_\lambda}=\overline{Z_{t_{\mathcal P}(\lambda)}},
 \qquad
 \overline{\widehat K_{\lambda_a}}=\overline{Z_{[P_a]_{\rm sp}}}
 \longmapsto [P_a].
\]
\end{lemma}

\begin{proof}
For $v_{\lambda,X}\otimes z^r$ use the new index
$u=t_{\mathcal P}(\lambda)+r$. The resulting basis is
$E_{\lambda,u,X}=v_{\lambda,X}\otimes z^{u-t_{\mathcal P}(\lambda)}$.
Write $m=s(x)+u$, $n=s(y)+r$ and $d_\lambda^{\mathcal F}=d_{\mathcal F}(\lambda)$.
Then $D(E_{\lambda,u,X})=m-d_\lambda^{\mathcal F}$.
The two rank identities and the vanishing of both pairings with $U$
give
\[
\begin{aligned}
  &-c(\pi\mu,\pi\lambda)+m_{\pi\lambda}(Y)+p_{\pi\mu}(X)\\
 =&h_{\mathcal F}(d_\lambda^{\mathcal F},d_\mu^{\mathcal F})
       -h_{\mathcal F}(d_\lambda^{\mathcal F},n)
       -h_{\mathcal F}(m,d_\mu^{\mathcal F})
 =h_{\mathcal F}(m-d_\lambda^{\mathcal F},n-d_\mu^{\mathcal F})
       -h_{\mathcal F}(m,n).
\end{aligned}
\]
The twist cancels the first term in the last line. Since
$t_{\mathcal P}(\lambda_a)=[P_a]_{\rm sp}$, we get
\[
 E_{\lambda,u,X}\circ E_{\mu,r,Y}
 =q^{-h_{\mathcal F}(m,n)}
 \sum_{a\in\mathcal T(X,\Sigma Y)}
 E_{\lambda+\mu+\lambda_a,\,u+r+[P_a]_{\rm sp},\,L_a}.
\]
Thus $J_\lambda=E_{\lambda,0,0}$ translates the first index by
$\lambda$ on either side. In particular
\[
 J_\lambda\circ J_\mu=J_{\lambda+\mu},\qquad
 Z_u\circ Z_r=q^{-h_{\mathcal F}(u,r)}Z_{u+r},\qquad
 J_\lambda\circ Z_u=E_{\lambda,u,0}.
\]
The last family is a basis of $C_{\rm ext}$, proving the first
isomorphism. For each fixed $(u,X)$ the vectors $E_{\lambda,u,X}$
span a free module of rank one over the central group algebra.
Specializing all $J_\lambda$ to $1$ leaves one basis vector
$w_{u,X}=\overline{E_{0,u,X}}=\overline{e_X\otimes z^u}$ in each
summand. In particular
the $w_{u,0}$ are linearly independent in $R^{\rm op}$. Since
$K_\lambda\otimes z^u=J_\lambda\circ Z_{u+t_{\mathcal P}(\lambda)}$,
the second isomorphism follows.
\end{proof}

\begin{proposition}\label{thm:frobenius-comparison}
The Cartan isomorphism of Lemma~\ref{lem:frob-cartan} extends to
an isomorphism of $\mathbb Q$-algebras
\[
 \Theta\colon R^{\rm op}\xrightarrow{\ \sim\ }\mathcal{SDH}(\mathcal F,\mathcal P),
 \qquad w_{[P]_{\rm sp},X}\longmapsto[\widetilde X\oplus P]
 \quad(P\in\mathcal P).
\]
In the left $\mathbb T(\mathcal P)$-basis
$\{[\widetilde X]\}_{[X]\in\operatorname{Iso}(\mathcal T)}$, the product is
\begin{equation}\label{eq:frob-product}
 [\widetilde X]\diamond[\widetilde Y]
 =\frac{1}{|\mathcal F(\widetilde X,\widetilde Y)|}
 \sum_{a\in\mathcal T(X,\Sigma Y)}
 \langle P_a,\widetilde L_a\rangle\,[P_a]\diamond[\widetilde L_a].
\end{equation}
\end{proposition}

\begin{proof}
The calculation in Lemma~\ref{lem:frob-cartan} gives
\[
 w_{u,X}\circ w_{r,Y}
 =q^{-h_{\mathcal F}(s(x)+u,s(y)+r)}
 \sum_{a\in\mathcal T(X,\Sigma Y)}w_{u+r+[P_a]_{\rm sp},L_a}.
\]
For $M=\widetilde X\oplus P$ and $N=\widetilde Y\oplus Q$,
projectivity of $P$ and injectivity of $Q$ identify
$\operatorname{Ext}^1_{\mathcal F}(M,N)$ with $\mathcal T(X,\Sigma Y)$.
The middle term for $a$ is $\widetilde L_a\oplus P_a\oplus P\oplus Q$,
as is seen by adding split conflations on $P$ and $Q$.
Taking $u=[P]_{\rm sp}$ and $r=[Q]_{\rm sp}$ gives the coefficient
$|\mathcal F(M,N)|^{-1}$. Thus $[M]\mapsto w_{[P]_{\rm sp},X}$
defines an algebra homomorphism into $R^{\rm op}$, injective by
Krull--Schmidt.

Since $w_{u,0}\circ w_{r,X}=q^{-h_{\mathcal F}(u,s(x)+r)}w_{u+r,X}$,
we have $w_{u,0}^{-1}=q^{-h_{\mathcal F}(u,u)}w_{-u,0}$.
The homomorphism extends to the localization and remains injective
by clearing a common denominator. It is onto since each $u\in U$
is a difference of projective classes and $w_{u,0}\circ w_{0,X}$
is a nonzero multiple of $w_{u,X}$. Its inverse $\Theta$ satisfies
\[
 \Theta(w_{u,0})=T_u,\qquad
 \Theta(w_{u,X})=q^{h_{\mathcal F}(u,s(x))}T_u\diamond[\widetilde X].
\]
This proves the basis assertion and the restriction to the Cartan
subalgebra. Taking $u=r=0$ and using
$[\widetilde L_a\oplus P_a]=\langle P_a,\widetilde L_a\rangle
[P_a]\diamond[\widetilde L_a]$ gives \eqref{eq:frob-product}.
\end{proof}

The original Cartan elements $\widehat K_\lambda$ yield exactly the
span of $T_u$ for $u\in\operatorname{im}t_{\mathcal P}$. Both a
nonzero kernel and a proper image can occur. For example, take
$\mathcal F=\operatorname{mod}(k[\varepsilon]/(\varepsilon^3))
\times\operatorname{vect}_k^{\rm fd}$. In the first factor let
$S=k$ and $M=k[\varepsilon]/(\varepsilon^2)$. The nonsplit sequence
$S\rightarrowtail M\twoheadrightarrow S$ has no projective summand
in its middle term. Its defect has dimension one at $\bar S$, so
its class is a nonzero element of $\ker t_{\mathcal P}$.
In the second factor every object is projective. A conflation with
projective-free end terms therefore has zero second component, so
the class of $(0,k)$ lies outside the image.

\subsection{Intrinsic Hall algebras of root categories}
\label{subsec:root-cartan}

For a finitary hereditary abelian category $\mathcal A$, Zhang
\cite[Definition~3.3 and Theorem~4.4]{Zhang} constructs a Hall algebra
using derived Hall numbers in $D^b(\mathcal A)$ and two copies of
$K_0(\mathcal A)$. Imposing $K_gK_g^*=1$ gives the reduced Drinfeld
double \cite[Remark~4.5(3)]{Zhang}. Chen, Lu and Ruan count triangles
in the root category itself. For a skew-symmetric Euler form they
obtain a basis indexed by isomorphism classes of objects alone.
They also discuss adjoining a torus for a general Euler form
\cite[Theorem~3.8, Remark~3.9 and Theorem~4.4]{CLR}.

Following Peng and Xiao \cite{PXroot}, we take $G=K_0(\mathcal R)$
as the Cartan group. We start from \eqref{eq:hall-product} on
$\mathcal R$ and obtain the Cartan index of each summand by applying
a homomorphism $\kappa\colon\Gamma\to G$ to its triangle label.
This construction is intrinsic to $\mathcal R$ with the partition
specified below. Lemma~\ref{lem:root-independence} gives a criterion
for independence of the partition. A hereditary presentation enters
only in the comparison with the reduced double
(Proposition~\ref{prop:root-reduced}).

Let $\mathcal R$ satisfy the hypotheses of Section~2 with suspension
$[1]$ and $[2]\simeq\operatorname{Id}_{\mathcal R}$. Set
$W=K_0^{\rm split}(\mathcal R)$, $x=[X]_{\rm sp}$ and $\bar X=[X]\in G$.
The cyclic Hom sequences give the Euler form
$\chi(\bar X,\bar Y)=h(X,Y)-h(X,Y[1])$ on $G$.
Set $(g,b)=\chi(g,b)+\chi(b,g)$.

Fix a partition of the indecomposable classes into two parts exchanged by $[1]$.
Write $\mathcal U=(\mathcal U_0,\mathcal U_1)$ for their additive closures,
with indices modulo two.
Call a map from $\mathcal U_i$ to $\mathcal U_{i+1}$ odd.
Assume that each $\mathcal U_i$ is extension-closed and that two successive odd maps compose to zero.
For $X\simeq X^0\oplus X^1$, $X^i\in\mathcal U_i$, define
\begin{equation}\label{eq:root-degree}
 t(X,Y)=\sum_{i=0,1}\bigl(h(X^i,Y^i)+h(X^i,Y^i[1])\bigr).
\end{equation}
Each map $a:X\to Y[1]$ gives a triangle $Y\to L_a\to X\xrightarrow{a}Y[1]$
and a label $\gamma_a$ as in Section~2. Set $\varepsilon_X=\gamma_{1_X}$, the label of
$X[-1]\to0\to X\xrightarrow{1_X}X$.

\begin{lemma}\label{lem:root-generators}
The labels of identities and the labels of odd maps generate $\Gamma$.
\end{lemma}
\begin{proof}
For a triangle $T\xrightarrow{u}A\xrightarrow{b}B\xrightarrow{q}T[1]$,
Hom exactness and rotation give $\gamma_b+\gamma_q=\varepsilon_B$.
For $c:C\to B$ and $c':A\to C'$ we have
\[
 \gamma_{(b,c)}=\gamma_b+\gamma_{qc},\qquad
 \gamma_{(b,c')^{\rm t}}=\gamma_b+\gamma_{c'u}.
\]
Indeed, for a row, projection modulo the image of $\mathcal R(Z,b)$ gives the rank
of $\mathcal R(Z,qc)$. For the other rank, maps out of the target killing $b$
factor through $q$. The octahedron for the first summand inclusion followed by
$(b,c)$ identifies the cones of $(b,c)$ and $qc$, giving the equality of split
differences. The column formula is dual.

The row formula reduces the proof to a source $A$ in one part, say $\mathcal U_0$.
Write the map as a column with $b:A\to B$ in $\mathcal U_0$ and $c$ odd.
Complete $b$ to a triangle
$K\oplus D[1]\xrightarrow{(k,r)} A\xrightarrow b B\to (K\oplus D[1])[1]$
with $K,D\in\mathcal U_0$. The column formula adds only $\gamma_{ck}$ to
$\gamma_b$, since $cr=0$.
For $Z\in\mathcal U_0$, $\mathcal R(Z,k)$ is injective because the preceding map
from $\mathcal R(Z,B[-1])$ has zero $K$-component by the odd composite condition.
Complete $k$ to $K\xrightarrow k A\xrightarrow q I\xrightarrow w K[1]$.
Any summand $Z[1]$ of $I$ with $Z\in\mathcal U_0$ maps to zero under $w$
since $k[1]w=0$ and $\mathcal R(Z,k)$ is injective. Its inclusion lifts through $A$, making $Z[1]$
a summand of $A$. Thus $I\in\mathcal U_0$. Applying the row formula to $(k,r)$ gives
\[
 \gamma_b=\varepsilon_A-\gamma_k-\gamma_{qr}
          =\varepsilon_I-\gamma_w-\gamma_{qr},
\]
where $w$ and $qr$ are odd. This proves the claim since $ck$ is odd as well.
\end{proof}

\begin{proposition}\label{prop:root-one-torus}
Let $R_\chi=\{g\in G\mid \chi(-,g)=0=\chi(g,-)\}$.
The assignments $\kappa_{\varepsilon_X}=-\bar X$ and $\kappa_{\gamma_a}=0$ for odd $a$
define a homomorphism $\kappa:\Gamma\to G$ if and only if $2R_\chi=0$.
In this case $\kappa$ is onto and satisfies
\begin{equation}\label{eq:root-charge}
 \chi(\bar Z,\kappa_\alpha)=-2p_\alpha(Z)-t(Z,d_\alpha),\qquad
 \chi(\kappa_\alpha,\bar Z)=2m_\alpha(Z)+t(d_\alpha,Z).
\end{equation}
For $v=\sqrt q$ the complex vector space on $V_{g,X}$, indexed by
$G\times\operatorname{Iso}(\mathcal R)$, is an associative algebra
$\mathcal H_{q,\mathcal U}^{\rm red}(\mathcal R)$ with unit $V_{0,0}$ under
\begin{equation}\label{eq:root-product}
 V_{g,X}V_{b,Y}
 = v^{-t(X,Y)+\chi(g,\bar Y)-\chi(\bar X,b)}
 \sum_{a\in\mathcal R(X,Y[1])}V_{g+b+\kappa_{\gamma_a},L_a}.
\end{equation}
Set $K_g=V_{g,0}$ and $e_X=V_{0,X}$. For the projection $\pi_0$ onto
the span of the $K_g$ along the other basis vectors, we have
\begin{equation}\label{eq:root-px}
\begin{aligned}
 K_gK_b&=K_{g+b},\qquad K_g e_X=v^{(g,\bar X)} e_XK_g,\\
 \pi_0[e_{X[1]},e_X]&=|\operatorname{Aut}X|(K_{\bar X}-K_{-\bar X})
 \qquad (X\ \text{indecomposable}).
\end{aligned}
\end{equation}
\end{proposition}
\begin{proof}
For $1_X$ the ranks are $h(Z,X)$ and $h(X[1],Z)$ and the split difference is
$-x-[X[1]]_{\rm sp}$, giving \eqref{eq:root-charge}.
If $a$ is odd, $Y,L_a,X$ are in the same part. Both ranks vanish on the other
part by the odd composite condition. On the same part Lemma~\ref{lem:hom-dimension} gives
$h(Z,d)=-p(Z)$ and $h(d,Z)=-m(Z)$, where $d=d_{\gamma_a}$.
Here $t(Z,d)=2h(Z,d)$ and $t(d,Z)=2h(d,Z)$ since $\bar d=0$.
Thus \eqref{eq:root-charge} holds on the generators. Define $\rho:W\to G$ by $\rho(x)=[X^0]$.
For odd $a$ we have $\rho(d_{\gamma_a})=0$, and
$\rho(d_{\varepsilon_X})=-[X^0]+[X^1]\equiv-\bar X\bmod 2G$.
Hence the value assigned to any relation lies in $R_\chi$ by \eqref{eq:root-charge}
and in $2G$ by this congruence. Since $\mathbb Z$ is torsion-free,
$R_\chi\cap 2G=2R_\chi$, proving sufficiency. Conversely, every $g$ is $\bar X$
for some $X$ and $\varepsilon_{X[1]}-\varepsilon_X=(0,-\chi(-,g),\chi(g,-))$.
For $g\in R_\chi$ this is zero but its assigned value is $2g$. Identities give surjectivity.

Over $\mathbb C$, twist the opposite of \eqref{eq:hall-product} by $f\star g=v^{-t(\deg f,\deg g)}gf$ with
$\deg v_{\alpha,X}=x-d_\alpha$. By \eqref{eq:root-charge},
$t(d_\alpha,d_\beta)=-2c(\beta,\alpha)$, and the exponent in
$v_{\alpha,X}\star v_{\beta,Y}$ is
\[
 -t(x-d_\alpha,y-d_\beta)-2c(\beta,\alpha)+2m_\alpha(Y)+2p_\beta(X)
 =-t(x,y)+\chi(\kappa_\alpha,\bar Y)-\chi(\bar X,\kappa_\beta).
\]
Thus $v_{\alpha,X}\mapsto V_{\kappa_\alpha,X}$ carries this associative product
onto \eqref{eq:root-product}. For \eqref{eq:root-px}, a zero middle term occurs
precisely for invertible connecting maps, and $t(X,X[1])=t(X[1],X)=0$
for indecomposable $X$. Their labels are $\varepsilon_{X[1]}$ and $\varepsilon_X$,
respectively, with $\kappa$-values $\bar X$ and $-\bar X$.
\end{proof}

\begin{lemma}\label{lem:root-independence}
Suppose $\mathcal R$ contains a family $\mathcal P$ of indecomposables whose
classes form a basis of $G$, with $\mathcal R(P,Q[1])=0$ for $P,Q\in\mathcal P$
and all composites of nonzero maps in $\mathcal P$ nonzero.
Then $\chi(-,g)$ determines $g$, and the $G$-graded isomorphism class in
\eqref{eq:root-product}, with $\deg V_{g,X}=\bar X$, is independent of the
partition by isomorphisms fixing every $K_g$.
\end{lemma}
\begin{proof}
Endomorphism rings in $\mathcal P$ are division rings. A directed cycle
of nonzero maps consists of isomorphisms. Thus every finite principal Euler
matrix is triangular after reordering with positive diagonal, proving separation.

For either partition assign to each nonzero map of indecomposables the value
$\epsilon=1$ if odd and $0$ otherwise. These values add on nonzero composites.
On the graph with arrows $P\to Q$ for distinct $P,Q\in\mathcal P$ with
$\mathcal R(P,Q)\ne0$, the signed sum along a closed walk is zero (negate values on backward steps). Indeed, a shortest counterexample is chordless
and alternates $S_i\to T_i\leftarrow S_{i+1}$, since consecutive arrows in
the same direction can be composed. Choose nonzero edge maps and form a triangle
$S=\bigoplus S_i\xrightarrow u T=\bigoplus T_i\xrightarrow b M\to S[1]$.

The endomorphisms of $S,T$ are diagonal and $\mathcal R(T,S)=0$ by chordlessness.
Thus $\operatorname{End}T\to\mathcal R(T,M)$ is bijective and $\mathcal R(S[1],M)=0$
since $u$ kills no nonzero diagonal endomorphism. Each idempotent $e$ on $M$
therefore determines an idempotent $a$ on $T$ by $eb=ba$, and $au=ud$ for some
$d$ on $S$. Each edge forces the corresponding entries of $a,d$ to be simultaneously
zero or identity. Thus $eb=0$ or $eb=b$, so $e=0$ or $1$ by $\mathcal R(S[1],M)=0$. Hence $M$ is indecomposable. Each edge followed by $b$ is nonzero,
since a map supported on that edge cannot factor through the two nonzero entries of
the corresponding column of $u$. Thus $\epsilon(S_i,T_j)=\epsilon(S_i,M)-\epsilon(T_j,M)$
on edges, a contradiction.

For two partitions, signed path sums give integers $n_P$ with
$\epsilon'(P,Q)-\epsilon(P,Q)=n_Q-n_P$. Define $r:W\to G$ by
$r([P]_{\rm sp})=n_P\bar P$ and $r(d_\alpha)=\kappa'_\alpha-\kappa_\alpha$.
This is well defined since $d(\Gamma)=\ker(W\to G)$, the $P$ lift a basis
and \eqref{eq:root-charge} gives $\kappa'=\kappa$ on $\ker d$.
For $P,Q\in\mathcal P$ with $\mathcal R(P,Q)\ne0$, \eqref{eq:root-degree} gives
$t(P,Q)=(1-\epsilon(P,Q))\chi(\bar P,\bar Q)$.
For pairs involving $d_\alpha$ use \eqref{eq:root-charge}. By bilinearity,
\[
 (t'-t)(x,y)=\chi(r(x),\bar Y)-\chi(\bar X,r(y)).
\]
Hence $V_{g,X}\mapsto V'_{g+r(x),X}$ preserves \eqref{eq:root-product}
since $[L_a]_{\rm sp}=x+y+d_{\gamma_a}$.
\end{proof}

Let $\mathcal A$ be an essentially small, finitary,
hereditary abelian category. Write
$H=\mathcal H_{\rm tw}^e(\mathcal A)$ for its extended
twisted Hall algebra over $\mathbb C$.

Following \cite[(2.2) and Remark~4.5(3)]{Zhang},
recall that the Drinfeld double $D(H)$ is generated
by two copies $H^+$ and $H^-$ of $H$, subject to
the cross relations
\begin{equation}\label{eq:root-double-relation}
 \sum\varphi(a_2,b_1)a_1^+b_2^-
 =
 \sum\varphi(a_1,b_2)b_1^-a_2^+,
 \qquad a,b\in H,
\end{equation}
where $\varphi$ is the Hall pairing and
$\Delta(a)=\sum a_1\otimes a_2$ is Green's
coproduct in Sweedler notation.
The reduced Drinfeld double is defined by
\[
 D_{\rm red}(H)
 =
 D(H)/\langle K_g^+K_g^--1
 \mid g\in K_0(\mathcal A)\rangle.
\]
\begin{proposition}\label{prop:root-reduced}
Suppose that $\mathcal R$ has a family as in
Lemma~\ref{lem:root-independence}. Fix a $k$-linear triangle equivalence
$D^b(\mathcal A)/[2]\simeq\mathcal R$ and identify
$K_0(\mathcal A)$ with $G$ via $\widehat M\mapsto\bar M$.
There is an algebra isomorphism
\[
 \Phi\colon D_{\rm red}(H)\xrightarrow{\ \sim\ }
 \mathcal H_{q,\mathcal U}^{\rm red}(\mathcal R),
 \qquad K_r^\pm\longmapsto K_{\pm r}.
\]
For the partition $\mathcal U=(\mathcal A,\mathcal A[1])$,
one may take $\Phi(u_M^+)=e_M$ and $\Phi(u_M^-)=e_{M[1]}$.
The family hypothesis holds in particular if $\mathcal A$
has enough projectives.
\end{proposition}

\begin{proof}
By heredity every object of $\mathcal R$ is isomorphic to
$M\oplus N[1]$ for a unique pair of isomorphism classes in
$\mathcal A$. The inverse to the identification of Grothendieck
groups sends $[M\oplus N[1]]$ to $\widehat M-\widehat N$.
It is additive on triangles by the two-periodic cohomology sequence.
The two parts $\mathcal A$ and $\mathcal A[1]$
are extension-closed, and composites of two odd maps vanish since
$\operatorname{Ext}^2_{\mathcal A}=0$. By
Lemma~\ref{lem:root-independence} it suffices to work with this
partition, as the change of partition fixes each $K_r$.

If $\mathcal A$ has enough projectives, the indecomposable
projectives give the required family. Their classes form a basis
by projective resolutions, and the required extension groups vanish.
Every nonzero map between indecomposable projectives is monic,
since its image is projective and the epimorphism onto the image
splits.

Write $E_M=u_M^+$, $F_N=u_N^-$ and $K_r=K_r^+=K_{-r}^-$ in
$D_{\rm red}(H)$. For objects of the same parity the connecting
maps are odd, so their labels have $\kappa$-value zero. Since
$v^{-t(M,N)}=v^{\chi(\widehat M,\widehat N)}/|\mathcal A(M,N)|$,
\eqref{eq:root-product} gives the Hall product in both copies.
The Cartan relations follow from \eqref{eq:root-px}.

For $g:N\to M$ and $f:M\to N$, put
$i_g=\widehat{\operatorname{im}g}$,
$j_f=\widehat{\operatorname{im}f}$ and $d=\widehat M-\widehat N$.
For $a=u_M$ and $b=u_N$, relation \eqref{eq:root-double-relation}
in the reduced double reads
\begin{equation}\label{eq:root-double-maps}
 \sum_{g:N\to M}v^{-\chi(i_g,d)}
 K_{i_g}E_{\operatorname{coker}g}F_{\ker g}
 =
 \sum_{f:M\to N}v^{\chi(j_f,d)}
 K_{-j_f}F_{\operatorname{coker}f}E_{\ker f}.
\end{equation}
Indeed the pairing on the left matches a subobject of $M$ with
a quotient of $N$ of the same type $I$. The $a_I$ identifications
give precisely the corresponding maps $g$. With $C=\operatorname{coker}g$
and $D=\ker g$, moving $K_{i_g}$ to the left gives the exponent
\[
 \chi(\widehat C,i_g)+\chi(i_g,\widehat D)-(i_g,\widehat C)
 =-\chi(i_g,\widehat C-\widehat D)=-\chi(i_g,d).
\]
The right side follows by interchanging $M,N$ and the two copies.
For $a=u_MK_r$ and $b=u_NK_s$, the pairing on the left contributes
an extra $v^{(r,\widehat D+s)}$. Moving $K_r$ past $F_D$ contributes
$v^{-(r,\widehat D)}$. On the right, the two factors are
$v^{(\widehat{\ker f}+r,s)}$ and $v^{-(s,\widehat{\ker f})}$.
Thus both sides acquire the same right factor $v^{(r,s)}K_{r-s}$.
Since both Hom sets in \eqref{eq:root-double-maps} are finite, all
paired sums are finite. It suffices to verify this relation in the target.

The fibre of $f$ is $\ker f\oplus(\operatorname{coker}f)[1]$.
In the proof of
Lemma~\ref{lem:root-generators} we can take $I=\operatorname{im}f$.
The label $\gamma_f$ differs from $\varepsilon_I$ by a sum of
signed labels of odd maps. Hence $\kappa_{\gamma_f}=-j_f$,
and applying the same argument in $\mathcal A[1]$ gives
$\kappa_{\gamma_{g[1]}}=i_g$. Formula~\eqref{eq:root-product} yields
\[
 \begin{aligned}
 e_Me_{N[1]}&=\sum_{f:M\to N}
 V_{-j_f,\,\ker f\oplus(\operatorname{coker}f)[1]},\\
 e_{N[1]}e_M&=\sum_{g:N\to M}
 V_{i_g,\,\operatorname{coker}g\oplus(\ker g)[1]} .
 \end{aligned}
\]
In \eqref{eq:root-double-maps}, left multiplication by $K_b$ on
terms of degree $d$ contributes $v^{\chi(b,d)}$, cancelling the
displayed scalars. For fixed $g$, maps $M/\operatorname{im}g\to\ker g$
correspond to maps $f:M\to N$ with $fg=gf=0$. Interchanging $f$
and $g$ gives the same parametrization on the right. Both sides
therefore have image
\[
 \sum_{\substack{f:M\to N,\ g:N\to M\\ fg=gf=0}}
 V_{i_g-j_f,\,(\ker f/\operatorname{im}g)
       \oplus(\ker g/\operatorname{im}f)[1]} .
\]
This proves that the assignments define a homomorphism $\Phi$.

Finally, isolate the $f=0$ term $F_NE_M$ on the right of
\eqref{eq:root-double-maps}. For $f\ne0$,
Lemma~\ref{lem:end-dimension} gives
\[
 \dim_k\operatorname{End}_{\mathcal R}
 (\ker f\oplus(\operatorname{coker}f)[1])
 <\dim_k\operatorname{End}_{\mathcal R}(M\oplus N[1]).
\]
Every term on the left of \eqref{eq:root-double-maps} is already
ordered. The other terms on the right involve
$F_{\operatorname{coker}f}E_{\ker f}$ with strictly smaller
endomorphism dimension. Induction therefore expresses every
$F_NE_M$ in the span of the ordered products $K_bE_CF_D$.
Reordering the middle pair in a product of two such terms
shows that their span is a subalgebra containing all generators.
The image of $K_bE_CF_D$ has leading term
$v^{\chi(b,\widehat C-\widehat D)}V_{b,C\oplus D[1]}$,
and all other terms have smaller endomorphism dimension by the
same lemma. The leading terms run through the target basis exactly
once up to nonzero scalars. Thus the images form a basis and
$\Phi$ is an isomorphism.
\end{proof}

\section{Hall algebras via defect functors}\label{sec:reconstruction}

Section~2 assigns to each distinguished triangle
\[
 \Delta_\delta\colon X\xrightarrow{f}L_\delta\xrightarrow{g}Y
             \xrightarrow{\delta}\Sigma X
\]
the numerical datum $\gamma_\delta=(d_\delta,p_\delta,m_\delta)$.
The spaces whose dimensions define $p_\delta$ form a contravariant
functor $F_\delta$. We refine the numerical label by using the
Grothendieck class $[F_\delta]$ and show how to recover all three
components of $\gamma_\delta$ from this class.

In the two-step count, the four connecting morphisms give rise to
an exact sequence of four defect functors. The resulting relation in
the Grothendieck group identifies the total labels and determines
the final middle term up to isomorphism. This gives a proof of
associativity that uses only \textup{(TR1)--(TR3)}.

In Sections~5.1--5.3, let $(\mathcal A,\Sigma,\Delta)$ be an
essentially small, idempotent-complete, Hom-finite $k$-linear
pretriangulated category over $k=\mathbb F_q$.
Thus $\Sigma$ is a $k$-linear autoequivalence and the pretriangles
in $\Delta$ satisfy \textup{(TR1)--(TR3)}.

\subsection{Defect functors}

Set $W=K_0^{\rm split}(\mathcal A)$ and $H_U=\mathcal A(-,U)$.
Let $\mathcal D=\operatorname{mod}\mathcal A$ be the category of
finitely presented contravariant additive functors from $\mathcal A$
to abelian groups. It is a Frobenius abelian category whose
projective-injective objects are the representable functors
\cite[Example~3.4]{CILLSZ}. Finite presentations and Yoneda's lemma
give Hom-finiteness, so $\mathcal D$ is Krull--Schmidt.

Write $\operatorname{Mor}(\mathcal A)$ for the category of morphisms
in $\mathcal A$, with commutative squares as its morphisms.
For $a\colon U\to V$ let $H_a\colon H_U\to H_V$ denote
postcomposition with $a$. Taking images defines an additive functor
\[
 \mathsf F\colon\operatorname{Mor}(\mathcal A)\longrightarrow\mathcal D,
 \qquad a\longmapsto F_a:=\operatorname{im}H_a .
\]
Indeed, a square $(s,t)\colon a\to a'$ with $ta=a's$ induces
$\mathsf F(s,t)=H_t|_{F_a}\colon F_a\to F_{a'}$.

The functor $\mathsf F$ is full. Given $\varphi\colon F_a\to F_{a'}$,
use the canonical factorizations of $H_a$ and $H_{a'}$ to form
\[
\begin{tikzcd}[row sep=1.9em,column sep=3em]
 H_U\arrow[r,two heads,"\pi_a"]\arrow[d,dashed,"H_s"']
 & F_a\arrow[r,hook,"\iota_a"]\arrow[d,"\varphi"]
 & H_V\arrow[d,dashed,"H_t"]\\
 H_{U'}\arrow[r,two heads,"\pi_{a'}"']
 & F_{a'}\arrow[r,hook,"\iota_{a'}"']
 & H_{V'}.
\end{tikzcd}
\]
Projectivity of $H_U$ gives a lift of $\varphi\pi_a$ along
$\pi_{a'}$, and injectivity of $H_{V'}$ gives an extension of
$\iota_{a'}\varphi$ along $\iota_a$. By Yoneda, these are $H_s$
and $H_t$ for morphisms $s\colon U\to U'$ and $t\colon V\to V'$.
Since $H_{ta}=\iota_{a'}\varphi\pi_a=H_{a's}$, we have
$ta=a's$ and $\mathsf F(s,t)=\varphi$.

For $\delta\colon Y\to\Sigma X$, choose a pretriangle
$\Delta_\delta$ as above, using \textup{(TR1)} and rotation.
The Yoneda sequence
\[
 H_X\xrightarrow{H_f}H_{L_\delta}\xrightarrow{H_g}H_Y
 \xrightarrow{H_\delta}H_{\Sigma X}
 \xrightarrow{H_{\Sigma f}}H_{\Sigma L_\delta}
\]
identifies $F_\delta$ with $\operatorname{coker}H_g$.
This functor is the \emph{contravariant defect} of $\Delta_\delta$
\cite[Definition~2.4]{Ogawa}, \cite[Section~2.3]{GNP}.
For each $U\in\mathcal A$,
\[
 F_\delta(U)=\delta\mathcal A(U,Y)
 \simeq\frac{\mathcal A(U,Y)}{g\mathcal A(U,L_\delta)},
 \qquad p_\delta(U)=\dim_k F_\delta(U).
\]
Thus $F_\delta(U)$ measures the obstruction to lifting maps
$U\to Y$ through $g$. Write $S(F)=F\circ\Sigma^{-1}$, so that
$S(H_U)\simeq H_{\Sigma U}$. Since $S^{-1}$ is exact and
$S^{-1}(H_U)\simeq H_{\Sigma^{-1}U}$
naturally in $U$, we have
\[
 S^{-1}F_\delta
 \simeq S^{-1}(\operatorname{im}H_\delta)
 \simeq \operatorname{im}(S^{-1}H_\delta)
 \simeq \operatorname{im}H_{\Sigma^{-1}\delta}.
\]
Hence the Yoneda sequence yields the exact sequence
\begin{equation}\label{eq:pre-defect-resolution}
 0\longrightarrow S^{-1}F_\delta\longrightarrow H_X
 \xrightarrow{H_f}H_{L_\delta}\xrightarrow{H_g}H_Y
 \longrightarrow F_\delta\longrightarrow0 .
\end{equation}

The functor $\mathsf F$ is also essentially surjective.
Indeed, given $F\in\mathcal D$, choose a presentation
$H_L\xrightarrow{H_g}H_Y\to F\to0$.
By \textup{(TR1)} and rotation, $g$ occurs as the second map of
a pretriangle $X\to L\xrightarrow{g}Y\xrightarrow{\delta}\Sigma X$.
Hence $F\simeq\operatorname{coker}H_g\simeq\mathsf F(\delta)$.

For comparison, in an extriangulated category with weak kernels,
the cokernels of $H_g$ for deflations $g$ are precisely the finitely
presented effaceable functors \cite[Definition~2.2 and Proposition~2.5]{Ogawa}.
In our setting every morphism is a second map of a pretriangle.
In particular, $0\to U$ is such a map for each $U$, so every
element of $F(U)$ is killed by $F(0\to U)\colon F(U)\to F(0)=0$.
Thus every $F\in\mathcal D$ is effaceable with respect to these maps.

We next recover $m_\delta$ and $d_\delta$ from $F_\delta$.
For $F\in\mathcal D$, let $P_i(F)$ be the terms of a minimal
projective resolution and $I(F)$ its injective envelope.
These exist since $\mathcal D$ is Krull--Schmidt with enough
projectives and injectives. By representability, there are objects
$L_F,Y_F,Z_F\in\mathcal A$, unique up to isomorphism, such that
\[
 P_1(F)\simeq H_{L_F},\qquad P_0(F)\simeq H_{Y_F},
 \qquad I(F)\simeq H_{Z_F}.
\]
In particular, the minimal projective presentation and the
injective envelope have the form
\[
 H_{L_F}\longrightarrow H_{Y_F}\longrightarrow F\longrightarrow0,
 \qquad 0\longrightarrow F\longrightarrow H_{Z_F}.
\]
Define $\gamma_\Sigma(F)=(d_\Sigma(F),p_F,m_F)$ by
\begin{align}
 d_\Sigma(F)&=[L_F]_{\rm sp}-[Y_F]_{\rm sp}
                  -[\Sigma^{-1}Z_F]_{\rm sp},\label{eq:reconstruct-d}\\
 p_F(U)&=\dim_k F(U)=\dim_k\operatorname{Hom}_{\mathcal D}(H_U,F),
                  \label{eq:reconstruct-p}\\
 m_F(U)&=\dim_k\operatorname{Hom}_{\mathcal D}(F,H_{\Sigma U}).
                  \label{eq:reconstruct-m}
\end{align}

\begin{proposition}\label{prop:reconstruct-maps}
For each pretriangle $\Delta_\delta$ the numerical datum
$\gamma_\delta=(d_\delta,p_\delta,m_\delta)$ of Section~2 is
$\gamma_\Sigma(F_\delta)$. In particular, $X,Y$ and $F_\delta$
determine $L_\delta$ up to isomorphism.
\end{proposition}

\begin{proof}
Set $F=F_\delta$. By definition,
$p_\delta(U)=\dim_k F(U)=p_F(U)$ for every $U\in\mathcal A$.
Applying $\operatorname{Hom}_{\mathcal D}(-,H_{\Sigma U})$ to
$H_{L_\delta}\xrightarrow{H_g}H_Y\to F\to0$ and using Yoneda gives
\[
 0\longrightarrow\operatorname{Hom}_{\mathcal D}(F,H_{\Sigma U})
 \longrightarrow\mathcal A(Y,\Sigma U)
 \xrightarrow{-\circ g}\mathcal A(L_\delta,\Sigma U).
\]
By exactness of $\mathcal A(-,\Sigma U)$ on $\Delta_\delta$,
the kernel of $-\circ g$ consists of the composites $s\delta$ with
$s\colon\Sigma X\to\Sigma U$. Since $\Sigma$ is fully faithful,
each such $s$ is uniquely of the form $\Sigma t$ with $t\colon X\to U$.
Taking dimensions gives $m_F(U)=m_\delta(U)$.

We now recover the split difference. In a Krull--Schmidt category,
a morphism outside the radical has an invertible component between
indecomposable summands. By row and column operations we can split
off this component as an identity and repeat until the remaining
map is radical. Applying this to $f$ gives
$X=X_0\oplus A$, $L_\delta=L'\oplus A$ and $f=f'\oplus 1_A$
with $f'$ radical. Since $gf=0$, the restriction of $g$ to $A$
is zero. Applying the same procedure to $g|_{L'}$ gives
$L'=L_0\oplus C$, $Y=Y_0\oplus C$ and $g|_{L'}=g_0\oplus 1_C$
with $g_0$ radical. The relation $gf=0$ now forces the component
of $f'$ in $C$ to vanish. Thus, in the order
$L_\delta=L_0\oplus A\oplus C$, we have
\[
 f=\begin{pmatrix}f_0&0\\0&1_A\\0&0\end{pmatrix},
 \qquad
 g=\begin{pmatrix}g_0&0&0\\0&0&1_C\end{pmatrix},
 \qquad f_0,g_0\in\operatorname{rad}\mathcal A .
\]

The relations $\delta g=0$ and $(\Sigma f)\delta=0$ show that
$\delta$ vanishes on $C$ and has zero component in $\Sigma A$.
Removing the identity summands from the Yoneda sequence therefore
leaves the exact sequences
\[
\begin{aligned}
 H_{X_0}&\xrightarrow{H_{f_0}}H_{L_0}
   \xrightarrow{H_{g_0}}H_{Y_0}\xrightarrow{\pi} F\longrightarrow0,\\
 0&\longrightarrow F\xrightarrow{\iota}H_{\Sigma X_0}
   \xrightarrow{H_{\Sigma f_0}}H_{\Sigma L_0}.
\end{aligned}
\]
The three maps $H_{f_0},H_{g_0},H_{\Sigma f_0}$ are radical
because Yoneda and $\Sigma$ are fully faithful.

Recall that if $P'\xrightarrow{u}P\xrightarrow{v}M\to0$ is exact,
$P$ is projective and $u$ is radical, then $v$ is a projective cover.
Indeed, if $vh=v$, then $1_P-h$ has image in $\ker v$.
Projectivity of $P$ gives a lift along $P'\twoheadrightarrow\ker v$,
so $1_P-h=us$ for some $s\colon P\to P'$. Thus $h=1_P-us$
is invertible.

Set $K=\ker\pi$. Applying this criterion first to $H_{g_0}$
and then to $H_{f_0}$ shows that
\[
 H_{Y_0}\xrightarrow{\pi}F
 \qquad\text{and}\qquad
 H_{L_0}\xrightarrow{\overline{H}_{g_0}}K
\]
are projective covers, where $\overline{H}_{g_0}$ is the map
induced by $H_{g_0}$. Hence $P_0(F)\simeq H_{Y_0}$ and
$P_1(F)\simeq H_{L_0}$.
Dually, if $h\iota=\iota$, then $1-h$ factors through
$\operatorname{im}H_{\Sigma f_0}$. Since $H_{\Sigma X_0}$ is
injective, the resulting map from this image to $H_{\Sigma X_0}$
extends to $H_{\Sigma L_0}$. Thus $1-h=sH_{\Sigma f_0}$ for some
$s$, so $h$ is invertible. This proves that $\iota$ is an
injective envelope.

By Yoneda we obtain $Y_F\simeq Y_0$, $L_F\simeq L_0$ and
$Z_F\simeq\Sigma X_0$. Consequently,
\[
\begin{aligned}
 d_\Sigma(F)
 =[L_0]_{\rm sp}-[Y_0]_{\rm sp}-[X_0]_{\rm sp}
 =[L_\delta]_{\rm sp}-[Y]_{\rm sp}-[X]_{\rm sp}=d_\delta.
\end{aligned}
\]
Finally, $[L_\delta]_{\rm sp}=[X]_{\rm sp}+[Y]_{\rm sp}+d_\Sigma(F)$
determines the isomorphism class of $L_\delta$ by Krull--Schmidt.
\end{proof}

\begin{lemma}\label{lem:pre-defect-additivity}
The three assignments in
\eqref{eq:reconstruct-d}--\eqref{eq:reconstruct-m}
are additive on short exact sequences in $\mathcal D$.
\end{lemma}

\begin{proof}
Consider a short exact sequence in $\mathcal D$
\[
 0\longrightarrow F'\xrightarrow{\iota}F
   \xrightarrow{\rho}F''\longrightarrow0.
\]
For each $U\in\mathcal A$, the functors
$\operatorname{Hom}_{\mathcal D}(H_U,-)$ and
$\operatorname{Hom}_{\mathcal D}(-,H_{\Sigma U})$ are exact,
since $H_U$ is projective and $H_{\Sigma U}$ is injective.
Taking dimensions gives $p_F=p_{F'}+p_{F''}$ and
$m_F=m_{F'}+m_{F''}$.

To prove additivity of $d_\Sigma$, choose pretriangles
\[
 X'\xrightarrow{f'}L'\xrightarrow{g'}Y'\xrightarrow{a'}\Sigma X',
 \qquad
 X''\xrightarrow{f''}L''\xrightarrow{g''}Y''\xrightarrow{a''}\Sigma X''
\]
with defects $F'$ and $F''$, respectively. Write
$\pi'\colon H_{Y'}\twoheadrightarrow F'$ and
$\pi''\colon H_{Y''}\twoheadrightarrow F''$ for the quotient maps.
By Proposition~\ref{prop:reconstruct-maps}, it suffices to find a
pretriangle with defect $F$ whose three objects are isomorphic to
$X'\oplus X''$, $L'\oplus L''$ and $Y'\oplus Y''$, respectively.
We first construct its second map.

Since $H_{Y''}$ is projective, choose $r\colon H_{Y''}\to F$
with $\rho r=\pi''$. Then $\rho rH_{g''}=\pi''H_{g''}=0$,
so $rH_{g''}$ factors through $\iota$.
The resulting map $H_{L''}\to F'$ lifts through $\pi'$ by
projectivity of $H_{L''}$. By Yoneda this lift is $H_u$ for some
$u\colon L''\to Y'$. Thus
\[
 rH_{g''}=\iota\pi'H_u,\qquad
 \iota\pi'H_{uf''}=rH_{g''f''}=0 .
\]
As $\iota$ is monic, $\pi'H_{uf''}=0$. Evaluating
$H_{L'}\xrightarrow{H_{g'}}H_{Y'}\xrightarrow{\pi'}F'\to0$
at $X''$ gives $v\colon X''\to L'$ with $g'v=uf''$.

Rotate the first pretriangle once. By \textup{(TR3)}, the left
square extends to a morphism of pretriangles
\[
\begin{tikzcd}[row sep=2.1em,column sep=3em]
 X''\arrow[r,"f''"]\arrow[d,"v"']
 &L''\arrow[r,"g''"]\arrow[d,"u"']
 &Y''\arrow[r,"a''"]\arrow[d,dashed,"w"]
 &\Sigma X''\arrow[d,"\Sigma v"]\\
 L'\arrow[r,"g'"']&Y'\arrow[r,"a'"']
 &\Sigma X'\arrow[r,"-\Sigma f'"']&\Sigma L'.
\end{tikzcd}
\]
In particular, $wg''=a'u$ and $(\Sigma f')w=-(\Sigma v)a''$.
Set $Q_U=H_{U'}\oplus H_{U''}$ for $U=X,L,Y$ and set
\[
 D=\begin{pmatrix}f'&v\\0&f''\end{pmatrix},\qquad
 G=\begin{pmatrix}g'&-u\\0&g''\end{pmatrix},\qquad
 A=\begin{pmatrix}a'&w\\0&a''\end{pmatrix}.
\]
The off-diagonal entries of $GD$, $AG$ and $(\Sigma D)A$ are
\[
 g'v-uf'',\qquad wg''-a'u,\qquad
 (\Sigma f')w+(\Sigma v)a'',
\]
respectively. All three vanish by the commutative squares, and
the diagonal entries vanish by the pretriangle identities. Moreover, $\varepsilon=(\iota\pi',r)\colon Q_Y\to F$
satisfies
\[
 \varepsilon H_G
 =\bigl(\iota\pi'H_{g'},\, -\iota\pi'H_u+rH_{g''}\bigr)=0 .
\]
Thus, identifying $S H_U$ with $H_{\Sigma U}$, we have a complex
\begin{equation}\label{eq:pre-block-complex}
 S^{-1}Q_L\xrightarrow{S^{-1}H_G}S^{-1}Q_Y
 \xrightarrow{S^{-1}H_A}Q_X\xrightarrow{H_D}Q_L
 \xrightarrow{H_G}Q_Y\xrightarrow{\varepsilon}F\longrightarrow0 .
\end{equation}

We claim that \eqref{eq:pre-block-complex} is exact at every term
from $S^{-1}Q_Y$ onwards. Write $C$ for this complex and
$C',C''$ for the corresponding portions of the Yoneda sequences
of the chosen pretriangles, ending in $\pi'$ and $\pi''$, respectively.
The block matrices are upper triangular, and
$\varepsilon|_{H_{Y'}}=\iota\pi'$ and $\rho\varepsilon=(0,\pi'')$.
Hence the inclusions of the first summands and the projections
onto the second, together with $\iota$ and $\rho$ at the defect terms,
give a short exact sequence of complexes
\[
 0\longrightarrow C'\longrightarrow C\longrightarrow C''
 \longrightarrow0 .
\]
Both $C'$ and $C''$ are exact at the indicated terms by Hom
exactness for pretriangles. The long exact sequence in homology
therefore gives the same exactness for $C$.

In particular, $\operatorname{coker}H_G\simeq F$, whereas
$F_G=\operatorname{im}H_G=\ker\varepsilon$. By exactness at
$Q_X$ and $S^{-1}Q_Y$, and then exactness of $S^{-1}$, we get
\[
 \ker H_D=\operatorname{im}(S^{-1}H_A)
 \simeq \operatorname{coker}(S^{-1}H_G)
 \simeq S^{-1}F.
\]
Applying $S$ gives $F_A=\operatorname{im}H_A\simeq F$ as well.
This uses only exactness of the complex and does not require
$(D,G,A)$ to be a pretriangle.

By \textup{(TR1)} and rotation, complete $G$ to a pretriangle
\[
 \widehat X\xrightarrow{\widehat f}L'\oplus L''
 \xrightarrow{G}Y'\oplus Y''\longrightarrow\Sigma\widehat X.
\]
Its defect is isomorphic to $F$. Set $K=\ker H_G$.
The complex \eqref{eq:pre-block-complex} and the Yoneda sequence
\eqref{eq:pre-defect-resolution} of this pretriangle give, respectively,
\[
\begin{aligned}
 0&\longrightarrow S^{-1}F\longrightarrow Q_X
     \xrightarrow{\overline{H_D}}K\longrightarrow0,\\
 0&\longrightarrow S^{-1}F\longrightarrow H_{\widehat X}
     \xrightarrow{\overline{H_{\widehat f}}}K\longrightarrow0 .
\end{aligned}
\]
Here the bars denote the induced maps onto $K$.
Both middle terms are projective. By Schanuel's lemma,
\[
 Q_X\oplus S^{-1}F\simeq H_{\widehat X}\oplus S^{-1}F .
\]
Indeed, the pullback of the two epimorphisms onto $K$ projects
onto either middle term with kernel isomorphic to $S^{-1}F$,
and both projections split.
Cancelling $S^{-1}F$ in the Krull--Schmidt category $\mathcal D$
and applying Yoneda gives $\widehat X\simeq X'\oplus X''$.
Proposition~\ref{prop:reconstruct-maps} now yields
\begin{align*}
 d_\Sigma(F)
 &=[L'\oplus L'']_{\rm sp}-[\widehat X]_{\rm sp}
                          -[Y'\oplus Y'']_{\rm sp}\\
 &=\bigl([L']_{\rm sp}-[X']_{\rm sp}-[Y']_{\rm sp}\bigr)
   +\bigl([L'']_{\rm sp}-[X'']_{\rm sp}-[Y'']_{\rm sp}\bigr)\\
 &=d_\Sigma(F')+d_\Sigma(F'').\qedhere
\end{align*}
\end{proof}

\begin{remark}\label{rem:extensions-of-defects}
The proof of Lemma~\ref{lem:pre-defect-additivity} also realizes
extensions of defects. Fix two pretriangles with defects $F',F''$
and retain the notation of the proof. For every short exact sequence
$0\to F'\xrightarrow{\iota}F\xrightarrow{\rho}F''\to0$ in $\mathcal D$,
there is a pretriangle
\[
 X'\oplus X''\longrightarrow L'\oplus L''
 \xrightarrow{G}Y'\oplus Y''\xrightarrow{\delta}\Sigma(X'\oplus X''),
 \qquad G=\begin{pmatrix}g'&-u\\0&g''\end{pmatrix}
\]
for some $u\colon L''\to Y'$, with
$\mathsf F(\delta)\simeq\operatorname{coker}H_G\simeq F$.
Under the last isomorphism, induced by $\varepsilon$, the inclusion
$Y'\to Y'\oplus Y''$ and the projection $Y'\oplus Y''\to Y''$
induce $\iota$ and $\rho$ on cokernels, respectively.
\end{remark}

\subsection{Associativity for pretriangulated categories}
\label{subsec:pretriangulated}

Let $\Gamma_{\rm def}=K_0(\mathcal D)$ be the group of defect classes and set
$W^*=\operatorname{Hom}_{\mathbb Z}(W,\mathbb Z)$.
Lemma~\ref{lem:pre-defect-additivity} gives a homomorphism
\[
 \pi=(d,p,m)\colon\Gamma_{\rm def}\longrightarrow W\oplus W^*\oplus W^*,
 \qquad [F]\longmapsto(d_\Sigma(F),p_F,m_F).
\]
Let $\Gamma=\operatorname{im}\pi$. For $a$ in $\operatorname{Mor}(\mathcal A)$
write $\lambda_a=[F_a]$. The functor $\mathsf F$ is essentially surjective, and
Proposition~\ref{prop:reconstruct-maps} gives
$\pi(\lambda_\delta)=\gamma_\delta$.
Thus $\Gamma$ is generated by the numerical data of pretriangles.
We use $d_\alpha,p_\alpha,m_\alpha$ for the components of a label in
either group, evaluating the rank functions on split classes.

For every defect $F$, sequence~\eqref{eq:pre-defect-resolution} identifies
$\Omega^3F$ with $S^{-1}F$ in the stable category
$\underline{\mathcal D}$, where $\Omega$ denotes the syzygy functor.
This identification is natural. A map of defects lifts to a map
of projective presentations. After rotation, \textup{(TR3)} extends
the lift to a map of pretriangles. On the leftmost kernels in
\eqref{eq:pre-defect-resolution} it induces $S^{-1}$ of the original
map, which represents the third syzygy map in $\underline{\mathcal D}$.

Write $h_{\mathcal D}(G,F)=\dim_k\mathcal D(G,F)$ and
$e_i(G,F)=\dim_k\operatorname{Ext}^i_{\mathcal D}(G,F)$,
with $e_0=h_{\mathcal D}$. The proof of Proposition~2.1 uses
only Hom exactness, so it gives rank reciprocity for pretriangles.
The following calculation also identifies the common value in
terms of $F$ and $G$ alone.

\begin{lemma}\label{lem:freyd-reciprocity}
For $F,G\in\mathcal D$ we have
\[
 p_F(d_\Sigma(G))=m_G(d_\Sigma(F))
 =-\sum_{n=0}^{3}(-1)^n e_n(G,F)-h_{\mathcal D}(S^{-1}G,F).
\]
\end{lemma}

\begin{proof}
Choose pretriangles
\[
 \Delta_a\colon X\xrightarrow{f}L\xrightarrow{g}Y\xrightarrow{a}\Sigma X,
 \qquad
 \Delta_b\colon A\xrightarrow{i}B\xrightarrow{j}C\xrightarrow{b}\Sigma A
\]
with defects $F$ and $G$, respectively. The proof of
Proposition~2.1 uses only the exactness of Hom functors and hence applies to
pretriangles. Together with Proposition~\ref{prop:reconstruct-maps} it gives
\[
 p_F(d_\Sigma(G))=p_a(d_b)=m_b(d_a)=m_G(d_\Sigma(F)).
\]

The rotations of $\Delta_b$ give the projective resolution of $G$
\[
 \cdots\to H_{\Sigma^{-1}B}\xrightarrow{H_{\Sigma^{-1}j}}
 H_{\Sigma^{-1}C}\xrightarrow{H_{\Sigma^{-1}b}}
 H_A\xrightarrow{H_i}H_B\xrightarrow{H_j}H_C\to G\to0.
\]
Applying $\mathcal D(-,F)$ and using Yoneda gives the complex
\[
 F(C)\xrightarrow{F(j)}F(B)\xrightarrow{F(i)}F(A)
 \xrightarrow{F(\Sigma^{-1}b)}F(\Sigma^{-1}C)
 \xrightarrow{F(\Sigma^{-1}j)}F(\Sigma^{-1}B)\to\cdots
\]
with $F(C)$ in degree zero and cohomology
$\operatorname{Ext}^n_{\mathcal D}(G,F)$ in degree $n$.
Write $e_n=e_n(G,F)$ and let $r_n$ be the rank of the differential
out of degree $n$. By rank--nullity,
\[
 \dim_k F(C)=e_0+r_0,\quad
 \dim_k F(B)=r_0+e_1+r_1,\quad
 \dim_k F(A)=r_1+e_2+r_2.
\]
Taking the alternating sum gives
\[
 p_F(d_\Sigma(G))
 =-\dim_k F(C)+\dim_k F(B)-\dim_k F(A)
 =-e_0+e_1-e_2-r_2.
\]

The remaining rank $r_2$ is precisely $r$ in the proof of
Proposition~2.1. Indeed, $F(A)=a\mathcal A(A,Y)$, and
$F(\Sigma^{-1}b)$ sends $as$ to $as(\Sigma^{-1}b)$, whose
suspension is $(\Sigma a)(\Sigma s)b$.
Since $S^{-1}G\simeq\operatorname{coker}H_{\Sigma^{-1}j}$,
left exactness of $\mathcal D(-,F)$ and Yoneda give
\[
 0\to\mathcal D(S^{-1}G,F)\to F(\Sigma^{-1}C)
      \xrightarrow{F(\Sigma^{-1}j)}F(\Sigma^{-1}B).
\]
Computing the cohomology in degree three now gives
\[
 e_3=\dim_k\ker F(\Sigma^{-1}j)-r_2=h_{\mathcal D}(S^{-1}G,F)-r_2.
\]
Substitution proves the formula.
\end{proof}

By Lemmas~\ref{lem:pre-defect-additivity} and~\ref{lem:freyd-reciprocity},
the formula
\[
 c(\alpha,\beta):=p_\alpha(d_\beta)=m_\beta(d_\alpha)
\]
defines an integral bilinear form on $\Gamma_{\rm def}$.
It factors through $\pi$ in both variables. We denote the induced
form on $\Gamma$ by the same letter.

Let $B=\mathbb Z[1/q]$. As in Section~3.2, set
\[
 \mathcal H_q(\mathcal A)=
 \bigoplus_{\alpha\in\Gamma,\ [X]\in\operatorname{Iso}(\mathcal A)}
 Bv_{\alpha,X}
\]
and define a $B$-bilinear product by
\begin{equation}\label{eq:pre-hall}
 v_{\alpha,X}v_{\beta,Y}
 =
 q^{-c(\alpha,\beta)+m_\beta(X)+p_\alpha(Y)}
 \sum_{\delta\in\mathcal A(Y,\Sigma X)}
      v_{\alpha+\beta+\gamma_\delta,L_\delta}.
\end{equation}
Define $\mathcal H_q^{\rm def}(\mathcal A)$ in the same way, replacing
$\Gamma$ and $\gamma_\delta$ by $\Gamma_{\rm def}$ and $\lambda_\delta$,
respectively. In either case set $K_\alpha=v_{\alpha,0}$.

We now strengthen Lemma~2.2 by comparing the two total defect classes
in $K_0(\mathcal D)$ using only \textup{(TR1)--(TR3)}.
Fix pretriangles
\[
 X\xrightarrow f L\xrightarrow g Y\xrightarrow a\Sigma X,
 \qquad Y\xrightarrow i N\xrightarrow j Z\xrightarrow b\Sigma Y.
\]
Set $H=\mathcal A(Z,\Sigma X)$ and
\[
 \mathcal L=\{\eta\colon Z\to\Sigma L\mid(\Sigma g)\eta=b\},
 \qquad
 \mathcal R=\{\theta\colon N\to\Sigma X\mid\theta i=a\}.
\]
By Hom exactness, each set is nonempty precisely when $(\Sigma a)b=0$.
For $\eta\in\mathcal L$ and $\theta\in\mathcal R$, write $M_\eta$ and
$M_\theta$ for the middle terms of pretriangles
\[
 L\longrightarrow M_\eta\longrightarrow Z\xrightarrow{\eta}\Sigma L,
 \qquad
 X\longrightarrow M_\theta\longrightarrow N\xrightarrow{\theta}\Sigma X.
\]

\begin{lemma}\label{lem:pre-successive-defects}
For every $\eta_0\in\mathcal L$ there exists $\theta_0\in\mathcal R$
such that $(\Sigma f)\theta_0=\eta_0j$.
For any such pair and every $t\in H$, the lifts
\[
 \eta_t=\eta_0+(\Sigma f)t\in\mathcal L,\qquad
 \theta_t=\theta_0+tj\in\mathcal R
\]
satisfy $(\Sigma f)\theta_t=\eta_tj$ and induce an exact sequence
\begin{equation}\label{eq:pre-defect-four}
 0\longrightarrow F_a
 \xrightarrow{\mathsf F(i,1)} F_{\theta_t}
 \xrightarrow{\mathsf F(j,\Sigma f)} F_{\eta_t}
 \xrightarrow{\mathsf F(1,\Sigma g)} F_b
 \longrightarrow0 .
\end{equation}
In particular,
\begin{equation}\label{eq:pre-equal-labels}
 \lambda_a+\lambda_{\eta_t}=\lambda_b+\lambda_{\theta_t}
 \quad\text{in }K_0(\mathcal D),\qquad
 M_{\eta_t}\simeq M_{\theta_t}.
\end{equation}
\end{lemma}

\begin{proof}
Since $(-\Sigma g)(-\eta_0)=b$, the rightmost square below commutes.
Rotating both rows twice and applying \textup{(TR3)} to this square
gives $\theta_0$ completing the diagram
\[
\begin{tikzcd}[row sep=1.8em,column sep=2.9em]
 Y\arrow[r,"i"]\arrow[d,equal]&N\arrow[r,"j"]\arrow[d,dashed,"\theta_0"']
 &Z\arrow[r,"b"]\arrow[d,"-\eta_0"]&\Sigma Y\arrow[d,equal]\\
 Y\arrow[r,"a"']&\Sigma X\arrow[r,"-\Sigma f"']
 &\Sigma L\arrow[r,"-\Sigma g"']&\Sigma Y .
\end{tikzcd}
\]
For any such $\theta_0$, the relations $ji=0$ and $gf=0$ give
the following commutative diagram for every $t\in H$.
\[
\begin{tikzcd}[row sep=1.6em,column sep=2.9em]
 Y\arrow[r,"i"]\arrow[d,"a"']
 &N\arrow[r,"j"]\arrow[d,"\theta_t"']
 &Z\arrow[r,equal]\arrow[d,"\eta_t"]
 &Z\arrow[d,"b"]\\
 \Sigma X\arrow[r,equal]
 &\Sigma X\arrow[r,"\Sigma f"']
 &\Sigma L\arrow[r,"\Sigma g"']
 &\Sigma Y .
\end{tikzcd}
\]
Applying $\mathsf F$ to the three squares gives the maps
in~\eqref{eq:pre-defect-four}. The first identifies $F_a$ with
$\ker H_{\Sigma f}\subseteq F_{\theta_t}$, and the last is
surjective since $(\Sigma g)\eta_t=b$.
If $\eta_tu\in F_{\eta_t}(U)$ lies in the kernel of the last map,
then $bu=(\Sigma g)\eta_tu=0$. Thus $u=jv$ for some $v\colon U\to N$,
and $\eta_tu=\eta_tjv=(\Sigma f)\theta_tv$. The reverse inclusion
follows from $gf=0$.

Taking classes in~\eqref{eq:pre-defect-four} gives the label identity
in~\eqref{eq:pre-equal-labels}. Set $x=[X]_{\rm sp}$, and similarly
for $y,z$. Applying the additive map $d$ of
Lemma~\ref{lem:pre-defect-additivity} gives
\[
 [M_{\eta_t}]_{\rm sp}-x-y-z
 =d_a+d_{\eta_t}=d_b+d_{\theta_t}
 =[M_{\theta_t}]_{\rm sp}-x-y-z.
\]
The Krull--Schmidt property gives the asserted isomorphism.
\end{proof}

Applying $\pi$ to the label identity in~\eqref{eq:pre-equal-labels}
recovers the numerical identity of Lemma~2.2.

\begin{theorem}\label{thm:pretriangulated-hall}
With the above notations. We have
\begin{enumerate}
\item[\textup{(1)}]
$\mathcal H_q(\mathcal A)$ and $\mathcal H_q^{\rm def}(\mathcal A)$
are associative with unit $v_{0,0}$.
The Cartan normal form of Section~3.3 and the ordered PBW basis of
Section~3.4 hold for both algebras.

\item[\textup{(2)}]
The elements $K_\zeta$ with $\zeta\in\ker\pi$ are central in
$\mathcal H_q^{\rm def}(\mathcal A)$.
The map $v_{\alpha,X}\mapsto v_{\pi(\alpha),X}$ induces an isomorphism
of $B$-algebras
\begin{equation}\label{eq:pre-central-quotient}
 \mathcal H_q^{\rm def}(\mathcal A)/
 \langle K_\zeta-1\mid\zeta\in\ker\pi\rangle
 \xrightarrow{\ \sim\ }\mathcal H_q(\mathcal A).
\end{equation}
\end{enumerate}
\end{theorem}

\begin{proof}
\textup{(1)} We first work with defect labels. Fix $X,Y,Z$ and choose
one pretriangle for each $a$ and each $b$ as above.
For $M\in\mathcal A$ and $\lambda\in\Gamma_{\rm def}$, define $N_L^{M,\lambda}(a,b)$ and
$N_R^{M,\lambda}(a,b)$ as in Section~2.2, using the total labels
$\lambda_a+\lambda_\eta$ and $\lambda_b+\lambda_\theta$, respectively.
If $(\Sigma a)b=0$, choose $\eta_0,\theta_0$ as in
Lemma~\ref{lem:pre-successive-defects}. By Hom exactness, the maps
$t\mapsto\eta_t$ and $t\mapsto\theta_t$ are onto, with fibre sizes
$q^{p_a(Z)}$ and $q^{m_b(X)}$, respectively.
By~\eqref{eq:pre-equal-labels}, the two sets counted have the same
inverse image in $H$. Counting it as in Proposition~2.2 gives
\[
 q^{p_a(Z)}N_L^{M,\lambda}(a,b)
 =q^{m_b(X)}N_R^{M,\lambda}(a,b).
\]
If $(\Sigma a)b\ne0$, both sides vanish.

Each $(a,\eta)$ determines $b=(\Sigma g)\eta$, and each $(b,\theta)$
determines $a=\theta i$. Summing over $a,b$ as in Proposition~3.1
therefore gives~(3.1) for defect labels. For three factors with
labels $\alpha,\beta,\kappa$, Lemma~\ref{lem:freyd-reciprocity} gives
\[
 m_\kappa(d_a)=c(\lambda_a,\kappa),\qquad
 p_\alpha(d_b)=c(\alpha,\lambda_b).
\]
These are exactly the cancellations used in~(3.3)--(3.4).
The coefficient comparison in the proof of Theorem~3.1 now
proves associativity for defect labels.

Since $\pi(\lambda_\delta)=\gamma_\delta$ and the exponents factor
through $\pi$, the surjection
\[
 \Pi\colon\mathcal H_q^{\rm def}(\mathcal A)\longrightarrow
 \mathcal H_q(\mathcal A),\qquad v_{\alpha,X}\longmapsto v_{\pi(\alpha),X}
\]
preserves products. Thus the numerical product is associative as well.
The unit and Cartan relations follow by substitution. The dimension
calculation in Lemmas~2.1 and~3.1 uses only Hom exactness, so
$\dim_k\operatorname{End}(L\oplus U)<
\dim_k\operatorname{End}(X\oplus Y\oplus U)$ whenever $a\ne0$.
The unitriangularity argument of Section~3.4 gives both PBW bases.

\smallskip
\noindent\textup{(2)} For $\zeta\in\ker\pi$ we have $d_\zeta=p_\zeta=m_\zeta=0$, so
\[
 K_\zeta v_{\alpha,X}=v_{\alpha+\zeta,X}=v_{\alpha,X}K_\zeta .
\]
Thus $K_\zeta$ is central and $\Pi(K_\zeta)=1$. Since $\Pi$ identifies
exactly the basis vectors with the same object and numerical label,
its kernel is spanned by the differences
\[
 v_{\alpha+\zeta,X}-v_{\alpha,X}=(K_\zeta-1)v_{\alpha,X},
 \qquad \zeta\in\ker\pi .
\]
This proves~\eqref{eq:pre-central-quotient}.
\end{proof}

For a triangulated category, \eqref{eq:pre-hall} is the product of
Section~3. In the Frobenius comparison of Section~4, the group
$K_0(\operatorname{mod}\underline{\mathcal F})$ on which the projective
correction $t_{\mathcal P}$ is defined indexes the refined algebra
$\mathcal H_q^{\rm def}(\underline{\mathcal F})$.
This correction descends to the numerical group precisely when
$t_{\mathcal P}(\ker\pi)=0$.

\subsection{Additive reconstruction and invariance}
\label{subsec:reconstruct-product}

We now investigate to what extent the Hall multiplication
defined in Section~5.2 is determined by the underlying
additive category.

Recall that $e_X=v_{0,X}$ and $K_\alpha=v_{\alpha,0}$.
By the Cartan normal form, we have
\[
 v_{\alpha,X}v_{\beta,Y}
 =q^{-p_\alpha(X)-m_\beta(Y)}
 K_\alpha(e_Xe_Y)K_\beta.
\]
Thus, once the numerical data and the Cartan relations
are known, it suffices to recover the products $e_Xe_Y$.
We do this by grouping the connecting morphisms in
\eqref{eq:pre-hall} according to the isomorphism classes
of their defects.

Write $e_X=v_{0,X}$, $a_U=|\operatorname{Aut}U|$ and
$h(A,B)=\dim_k\mathcal A(A,B)$.  Let $N_F(X,Y)$ denote the number of $\delta\colon Y\to\Sigma X$
with $F_\delta\simeq F$. Whenever $N_F(X,Y)>0$, let $L_{X,Y}(F)$ denote
the middle term of any pretriangle
\[
 X\longrightarrow L_\delta\longrightarrow Y
 \xrightarrow{\delta}\Sigma X
\]
with $F_\delta\simeq F$.
By Proposition~\ref{prop:reconstruct-maps}, we have
\[
 [L_{X,Y}(F)]_{\rm sp}
 =[X]_{\rm sp}+[Y]_{\rm sp}+d_\Sigma(F).
\]
Hence $L_{X,Y}(F)$ is well defined up to
isomorphism by the Krull--Schmidt property. By Yoneda's lemma, each morphism
$\delta\colon Y\to\Sigma X$ corresponds uniquely to
a natural transformation
$H_\delta\colon H_Y\to H_{\Sigma X}$.
Since $F_\delta=\operatorname{im}H_\delta$,
the condition $F_\delta\simeq F$ is equivalent to
the existence of a factorization
\[
 H_\delta\colon
 H_Y\xrightarrow{e}F\xrightarrow{j}H_{\Sigma X},
\]
where $e$ is an epimorphism and $j$ is a monomorphism
in $\mathcal D$. By uniqueness of the image factorization
each fibre of $(e,j)\mapsto je$ is a free orbit under
$b\cdot(e,j)=(be,jb^{-1})$ for $b\in\operatorname{Aut}F$. Hence
\begin{equation}\label{eq:reconstruct-count}
\begin{aligned}
 e_Xe_Y=\sum_{[F]_{\rm iso}} N_F(X,Y)\,
        v_{\gamma_\Sigma(F),L_{X,Y}(F)}
\end{aligned}
\end{equation}
where $$
N_F(X,Y)=\frac{|\operatorname{Epi}(H_Y,F)|\
                     |\operatorname{Mono}(F,H_{\Sigma X})|}{a_F}.
$$

The sum runs over the finitely many isomorphism
classes of defects $F$ with $N_F(X,Y)>0$.
The same counting formula holds in
$\mathcal H_q^{\rm def}(\mathcal A)$, with the
numerical label $\gamma_\Sigma(F)$ replaced by
the Grothendieck class
$[F]\in K_0(\mathcal D)$.

\begin{lemma}\label{lem:freyd-counts}
For $P$ projective and $I$ injective in $\mathcal D$, the sets
$\operatorname{Epi}(P,F)$ and $\operatorname{Mono}(F,I)$ are nonempty
precisely when $P_0(F)$ and $I(F)$ are summands of $P$ and $I$,
respectively. If $P\simeq P_0(F)\oplus P'$ and $I\simeq I(F)\oplus I'$,
the respective counts are
\[
\begin{aligned}
 |\operatorname{Epi}(P,F)|
 &=\frac{a_P}{a_{P'}}
 q^{h_{\mathcal D}(P,F)-h_{\mathcal D}(P,P)+h_{\mathcal D}(P',P')},\\
 |\operatorname{Mono}(F,I)|
 &=\frac{a_I}{a_{I'}}
 q^{h_{\mathcal D}(F,I)-h_{\mathcal D}(I,I)+h_{\mathcal D}(I',I')}.
\end{aligned}
\]
\end{lemma}

\begin{proof}
Let $e\colon P_0\twoheadrightarrow F$ be the projective cover.
Each $u\colon P\to F$ has
$q^{h_{\mathcal D}(P,P_0)-h_{\mathcal D}(P,F)}$ lifts $r\colon P\to P_0$
with $er=u$, by projectivity. If $u$ is epic, choose $s\colon P_0\to P$
with $us=e$. Then $ers=e$, so $rs$ is invertible by minimality of
the cover. Thus $u$ is epic exactly when $r$ is a split epimorphism.

Split epimorphisms $P\to P_0$ exist exactly when
$P\simeq P_0\oplus P'$. They form one $\operatorname{Aut}P$-orbit
since their kernels are
isomorphic to $P'$ by cancellation. The stabilizer of the projection
consists of the matrices
$\left(\begin{smallmatrix}1&0\\ b&c\end{smallmatrix}\right)$
with $b\in\mathcal D(P_0,P')$ and $c\in\operatorname{Aut}P'$.
Dividing the orbit size $a_P/(a_{P'}q^{h_{\mathcal D}(P_0,P')})$
by the number of lifts gives the first formula, since
\[
 h_{\mathcal D}(P,P_0)+h_{\mathcal D}(P_0,P')
 =h_{\mathcal D}(P,P)-h_{\mathcal D}(P',P').
\]
The second follows by applying the same argument in $\mathcal D^{\rm op}$.
\end{proof}

Set $X_F=\Sigma^{-1}Z_F$. The lemma shows that $N_F(X,Y)>0$
precisely for
\[
 X\simeq X_F\oplus X',\qquad Y\simeq Y_F\oplus Y'.
\]
For these objects, \eqref{eq:reconstruct-d} and
\eqref{eq:reconstruct-count} give
\[
\begin{aligned}
 L_{X,Y}(F)&\simeq L_F\oplus X'\oplus Y',\\
 N_F(X,Y)&=\frac{a_Xa_Y}{a_Fa_{X'}a_{Y'}}
  q^{p_F(Y)+m_F(X)-h(Y,Y)-h(X,X)+h(Y',Y')+h(X',X')}.
\end{aligned}
\]
The complements are $H_{Y'}$ and $H_{\Sigma X'}$. Both formulas
use only the action of suspension on object classes.

\begin{remark}\label{rem:rp-fixed}
Fix $F$ with $N_F(X,Y)>0$ and set $L=L_{X,Y}(F)$.
Let $S_F$ and $R_F$ count the distinct first and second arrows,
respectively, of pretriangles $X\to L\to Y\to\Sigma X$ with defect
isomorphic to $F$. Then
\[
 \frac{a_L}{a_Xa_Y}N_F(X,Y)
 =q^{r_f}\frac{S_F}{a_X}=q^{r_g}\frac{R_F}{a_Y},
\]
where
\[
\begin{aligned}
 r_f&=h(L,L)-h(X,L)-h(Y,Y)+m_F(L)+p_F(Y),\\
 r_g&=h(L,L)-h(L,Y)-h(X,X)+p_F(L)+m_F(X).
\end{aligned}
\]
By \eqref{eq:pre-defect-resolution},
$F\simeq S(\ker H_f)\simeq\operatorname{coker}H_g
\simeq\operatorname{im}H_\delta$. Fixing its isomorphism class
therefore retains whole fibres of all three projections in
Section~3.5. The orbit and stabilizer proof there uses only rotation,
\textup{(TR3)} and Hom exactness, so it applies to these fibres.
The exponents are constant for a fixed Grothendieck class or
numerical label, allowing summation in either case.
\end{remark}

We now determine how much of the suspension is needed in
\eqref{eq:reconstruct-count}. An indecomposable object $I$
is called \emph{isolated} if
$\operatorname{rad}_{\mathcal A}(-,I)=0$.
Equivalently, every nonzero morphism $J\to I$ from an
indecomposable object is an isomorphism.

By Yoneda's lemma, this is equivalent to $H_I$ being
a simple object of $\mathcal D$. Indeed, the representable
functors generate $\mathcal D$, and every epimorphism
onto $H_I$ splits. Since the injective objects of
$\mathcal D$ are precisely the representable functors,
the isolated indecomposable objects of $\mathcal A$
correspond, up to isomorphism, to the simple injective
objects of $\mathcal D$.

If $I$ is non-isolated, choose a nonzero radical
morphism $g\colon J\to I$ with $J$ indecomposable.
Then $\operatorname{coker}H_g$ is a nonzero proper
quotient of $H_I$. Its minimal projective resolution
recovers the inverse suspension of $I$.

\begin{proposition}\label{prop:suspension-recovery}
If $I$ is a non-isolated indecomposable and $g\colon J\to I$ is
a nonzero radical map with $J$ indecomposable, then
\[
 P_3(\operatorname{coker}H_g)\simeq H_{\Sigma^{-1}I}.
\]
In particular, the additive category determines $\Sigma^{-1}I$
up to isomorphism for every non-isolated indecomposable $I$.
\end{proposition}

\begin{proof}
Set $F=\operatorname{coker}H_g$. A pretriangle
$X\xrightarrow{f}J\xrightarrow{g}I\xrightarrow{a}\Sigma X$
gives the exact sequence
\[
 H_{\Sigma^{-1}J}\xrightarrow{H_{\Sigma^{-1}g}}
 H_{\Sigma^{-1}I}\xrightarrow{H_{\Sigma^{-1}a}}
 H_X\xrightarrow{H_f}H_J\xrightarrow{H_g}H_I\to F\to0 .
\]
Since $g\ne0$ and $gf=ag=0$, the map $f$ is not a retraction
and $a$ is not a section. As $J$ and $I$ are indecomposable,
$f$ and $a$ are radical. All four differentials between
representables are radical, so the resolution is minimal through
$P_3(F)$.
\end{proof}

Let $\Phi\colon\mathcal A_1\to\mathcal A_2$ be an equivalence of the
underlying additive categories of two pretriangulated categories
as above over the same $k$. It induces an isomorphism
$\phi\colon W_1\to W_2$ of split Grothendieck groups and an exact
equivalence $\widehat\Phi\colon\mathcal D_1\to\mathcal D_2$ by
precomposition with a quasi-inverse. Set
\[
 \Phi_*(d,p,m)=(\phi(d),p\circ\phi^{-1},m\circ\phi^{-1}).
\]

\begin{theorem}\label{thm:additive-invariance}
Let $(\mathcal A_1,\Sigma_1,\Delta_1)$ and $ (\mathcal A_2,\Sigma_2,\Delta_2)$
be essentially small, idempotent-complete, Hom-finite $k$-linear
pretriangulated categories over the same finite field $k=\mathbb F_q$, and let
\[
 \Phi\colon\mathcal A_1\xrightarrow{\sim}\mathcal A_2
\]
be an equivalence of their underlying additive categories.
Let $\phi\colon W_1\to W_2$ be the induced map on split Grothendieck
groups and choose a quasi-inverse $\Psi$ of $\Phi$. Set
\[
 \widehat\Phi\colon\mathcal D_1\longrightarrow\mathcal D_2,\quad
 F\longmapsto F\circ\Psi,\qquad
 \Phi_*(d,p,m)=(\phi(d),p\circ\phi^{-1},m\circ\phi^{-1}).
\]
Then the following conditions are equivalent.
\begin{enumerate}
\item[\textup{(1)}] $\Phi(\Sigma_1 I)\simeq\Sigma_2\Phi(I)$ for every
isolated indecomposable $I$ of $\mathcal A_1$.
\item[\textup{(2)}] $\Phi_*(\Gamma_1)=\Gamma_2$ and $\Phi$ induces a
$B$-algebra isomorphism
\[
 \mathcal H_q(\mathcal A_1)\xrightarrow{\sim}\mathcal H_q(\mathcal A_2),
 \qquad v_{\alpha,X}\longmapsto v_{\Phi_*\alpha,\Phi X}.
\]
\item[\textup{(3)}] $\Phi$ induces a $B$-algebra isomorphism
\[
 \mathcal H_q^{\rm def}(\mathcal A_1)\xrightarrow{\sim}
 \mathcal H_q^{\rm def}(\mathcal A_2),
 \qquad v_{\alpha,X}\longmapsto v_{K_0(\widehat\Phi)(\alpha),\Phi X}.
\]
\end{enumerate}
\end{theorem}

\begin{proof}
Assume \textup{(1)}. For $U\in\mathcal A_1$ and $V\in\mathcal A_2$,
we have natural isomorphisms
\[
 (\widehat\Phi H_U)(V)=\mathcal A_1(\Psi V,U)
 \simeq\mathcal A_2(V,\Phi U)=H_{\Phi U}(V).
\]
Thus precomposition with $\Psi$ preserves finite presentations.
It is exact since exactness is tested objectwise, and precomposition
with $\Phi$ is a quasi-inverse. Consequently $\widehat\Phi$ preserves
projective covers, minimal projective resolutions and injective envelopes.

\smallskip
\noindent\emph{Suspension on isomorphism classes.}
Let $I$ be a non-isolated indecomposable of $\mathcal A_1$. Choose a
nonzero radical map $g\colon J\to I$ with $J$ indecomposable and set
$G=\operatorname{coker}H_g$. Then
$\widehat\Phi G\simeq\operatorname{coker}H_{\Phi g}$. Since $\Phi$
preserves indecomposability and the radical, Proposition~\ref{prop:suspension-recovery}
applies to both $g$ and $\Phi g$. Hence
\[
 H_{\Phi(\Sigma_1^{-1}I)}
 \simeq\widehat\Phi(H_{\Sigma_1^{-1}I})
 \simeq\widehat\Phi(P_3(G))
 \simeq P_3(\widehat\Phi G)
 \simeq H_{\Sigma_2^{-1}\Phi(I)}.
\]
Yoneda gives $\Phi(\Sigma_1^{-1}I)\simeq\Sigma_2^{-1}\Phi(I)$.
Applying this to the non-isolated object $\Sigma_1 I$ and then
applying $\Sigma_2$ gives $\Phi(\Sigma_1 I)\simeq\Sigma_2\Phi(I)$.
For isolated indecomposables this is \textup{(1)}. By additivity
and Krull--Schmidt the same holds for every object $U$. Replacing
$U$ by $\Sigma_1^{-1}U$ also gives compatibility with inverse
suspension. No natural choice of these isomorphisms is needed.

\smallskip
\noindent\emph{The labels and the weights.}
Fix $F\in\mathcal D_1$ and write $F'=\widehat\Phi F$.
Applying $\widehat\Phi$ to $P_1(F)$, $P_0(F)$ and $I(F)$ and using
Yoneda gives $L_{F'}\simeq\Phi L_F$, $Y_{F'}\simeq\Phi Y_F$ and
$Z_{F'}\simeq\Phi Z_F$. Thus~\eqref{eq:reconstruct-d} gives
\[
 d_{\Sigma_2}(F')
 =[\Phi L_F]_{\rm sp}-[\Phi Y_F]_{\rm sp}
  -[\Phi(\Sigma_1^{-1} Z_F)]_{\rm sp}
 =\phi(d_{\Sigma_1}(F)).
\]
The equivalence $\widehat\Phi$ preserves the cardinalities of Hom
sets. Since $\dim_k V=\log_q|V|$ for a finite $k$-space $V$, it
preserves Hom dimensions even if $\Phi$ is only additive. Thus
\eqref{eq:reconstruct-p} and~\eqref{eq:reconstruct-m} give
\[
\begin{aligned}
 p_{F'}(\Phi U)&=\dim_k\mathcal D_2(H_{\Phi U},F')
  =\dim_k\mathcal D_1(H_U,F)=p_F(U),\\
 m_{F'}(\Phi U)&=\dim_k\mathcal D_2(F',H_{\Sigma_2\Phi U})
  =\dim_k\mathcal D_1(F,H_{\Sigma_1 U})=m_F(U).
\end{aligned}
\]
It follows that $\gamma_{\Sigma_2}(F')=\Phi_*\gamma_{\Sigma_1}(F)$.
Since $K_0(\widehat\Phi)$ is an isomorphism, we obtain
\[
 \pi_2 K_0(\widehat\Phi)=\Phi_*\pi_1,\qquad
 \Phi_*(\Gamma_1)=\Gamma_2.
\]
For numerical labels this gives
\[
 c(\Phi_*\alpha,\Phi_*\beta)
 =(p_\alpha\circ\phi^{-1})(\phi(d_\beta))
 =p_\alpha(d_\beta)=c(\alpha,\beta).
\]
The same equality holds for defect labels since $c$ factors through
$\pi_i$. Thus both label maps preserve the weights in~\eqref{eq:pre-hall}.

\smallskip
\noindent\emph{The Hall products.}
The exact equivalence $\widehat\Phi$ identifies the epimorphisms
$H_Y\twoheadrightarrow F$ with the epimorphisms
$H_{\Phi Y}\twoheadrightarrow F'$. Using
$\widehat\Phi H_{\Sigma_1 X}\simeq H_{\Sigma_2\Phi X}$, it also
identifies the monomorphisms $F\hookrightarrow H_{\Sigma_1 X}$
with the monomorphisms $F'\hookrightarrow H_{\Sigma_2\Phi X}$.
Since $|\operatorname{Aut}F|=|\operatorname{Aut}F'|$,
\eqref{eq:reconstruct-count} gives
\[
 N_F(X,Y)
 =\frac{|\operatorname{Epi}(H_{\Phi Y},F')|\,
         |\operatorname{Mono}(F',H_{\Sigma_2\Phi X})|}
        {|\operatorname{Aut}F'|}
 =N_{F'}(\Phi X,\Phi Y).
\]
When this number is positive, Proposition~\ref{prop:reconstruct-maps} gives
\[
 [\Phi L_{X,Y}(F)]_{\rm sp}
 =[\Phi X]_{\rm sp}+[\Phi Y]_{\rm sp}+d_{\Sigma_2}(F')
 =[L_{\Phi X,\Phi Y}(F')]_{\rm sp}.
\]
Thus the two middle terms are isomorphic by Krull--Schmidt.

Write $\ell(F)=\gamma_\Sigma(F)$ in the numerical algebra and
$\ell(F)=[F]$ in the refined algebra. Grouping the terms
of~\eqref{eq:pre-hall} as in~\eqref{eq:reconstruct-count} gives
\[
 v_{\alpha,X}v_{\beta,Y}
 =q^{-c(\alpha,\beta)+m_\beta(X)+p_\alpha(Y)}
 \sum_{\substack{[F]_{\rm iso}\\N_F(X,Y)>0}}
 N_F(X,Y)\,v_{\alpha+\beta+\ell(F),L_{X,Y}(F)} .
\]
The bijection $[F]_{\rm iso}\mapsto[F']_{\rm iso}$ matches the
summands, including their labels, middle terms and coefficients.
Both assignments are therefore multiplicative. They are bijective
on the respective bases. This proves \textup{(2)} and \textup{(3)}.

\smallskip

Conversely, assume \textup{(2)} or \textup{(3)}. It is enough to prove that
\[
 \Phi(\Sigma_1 X)\simeq\Sigma_2(\Phi X)
 \qquad\text{for any }X\in\mathcal A_1.
\]
Fix $X$ and consider $e_{\Phi X}e_{\Phi(\Sigma_1 X)}$.
Let $T$ be the algebra isomorphism in \textup{(2)} or \textup{(3)}.
The prescribed basis correspondence gives $T(e_U)=e_{\Phi U}$ for every $U$, so
\[
 e_{\Phi X}e_{\Phi(\Sigma_1 X)}
 =T(e_X)T(e_{\Sigma_1 X})
 =T(e_Xe_{\Sigma_1 X}).
\]
Let $\pi_0$ denote the projection onto the span of the $v_{\alpha,0}$
along the other basis vectors in either algebra. Since $\Phi$ preserves
and reflects zero objects, $\pi_0 T=T\pi_0$.

For a pretriangle $U\to L\to V\xrightarrow{\delta}\Sigma U$, if $L\simeq0$,
then $H_\delta$ is invertible by exactness, hence so is $\delta$ by
Yoneda. Conversely, if $\delta$ is invertible, exactness between
$H_{\Sigma^{-1}\delta}$ and $H_\delta$ forces $H_L=0$, hence $L\simeq0$.
When $V\simeq\Sigma U$, all $a_V$ isomorphisms $V\to\Sigma U$ have
defect $H_V$. Thus
\begin{equation}\label{eq:suspension-support}
 \pi_0(e_Ue_V)=
 \begin{cases}
  a_V K_{\ell(H_V)},&V\simeq\Sigma U,\\
  0,&\text{otherwise}.
 \end{cases}
\end{equation}
In the source category the identity of $\Sigma_1 X$ gives the
pretriangle $X\to0\to\Sigma_1 X\xrightarrow{1}\Sigma_1 X$. Hence
\[
 \pi_0(e_{\Phi X}e_{\Phi(\Sigma_1 X)})
 =T\bigl(\pi_0(e_Xe_{\Sigma_1 X})\bigr)
 =a_{\Sigma_1 X}\,T(K_{\ell(H_{\Sigma_1 X})})\ne0 .
\]
By~\eqref{eq:suspension-support}, this gives
$\Phi(\Sigma_1 X)\simeq\Sigma_2(\Phi X)$ and then proves \textup{(1)}.
\end{proof}

Applying Theorem~\ref{thm:additive-invariance} to
$\Phi=\operatorname{Id}_{\mathcal A}$, we see that two
pretriangulations of the same additive category $\mathcal A$
give identical Hall multiplications on the labelled basis
if and only if their suspensions induce the same permutation
of the isomorphism classes of isolated indecomposables.
This holds for both the numerical and the refined Hall algebras.

\subsection{Hall algebras of extriangulated categories}
\label{subsec:extriangulated-hall}

We extend the defect construction of Section~\ref{subsec:pretriangulated}
to extriangulated categories. Wang, Wei and Zhang~\cite{WWZ} previously
constructed Hall algebras for such categories under suitable homological
finiteness assumptions.

Let $(\cC,\cE,\mathfrak s)$ be an essentially small, idempotent-complete,
Hom-finite $k$-linear extriangulated category over $k=\mathbb F_q$.
Assume that $\cE$ is $k$-bilinear with finite-dimensional values.
We use the conventions of Nakaoka and Palu~\cite{NP}.
For two successive extensions with outer terms $X,Z$, we use
\textup{(ET4)} and its dual to match the initial lifts. Whenever
they exist, $\cE(Z,X)$ parametrizes both sets of lifts as in Section~5.2.

Set $W=K_0^{\rm split}(\cC)$, $x=[X]_{\rm sp}$ and similarly for other
objects. Write $H_X=\cC(-,X)$ and $h(X,Y)=\dim_k\cC(X,Y)$.
For each $a\in\cE(Y,X)$ fix an $\cE$-triangle realizing $a$ and set
\[
 \Delta_a\colon X\xrightarrow f L_a\xrightarrow g Y
     \overset{a}{\dashrightarrow},\qquad d_a=[L_a]_{\rm sp}-x-y .
\]
The Hom--$\cE$ sequences~\cite[Corollary~3.12]{NP} identify the two
defects with the following subfunctors. We write $u^*$ for pullback
and $v_*$ for pushforward.
\[
\begin{aligned}
 F_a(U)&=\cC(U,Y)/g\cC(U,L_a)
      \simeq\{u^*a\mid u\colon U\to Y\}\subseteq\cE(U,X),\\
 F_a^\vee(U)&=\cC(X,U)/\cC(L_a,U)f
      \simeq\{v_*a\mid v\colon X\to U\}\subseteq\cE(Y,U).
\end{aligned}
\]
Set $p_a(U)=\dim_k F_a(U)$ and $m_a(U)=\dim_k F_a^\vee(U)$.
The full subcategory $\cD=\operatorname{def}\cE$ of contravariant
defects is abelian with pointwise exact sequences
\cite[Proposition~2.9]{Enomoto}. Set
$\Gamma_{\rm def}=K_0(\cD)$ and $\lambda_a=[F_a]$.

We first compare lifts along a morphism $s$. The case $s=1_Y$
gives the four defects needed for associativity. Varying $s$ will
allow us to prove rank reciprocity.

\begin{lemma}\label{lem:ext-lifts}
Fix $\Delta_a$ with $L=L_a$ and an $\cE$-triangle
$A\xrightarrow i N\xrightarrow j Z\overset b{\dashrightarrow}$.
For $s\colon A\to Y$ consider
\[
 \cL_s=\{\eta\in\cE(Z,L)\mid g_*\eta=s_*b\},\qquad
 \cR_s=\{\theta\in\cE(N,X)\mid i^*\theta=s^*a\}.
\]
For every $\eta\in\cL_s$ there exists $\theta\in\cR_s$ with
$f_*\theta=j^*\eta$, and conversely. If $A=Y$ and $s=1_Y$, every such pair gives
pointwise exact sequences
\begin{equation}\label{eq:ext-defect-sequences}
\begin{aligned}
 0&\longrightarrow F_a\longrightarrow F_\theta
   \xrightarrow{f_*}F_\eta\xrightarrow{g_*} F_b\longrightarrow0,\\
 0&\longrightarrow F_b^\vee\longrightarrow F_\eta^\vee
   \xrightarrow{j^*} F_\theta^\vee\xrightarrow{i^*}F_a^\vee\longrightarrow0 .
\end{aligned}
\end{equation}
\end{lemma}

\begin{proof}
Choose a realization $L\to M_\eta\to Z$ of $\eta\in\cL_s$.
Applying \textup{(ET4)} to $X\to L\to M_\eta$ gives a realization
$Y\xrightarrow{i'}N'\xrightarrow{j'}Z$ of $g_*\eta=s_*b$ and an
extension $\theta'\in\cE(N',X)$ with $(i')^*\theta'=a$ and
$f_*\theta'=(j')^*\eta$. Realize $(s,1_Z)$ by a map $u:N\to N'$.
Since $ui=i's$ and $j'u=j$, the extension $\theta=u^*\theta'$
satisfies $i^*\theta=s^*a$ and $f_*\theta=j^*\eta$.

Conversely, realize $\theta\in\cR_s$ by $X\to M_\theta\to N$.
Applying \textup{(ET4)$^{\rm op}$} to $M_\theta\to N\to Z$ gives
$X\xrightarrow{f'}L'\xrightarrow{g'}A$ realizing $s^*a$ and
$\eta'\in\cE(Z,L')$ with $g'_*\eta'=b$ and $j^*\eta'=f'_*\theta$.
Realize $(1_X,s)$ by $v:L'\to L$. Then $vf'=f$, $gv=sg'$,
and $\eta=v_*\eta'$ has the required properties.

For $s=1_Y$, we have $F_a\subseteq F_\theta$ by $i^*\theta=a$,
and $F_a(U)=\ker(\cE(U,X)\xrightarrow{f_*}\cE(U,L))$.
Also $g_*F_\eta=F_b$. If $w^*\eta\in F_\eta(U)$ maps to zero,
then $w^*b=0$, hence $w=jv$ for some $v:U\to N$. Thus
$w^*\eta=v^*j^*\eta=f_*v^*\theta$. The reverse inclusion follows
from $gf=0$. Dually, $F_b^\vee\subseteq F_\eta^\vee$,
$\ker j^*=F_b^\vee$ on $\cE(Z,-)$, and $i^*F_\theta^\vee=F_a^\vee$.
If $u_*\theta$ maps to zero under $i^*$, then $u_*a=0$ and
$u=vf$ for some $v$, so $u_*\theta=j^*v_*\eta$. This proves the second sequence.
\end{proof}

\begin{lemma}\label{lem:ext-labels}
The assignment $\lambda_a\mapsto\gamma_a=(d_a,p_a,m_a)$ defines a
homomorphism $\pi:\Gamma_{\rm def}\to W\oplus W^*\oplus W^*$,
where $W^*=\Hom_{\mathbb Z}(W,\mathbb Z)$. On $\Gamma_{\rm def}$ and on
$\Gamma=\im\pi$ the components $d,p,m$ define an integral bilinear form
\[
 c(\alpha,\beta):=p_\alpha(d_\beta)=m_\beta(d_\alpha).
\]
\end{lemma}

\begin{proof}
First suppose two deflations $g:L\to Y$ and $g':L'\to Y'$ present
the same defect $F$, with epimorphisms $e:H_Y\to F$ and $e':H_{Y'}\to F$.
Adjoin identity blocks on $Y'$ and $Y$, respectively. As each
epimorphism lifts through the other by projectivity of the
representables in the ambient functor category, elementary
automorphisms of $H_{Y\oplus Y'}$ change $(e,0)$ and $(0,e')$
to $(e,e')$. By Yoneda the resulting deflations $u,v$ have a
common target and $\im H_u=\im H_v$. Hence each factors through
the other. Write $v=ur$ and $u=vt$. After adjoining zero columns we have
\[
 (u,0)\begin{pmatrix}1&r\\0&1\end{pmatrix}
     =(u,v)=(0,v)\begin{pmatrix}1&0\\t&1\end{pmatrix}.
\]
The added blocks come from split $\cE$-triangles, and isomorphic
deflations give isomorphic $\cE$-triangles by \textup{(ET3)$^{\rm op}$}
and~\cite[Corollary~3.6]{NP}. Thus all three components depend only on $F$.

For $0\to F'\to F\to F''\to0$ in $\cD$, choose $e:H_Z\twoheadrightarrow F$.
Given a defect $G\subseteq\cE(-,Y)$ and an epimorphism $H_Z\to G$,
the composite $H_Z\to\cE(-,Y)$ corresponds by Yoneda to an extension
with defect $G$.
Apply this to $H_Z\to F''$ to obtain a deflation $j:N\to Z$
with $\im H_j=\ker(H_Z\to F'')$. Since $\im(eH_j)=F'$, the same
argument gives a deflation $u:M\to N$ with $\im H_u=\ker(eH_j)$.
Thus $\im H_{ju}=H_j(\ker(eH_j))=\ker e$, since $\ker e\subseteq\im H_j$.
Apply \textup{(ET4)$^{\rm op}$} to $u,j$.
In the notation of Lemma~\ref{lem:ext-lifts} with $s=1_Y$,
the deflations $u,j,ju$ realize $\theta,b,\eta$, respectively.
Thus $F_\theta=F'$, $F_b=F''$ and $F_\eta=F$ up to the given
identifications. The map $F_\theta\to F_\eta$ is induced by $H_j$,
so it is the given inclusion. Hence $F_a=0$ by
\eqref{eq:ext-defect-sequences}. This forces $a=0$ by evaluation on
$1_Y$. Thus $L\simeq X\oplus Y$ and
$d_\eta=d_\theta+d_b$. Both ranks add by \eqref{eq:ext-defect-sequences}.

Use the two triangles of Lemma~\ref{lem:ext-lifts} with arbitrary $A$.
The subspace of $s\in\cC(A,Y)$ for which $\cL_s$ is nonempty is
also the one for which $\cR_s$ is nonempty. Let $r$ be its codimension.
As in Proposition~\ref{prop:rank-reciprocity}, consider
\[
 T=\{(\theta,\eta)\in\cE(N,X)\oplus\cE(Z,L)\mid f_*\theta=j^*\eta\}.
\]
The projection $(\theta,\eta)\mapsto i^*\theta$ has image
$F_a(A)\cap\im i^*$, since $f_*i^*\theta=0$ is equivalent to
$f_*\theta\in\im j^*$. Under the surjection $s\mapsto s^*a$
onto $F_a(A)$, the inverse image of this intersection is exactly
the above subspace. Hence the projection has rank $p_a(A)-r$.
In the kernel of this projection, $\theta$ ranges over $\im(j^*:\cE(Z,X)\to\cE(N,X))$,
of dimension $\dim_k\cE(Z,X)-m_b(X)$, and the choices of $\eta$
form a coset of $F_b^\vee(L)$. Dually, $(\theta,\eta)\mapsto g_*\eta$
has image $F_b^\vee(Y)\cap\im g_*$ of dimension $m_b(Y)-r$.
In its kernel, $\eta$ ranges over $\im(f_*:\cE(Z,X)\to\cE(Z,L))$
and the choices of $\theta$ form a coset of $F_a(N)$. Thus
\[
\begin{aligned}
 \dim_k T&=p_a(A)-r+\dim_k\cE(Z,X)-m_b(X)+m_b(L)\\
         &=m_b(Y)-r+\dim_k\cE(Z,X)-p_a(Z)+p_a(N).
\end{aligned}
\]
Rearranging gives $p_a(d_b)=m_b(d_a)$ and then we finish the proof.
\end{proof}

For $B=\mathbb Z[1/q]$ set
\[
 \cH_q^{\rm def}(\cC,\cE)
 =\bigoplus_{\alpha\in\Gamma_{\rm def},\ [X]\in\Iso(\cC)}Bv_{\alpha,X}.
\]
Define the $B$-bilinear multiplication by
\begin{equation}\label{eq:ext-hall-product}
 v_{\alpha,X}v_{\beta,Y}
 =q^{-c(\alpha,\beta)+m_\beta(X)+p_\alpha(Y)}
   \sum_{a\in\cE(Y,X)}v_{\alpha+\beta+\lambda_a,L_a}.
\end{equation}
The sum is finite since $\dim_k\cE(Y,X)<\infty$.
For the numerical version $\cH_q(\cC,\cE)$ replace
$\Gamma_{\rm def},\lambda_a$ by $\Gamma,\gamma_a$, respectively.

\begin{theorem}\label{thm:ext-hall}
Both products are associative with unit $v_{0,0}$ and satisfy the
Cartan normal form and the ordered PBW basis theorem of
Sections~3.3--3.4. For $\zeta\in\ker\pi$, the elements $K_\zeta=v_{\zeta,0}$
are central in $\cH_q^{\rm def}(\cC,\cE)$. The map
$v_{\alpha,X}\mapsto v_{\pi(\alpha),X}$ induces an isomorphism
\[
 \cH_q^{\rm def}(\cC,\cE)/
 \langle K_\zeta-1\mid\zeta\in\ker\pi\rangle
 \xrightarrow{\sim}\cH_q(\cC,\cE).
\]
\end{theorem}
\begin{proof}
Take $A=Y$ and $s=1_Y$ in Lemma~\ref{lem:ext-lifts}.
For $\eta\in\cL_s$ and $\theta\in\cR_s$ denote the respective
middle terms by $M_\eta$ and $M_\theta$.
If the two sets are nonempty, choose $\eta_0,\theta_0$ with
$f_*\theta_0=j^*\eta_0$.
The Hom--$\cE$ sequences give surjections from $\cE(Z,X)$ onto
$\cL_s$ and $\cR_s$, respectively, by
\[
 t\longmapsto\eta_t=\eta_0+f_*t,\qquad
 t\longmapsto\theta_t=\theta_0+j^*t .
\]
The fibres are cosets of $F_a(Z)$ and $F_b^\vee(X)$, respectively.
Pushforward commutes with pullback, so $f_*\theta_t=j^*\eta_t$.
By \eqref{eq:ext-defect-sequences},
$\lambda_a+\lambda_{\eta_t}=\lambda_b+\lambda_{\theta_t}$.
Applying $d$ to this identity gives
\[
 [M_{\eta_t}]_{\rm sp}-x-y-z=d_a+d_{\eta_t}
       =d_b+d_{\theta_t}=[M_{\theta_t}]_{\rm sp}-x-y-z.
\]
Hence $M_{\eta_t}\simeq M_{\theta_t}$ by Krull--Schmidt.
Let $N_{\cL}^{M,\lambda}(a,b)$ count the $\eta$ with
$M_\eta\simeq M$ and $\lambda_a+\lambda_\eta=\lambda$, and
$N_{\cR}^{M,\lambda}(a,b)$ the $\theta$ with $M_\theta\simeq M$
and $\lambda_b+\lambda_\theta=\lambda$. The two sets have the
same inverse image in $\cE(Z,X)$. Counting this inverse image gives
\[
 q^{p_a(Z)}N_{\cL}^{M,\lambda}(a,b)
   =q^{m_b(X)}N_{\cR}^{M,\lambda}(a,b).
\]
If either set is empty, both are empty. Each $(a,\eta)$ determines
$b=g_*\eta$, and each $(b,\theta)$ determines $a=i^*\theta$.
Summing gives \eqref{eq:two-step} with defect labels.
Lemma~\ref{lem:ext-labels} now gives the cancellations in
\eqref{eq:left-assoc-coeff} and \eqref{eq:right-assoc-coeff},
proving associativity as in Theorem~\ref{thm:associativity}.

The zero extension gives the unit. Since all exponents factor
through $\pi$, the numerical product is the image of the refined
one. For $\zeta\in\ker\pi$, multiplication by $K_\zeta$ on either
side translates the label by $\zeta$, giving the central quotient
as in Theorem~\ref{thm:pretriangulated-hall}. Substitution of zero
objects gives the Cartan normal form. For the PBW assertion,
Hom exactness gives $h(U,d_a)\le -p_a(U)$ and
$h(d_a,U)\le -m_a(U)$ for every $U$. If $a\ne0$ then $p_a(Y)>0$,
so the proof of Lemma~\ref{lem:end-dimension} still gives the strict
drop in endomorphism dimension after adding any common summand.
The triangular argument of Theorem~\ref{thm:pbw} applies.
\end{proof}

When $\cE(Y,X)=\cC(Y,\Sigma X)$ comes from a triangulation,
every finitely presented functor is a defect and
\eqref{eq:ext-hall-product} recovers the refined product of Section~5.2.
For an exact category, applying the two Hom functors to a conflation
gives $p_a(U)=-h(U,d_a)$ and $m_a(U)=-h(d_a,U)$.
Thus after the twist of Section~4.1 with $b=h$ and the specialization
$K_\alpha=1$, the classes $w_X=\overline{v_{0,X}}$ satisfy
\[
 w_X\star_h w_Y
   =\frac{1}{|\cC(Y,X)|}\sum_{a\in\Ext^1_{\cC}(Y,X)} w_{L_a}.
\]
Indeed, the proof of Proposition~\ref{prop:factorization}\textup{(1)--(2)}
uses only \eqref{eq:factorization} and the multiplication formula.

\section*{Acknowledgements}
This work was supported by NSF of China (No. 12371036).

\section*{Declaration of AI use}
AI was used for improving the clarity of the
manuscript. The authors take full responsibility for the content of the paper.

\end{document}